\documentclass[11pt,authoryear]{elsarticle}
\usepackage{setspace}
\usepackage{etoolbox}
\usepackage{cancel}
\usepackage{caption}
\usepackage{color}
\usepackage{lscape}
\usepackage{afterpage}
\usepackage{pstricks}
\usepackage{pst-plot}
\usepackage{longtable}
\usepackage{dcolumn}
\usepackage{pst-node}
\usepackage{amsmath}
\usepackage{amssymb}
\usepackage{amsthm}
\usepackage{multirow}
\usepackage{colortab}
\usepackage{color}
\usepackage{rotating}
\usepackage{array}
\usepackage{nth}
\usepackage{amsmath}
\usepackage{makecell}
\usepackage{longtable}
\usepackage{textcomp}
\usepackage{pstricks, pst-node}
\usepackage{pst-all}
\usepackage{algorithm}
\usepackage{algpseudocode}
\usepackage{url}
\usepackage{soul}
\usepackage{hyperref}
\psset{arrows=->, labelsep=3pt, mnode=circle}
\usepackage{lineno}
\usepackage{booktabs}
\usepackage{tabularx}
\usepackage{subcaption}
\usepackage{eurosym}
\usepackage{bm}
\usepackage[normalem]{ulem}
\usepackage{nth}
\usepackage{csquotes}
\usepackage{tikz}
\usepackage{enumitem}
\setlist[enumerate,1]{label=(\roman*)}
\algrenewcommand\algorithmicrequire{\textbf{Input:}}
\algrenewcommand\algorithmicensure{\textbf{Output:}}
\usetikzlibrary{decorations.pathreplacing,calligraphy}
\usetikzlibrary{shapes.geometric, arrows.meta, positioning}
\tikzstyle{startstop} = [ellipse, draw, minimum width=2.5cm, minimum height=1cm, align=center]
\tikzstyle{process} = [rectangle, draw, minimum width=2.5cm, minimum height=1cm, align=center]
\tikzstyle{decision} = [diamond, draw, aspect=2, align=center, inner sep=1pt]
\tikzstyle{arrow} = [thick, ->, >=stealth]
\usetikzlibrary{calc,positioning,fit}
\usetikzlibrary{backgrounds}
\usepackage{etoolbox}
\newcommand{\CustomState}[2]{%
  \par\noindent
  \hbox to \algorithmicindent{\hss}%
  \textbf{#1} #2\par
}

\usepackage{titlesec}

\titleformat{\paragraph}[block]
  {\normalfont\normalsize\bfseries} 
  {}{0pt}{} 
\newfont{\rams}{msbm10 scaled\magstep1}

\newenvironment{resumeT}{\begin{list}{}{\setlength{\rightmargin}{\leftmargin}}\item[]
{\centering {\bf \it~~~}
\par}\item[]\ignorespaces}{\unskip\end{list}}

\usepackage{longtable}
\usepackage{lipsum}
\usepackage{titlesec}
\titleformat{\subsection}
  {\bfseries\normalsize}   
  {\thesubsection}         
  {1em}                    
  {}
\renewcommand{\algorithmicrequire}{\textbf{Input:}}
\renewcommand{\algorithmicensure}{\textbf{Output:}}
\algnewcommand{\algorithmicsteps}{\textbf{Algorithm steps:}}
\algnewcommand{\Steps}{\item[\algorithmicsteps]}

\begin{document}
\title{Decision-Rule-Driven  Interpretable Interactive Multiobjective Optimization}

\author[Eco]{\rm Salvatore Greco}
\ead{salgreco\string@unict.it}
\author[Poz1]{\rm Jingyi Wang}
\ead{jingyi.wang@doctorate.put.poznan.pl}
\author[Poz1,Poz2]{\rm Roman S{\l}owi\'{n}ski}
\ead{roman.slowinski@cs.put.poznan.pl}

\address[Eco]{Department of Economics and Business, University of Catania, 95129  Catania, Italy}
\address[Poz1]{Institute of Computing Science, Pozna\'{n} University of Technology, 60-965 Pozna\'{n}, Poland}
\address[Poz2]{Systems Research Institute, Polish Academy of Sciences, 01-447 Warsaw, Poland}

\maketitle

\vspace{-1cm}

\begin{resumeT}
{\large {\bf Abstract:}} 
This work is situated within the paradigm of Artificial Intelligence for Decision Aiding (AIDA), where intelligent systems are designed not to replace the decision maker, but to support and structure complex decision processes under multiple conflicting objectives. We propose an interpretable interactive multiobjective optimization framework in which the preference model guiding the search over the Pareto front is intrinsically transparent and cognitively accessible. It relies on preference learning from holistic preference information provided by the decision maker.  The procedure alternates calculation and decision phases. In the calculation phase, a sample of Pareto-optimal solutions is generated by projecting the current Ideal point onto a hyperplane grid spanned by individual optima, using the Achievement Scalarizing Function. In the decision phase, a sub-sample of these solutions is presented to the decision maker for classification into promising (“Good”) and non-promising (“Not good”). Based on this information, “if–then” decision rules are induced using the Dominance-based Rough Set Approach (DRSA), providing an interpretable representation of preferences at each iteration. These rules are then transformed into constraints of the optimization problem, favouring “Good” and avoiding “Not good” solutions in subsequent iterations, thereby guiding convergence toward Pareto-optimal regions aligned with the decision maker’s preferences.  {The proposed method uses the induced decision rules directly as the operational preference model rather than aggregating them into a numerical preference score. The same natural-language ``if--then'' rules, induced from classified solutions and expressing arguments for or against the selection of Pareto-optimal solutions, are used consistently for preference modelling, optimization, and explanation of the generated solutions. This provides a unified and inherently interpretable framework for interactive multiobjective decision aiding.} The decision phase operates in two settings: (A) classification of all solutions in the sub-sample, or (B) classification of a single solution selected via active learning. Computational experiments with a simulated decision maker show faster convergence in setting B, highlighting the value of interactive optimization, preference learning, active learning, and rule interpretability in multiobjective decision support.

\vspace{0.3 cm}

\end{resumeT}

\pagenumbering{arabic} 
\vspace{12pt}

\section{Introduction}
In many real-world decision contexts, optimization is not merely a computational task aimed at generating Pareto-optimal solutions, but rather a cognitive process in which a human decision maker (DM) progressively learns about trade-offs, refines preferences, and converges toward a satisfactory compromise. From this viewpoint, optimization becomes part of a broader paradigm that we refer to as \emph{Artificial Intelligence for Decision Aiding} (AIDA). Within AIDA, artificial intelligence methods are designed to assist and structure the decision process, maintaining the human DM in the loop and ensuring transparency, controllability, and cognitive alignment between the model and the user.  {This approach appears in many references under four neighboring labels: AI and multicriteria decision aiding, intelligent decision support, human–AI decision making, and preference learning. See, for example,  \citep{DoumposGrigoroudis2013}, \citep{CorrenteEtAl2013},  \citep{LaiEtAl2023HumanAIDecisionMaking}, and \citep{EykeRoman2024}.  AIDA is not intended as an alternative to Multiple Criteria Decision Analysis (MCDA), which remains the methodological foundation for decision problems involving multiple conflicting criteria. Rather, it highlights the increasing integration of AI-based learning, preference modeling, and interaction with the DM within decision-aiding processes, with particular attention to transparency, controllability, and interpretability.} While explainability is often understood as a post-hoc justification of opaque models, interpretability refers to intrinsically transparent representations whose structure and logic are directly accessible to the decision maker (Rudin, 2019). In the context of multiobjective optimization, however, interpretability has not yet been formalized as a structural property of the preference model guiding the exploration of the Pareto front.  {In this paper, we use the notion of \emph{Interpretable Interactive Multiobjective Optimization} (IIMOO) to underline the interpretable preference-guided feature of the interactive MOO procedure. In the proposed method, interpretability concerns not only the symbolic representation of the DM’s preferences by decision rules, but also the explicit transformation of these rules into constraints that guide the generation of subsequent Pareto-optimal solutions. Using an interpretable preference model, the method progressively explores and reduces the Pareto front in an intelligible and cognitively manageable way, allowing the DM to understand how elicited preference information affects the subsequent search process. Interpretability is thus not an auxiliary feature, but a defining property of the IIMOO.}

The methodology proposed in this work constitutes a concrete instance of IIMOO within the AIDA paradigm. The DM’s holistic judgments are translated into dominance-based decision rules, which are subsequently converted into explicit constraints of the mathematical programming problem. In this way, the preference model guiding the search over the Pareto front is symbolic, transparent, and directly inspectable by the DM.

Formally, without loss of generality, the multiobjective optimization (MOO) problem is defined as follows:
\begin{equation}
\label{MOO}
\mbox{minimize} \ \ \boldsymbol{f}(\boldsymbol{x}) = (f_1(\boldsymbol{x}), f_2(\boldsymbol{x}),\dots,f_n(\boldsymbol{x})) \ \
\mbox{subject to} \ \ 
\boldsymbol{x} \in \boldsymbol{D} \subset \mathbb{R}^m,  
\end{equation}
where $f_i, \ i=1,\dots,n$, $n\geq 2$, are real-valued objective functions of the vector of variables $\boldsymbol{x}=(x_1, x_2,\dots,x_m)$ belonging to the feasible region $\boldsymbol{D} \subset \mathbb{R}^m$.  {The feasible region $\boldsymbol{D}$ is initially defined by the constraints of the original MOO problem. During the interactive process, the decision rules representing the DM's preferences are transformed into constraints on particular objective function values present in the decision rules. The role of the new constraints is to generate new Pareto-optimal solutions which will converge to a region consistent with the DM's expressed preferences.} In general, due to the conflicting nature of the objectives, problem~(\ref{MOO}) does not admit an optimal solution that simultaneously attains minimal values for all objective functions. Instead, it is reasonable to seek the best-compromise solution among the Pareto-optimal ones. Pareto optimality of a solution $\boldsymbol{x} \in \boldsymbol{D}$ implies that there exists no other solution in $\boldsymbol{D}$ that can improve any of its objective values without deteriorating at least one other objective. The objective function vector $\boldsymbol{f}(\boldsymbol{x})$ maps the feasible set $\boldsymbol{D}$ onto its image $\boldsymbol{Z}$ in the objective space. Since Pareto-optimal solutions are typically located on the boundary of the set $\boldsymbol{Z}$, they are said to form the Pareto front. The Pareto front represents all possible trade-offs between objectives. 

 {Apart from two- or at most three-objective MOO problems, it is very difficult to visualize the whole set of Pareto-optimal solutions from which the DM could select the solution that provides a satisfactory compromise among the objectives. In any case, even when the Pareto front can be visualized, this alone is insufficient to identify the most preferred solution, since its selection inherently depends on the DM’s preferences, which, in general, cannot be inferred solely from the geometry of the Pareto front.
 } 
A classic example is provided by portfolio optimization, where the efficient frontier in the expected return--variance space can be visualized \citep{Markowitz1952}. Despite this, selecting a single portfolio requires additional preference information, typically represented through a utility function reflecting the DM’s attitude toward risk \citep{pratt1964}. 
Moreover, several approaches in the financial literature explicitly extend the classical model by introducing multiple criteria that better capture the DM’s perception of risk and return. For instance, \citep{GrecoMatarazzoSlowinski2013} reformulated the portfolio selection problem in a multicriteria decision aiding framework by considering quantile-based performance indicators.  {This further illustrates that, even when the Pareto front can be visualized, effective decision support still requires an explicit representation of the DM's preferences.} 
More generally, in multiple criteria decision making, Pareto efficiency is only a necessary condition for optimality, and preference information is required to discriminate among efficient solutions \citep{KeeneyRaiffa1976,Miettinen1999}. Therefore, visualization can support the understanding of trade-offs, but it is not sufficient for identifying a satisfactory compromise solution.

 {For this reason, interactive procedures have been proposed for MOO \citep{MiettinenRuizWierzbicki2008}.  A common interaction pattern of interactive MOO consists of alternating stages of calculation and decision.} In mathematical programming–based MOO, the initial calculation stage typically yields a first sample of candidate solutions from the Pareto-optimal set or its approximation. This sample is presented to the DM in the decision stage.  {This stage involves a dialogue with the DM, during which they evaluate the presented solutions and, in return, express their preferences.}
This information is then incorporated into the subsequent calculation stage to generate a new sample of candidate solutions, with the aim of providing solutions that better fit the DM’s preferences. The search terminates when the DM identifies, among the candidate solutions, one that yields a satisfactory compromise among objective function values, or when the DM concludes that no such solution exists under the current problem setting. The convergence of interactive procedures is of a psychological rather than mathematical nature \citep{Vincke1992}. 

In this paper, we adopt the above interactive perspective, with particular attention to limiting the cognitive effort required from the DM and ensuring easily interpretable feedback between the elicited preference information and the preference model used in the subsequent calculation stage.  {Obviously, the mere involvement of a DM in the interaction loop does not make an interactive MOO method explainable. As observed by \citep{misitano2025explainability}, explanations should have an explicit decision-support purpose and should help the DM understand relevant aspects of the interactive solution process. Building on this view, we argue that an interpretable connection is needed between the preference information elicited from the DM, its representation in the preference model, and the solutions generated in the subsequent calculation stage.}

Remark that the preference information provided by the DM in the decision stage is also an indispensable component of methods supporting Multiple Criteria Decision Analysis (MCDA) (for updated state-of-the-art surveys see \citep{GrecoEhrgottFigueira2016} and \citep{greco2024fifty}). From a semantic point of view, criterion and objective function mean the same because both are used to assess the quality of alternative solutions. 

A comprehensive review of the evolution of methods applied to MOO over the last fifty years has been recently presented in \citep{EKKD2026}. According to another recent survey \cite{AMR2021}, interactive methods rely on different types of preference information elicited from the DM at each iteration. They list six types of preference information:
\vspace{-3pt}
\begin{itemize}
    \setlength{\itemsep}{2pt}
    \setlength{\parskip}{0pt}
    \item{} pairwise comparisons or classifications of some Pareto-optimal solutions,
    \item{} local tradeoffs when moving from one Pareto-optimal solution to another,
    \item{} aspiration and/or reservation levels defining reference points in the objective space,
    \item{} classification of objective functions into those to be improved, those that are satisfactory, and those that may be impaired,
    \item{} weights of an assumed aggregation function,
    \item{} bounds for certain objectives, while trying to improve the others as much as possible.
\end{itemize}
\vspace{-3pt}

 {Another element that differentiates interactive methods involving a DM's preference model is the type of this model learned from the elicited preference information and subsequently used in the calculation stage.} Three types of preference models are commonly encountered in interactive methods: 
\vspace{-3pt}
\begin{itemize}
    \setlength{\itemsep}{2pt}
    \setlength{\parskip}{0pt}
    \item{} value functions, also called scalarizing functions,
    \item{} outranking relations,
    \item{} sets of ``if--then'' decision rules.
\end{itemize}
\vspace{-3pt}
An axiomatic comparison of these models shows that the rule-based model is the most general, as it requires the weakest assumptions to construct a representation of the DM’s preferences \citep{SlowinskiGrecoMatarazzo2002,greco2004axiomatic}.
 
Interactive methods have proven to be viable approaches to MOO, as they enable the DM to learn about the trade-offs involved, the set of available solutions, and the realism of their expectations. Indeed, as observed by \cite{BeltonEtAl2008}, during the interactive process, both the DM and the model learn from one iteration to the next.

To make the learning process efficient, interactive methods must satisfy two conditions. On the one hand, the preference information elicited from the DM should not impose an excessive cognitive burden; on the other hand, the preference model constructed from this information should be interpretable to the DM, so that they can be confident that their preferences are faithfully represented.  {Our experience indicates that interactive methods requiring a great cognitive effort from a DM in the decision stage fail to be accepted.} The survey \citep{greco2024fifty} explains this rejection and shows that decision support methods that involve the DM in the interaction loop tend to rely on holistic preference information within a regression-based paradigm. The holistic type of preference information is the first of the six listed above.

In ordinal regression \citep{JacquetLagrezeSiskos1982} and its extension, robust ordinal regression \citep{GrecoMousseauSlowinski2008}, the set of instances of a preference model consistent with the provided holistic preference information is first identified and then applied to the entire set of candidate solutions. The regression paradigm emphasizes the discovery of intentions as an interpretation of actions rather than as a prior position, which was called by March the posterior rationality \citep{March1978}. It is also consistent with the inductive learning used in artificial intelligence approaches \citep{RussellNorvig2020}. 

Successful applications of regression-based preference learning from holistic preference information in interactive evolutionary multiobjective optimization are demonstrated by the NEMO methods described in \citep{BrankeEtAl2010, BrankeEtAl2016}. The NEMO methods assume a value function preference model.  {Another relevant method is INFRINGER proposed by \citet{misitano2020beliefrules}, in which a belief-rule-based system is adaptively trained from pairwise comparisons of Pareto-optimal solutions to model the DM’s value function. Belief rules provide an interpretable representation of the learned preferences. Decision-tree-based preference learning has also been considered in interactive evolutionary multiobjective optimization, where \citet{shavarani2023decisiontree} train a decision tree using pairwise comparisons derived from rankings of intermediate solutions and employ the learned model to guide the evolutionary search. The trained decision tree predicts the outcomes of pairwise comparisons between solutions in the current population, which are then converted into scores that replace the crowding-distance measure in NSGA-II.}
Subsequently, in the interactive evolutionary multiobjective optimization method XIMEA-DRSA, a set of ``if--then'' decision rules is learned from holistic preference information provided in the form of binary classifications of solutions selected from the current population \citep{CorrenteEtAl2024}. The logical preference models have the advantage of straightforward interpretability, providing meaningful support to the user’s learning process \citep{rudin2019stop}. In this way, mutual learning of the model and the user is fully realized, contributing to the psychological convergence of the interactive procedure. 

In the present paper, we also apply ``if--then'' decision rules as a DM's preference model, however, in the mathematical programming-based interactive procedure. The holistic preference information provided by the DM in the decision stage is similar to XIMEA-DRSA - classifications of some Pareto-optimal solutions as ``Good'' and ``Not good''. In the proposed procedure, there are two important novelties compared to existing interactive MOO procedures:
\vspace{-3pt}  
\begin{enumerate}
    \setlength{\itemsep}{2pt}
    \setlength{\parskip}{0pt}
    \item smart conversion of the decision rules summarizing DM's preferences expressed through classification examples into constraints of the mathematical programming model of MOO,
    \item active learning selection of the Pareto-optimal solutions from the current sample to be classified by the DM. 
\end{enumerate}
\vspace{-3pt}

Regarding (i), we employ dominance-based decision rules derived using the Dominance-based Rough Set Approach (DRSA) \citep{GrecoMatarazzoSlowinski2001}.
Each decision rule is composed of a condition part and a decision part. The condition part consists of a conjunction of elementary conditions on selected objective function values, while the decision part assigns a solution satisfying the condition part to the class ``Good'' or ``Not good''. 
Since these rules represent local preferences of the DM, it is reasonable to translate their elementary conditions into mathematical programming constraints of the MOO in the subsequent calculation stage. In this way, the newly generated Pareto-optimal solutions can be required to satisfy at least one of the ``Good'' class rules while not satisfying any of the ``Not good'' class rules. This idea was first proposed in \citep{Greco2008}; however, in the conversion of preferences into mathematical programming constraints of the MOO, only a single ``Good'' class rule selected by the decision maker was used. In this work, we propose an original way of converting all decision rules into constraints of the MOO.

Regarding (ii), a straightforward way of organizing the interaction with the DM is to request the classification of six to nine Pareto-optimal solutions from a sample representing the current region of the Pareto front. Therefore, in this work, we propose an active learning procedure that selects one Pareto-optimal solution from the current sample, which, regardless of the (unknown) classification by the DM, ensures the greatest expected reduction in the space of admissible solutions. 
To this purpose, we introduce an indicator, called the \textit{Current Preference-based Pareto Front Measure} (CPPFM), which provides a quantitative approximation of the extent of the Pareto-optimal solutions consistent with the preference information elicited from the DM. The current preference-based Pareto front is reshaped through the incorporation of additional preference constraints, reflecting the progressive refinement of the DM’s understanding of admissible trade-offs. It is important to distinguish CPPFM from the classical hypervolume indicator used in evolutionary multiobjective optimization: the classical hypervolume measures the portion of the objective space dominated by a set of solutions with respect to a reference point, whereas CPPFM evaluates the extent of the preference-based region of the Pareto front reduced by explicitly articulated and interpretable decision rules, without relying on dominance-based volume computation.  {More generally, within the framework of IIMOO, CPPFM provides a quantitative proxy for the progressive cognitive focusing of the DM, induced by the interaction, on an increasingly limited region of the objective space.}

Although the idea of active learning has been employed in interactive multiobjective optimization, the existing approaches are restricted to value function preference models \citep{Zuluaga13, dewancker2016, ozaki2023}.

 {While XIMEA-DRSA and the present method both employ DRSA decision rules to represent the DM’s preferences, their search mechanisms and the roles played by the rules are substantially different. XIMEA-DRSA is designed to search the solution space evolutionarily and consists of the iterative improvement of a population of solutions with the aim of approaching the Pareto front. The evolutionary search is combined with preference modeling based on preference information provided every 20 or 50 iterations, so as to focus the evolutionary effort on a preferred region of the Pareto front.
By contrast, in the method presented in the current paper, the Pareto front is first identified using a sampling procedure, then the obtained sample is filtered to extract a few diversified Pareto-optimal solutions presented to the DM for classification into ``Good'' and ``Not good''. Decision rules induced from this preference information iteratively guide the generation of new samples of representative solutions from a progressively restricted region of the Pareto front.
The core engines of the two methods are therefore very different. Their common element is the use of a preference model expressed in the form of decision rules. However, the rules play entirely different roles in the respective search procedures. In XIMEA-DRSA, they influence the ordering of parent solutions during recombination. In the method presented in the current paper, they are converted into constraints of the multiobjective optimization problem and are used to generate a new sample of Pareto-optimal solutions from a more preferred region of the Pareto front.}

 {From the perspective of preference modelling, the difference between XIMEA-DRSA and the present method is particularly significant. In the present method, the induced decision rules are not aggregated into a numerical score used to rank candidate solutions, as in XIMEA-DRSA. Rather, they constitute the preference model itself and are interpreted directly as logical preference statements defining the admissible region of the Pareto front. A solution is considered admissible if it satisfies at least one accepted ``Good'' class rule and violates none of the accepted ``Not good'' class rules. Consequently, favourable evidence cannot compensate for the violation of a negative rule. This logical use of decision rules preserves the non-compensatory character of the preference model and enhances its interpretability, since each acceptance or rejection can be explained directly by the corresponding decision rules rather than by an aggregated preference score.
}

The paper is organized as follows. In Section~\ref{sec:Explanation}, we explain the methodology of the proposed interactive procedure by means of a didactic example. This section is composed of three parts: in Subsection~\ref{sec:block-scheme}, we present the flowchart of the procedure; in Subsection~\ref{sec:molp-model}, we formulate a hypothetical production planning problem; and in Subsection~\ref{sec:didactic}, we apply the procedure to this problem and comment on its individual steps. 

Section~\ref{sec:procedure} includes Subsection~\ref{sec:Pseudocode}, which presents the pseudocode of the procedure, Subsection~\ref{sec:Max--min}, which details the Max--min filtering and selection of representative solutions, Subsection~\ref{sec:Big-M}, which explains the conversion of decision rules into mathematical programming constraints, and Subsection~\ref{sec:AL}, which describes the active learning step of the procedure. 

The computational experiments with the proposed procedure are reported in Section~\ref{sec:experiments}. First, Subsection~\ref{sec:exp_benchmarks} describes three real-world benchmark problems drawn from the literature, which are MOO problems with three, five, and seven objective functions. Their exact formulations are provided in  {Appendix A of the Supplementary Material}. In Subsection~\ref{sec:utility}, we characterize the simulated decision maker used in the computational experiments. Subsection~\ref{sec:interaction} describes two interaction settings considered in the experiments: setting~A, with samples of representative Pareto-optimal solutions fully labeled by the decision maker, and setting~B, with active learning–based selection of a representative Pareto-optimal solution to be labeled by the decision maker. Experimental results and a comparison of the two interaction settings for the three benchmark problems are reported in Subsection~\ref{sec:results}. Additional data and figures are provided in  {Appendix B of the Supplementary Material}. 

Section~\ref{sec:discussion} discusses the results. Finally, Section~\ref{sec:conclusions} draws conclusions and outlines directions for further research.

\section{Explanation of the Methodology Through a Didactic Example}
\label{sec:Explanation}
 {In this section, we illustrate the proposed interactive multiobjective optimization procedure through a didactic example. The purpose of this example is to provide an intuitive understanding of the main process underlying the methodology. First, we introduce the overall flowchart of the procedure. Next, we formulate a multiobjective production planning problem used as an illustrative example. Finally, we demonstrate how the proposed procedure operates step by step on this problem.}

\subsection{Flowchart of the proposed interactive multi-objective optimization procedure}
\label{sec:block-scheme}

\begin{figure}
\centering
\includegraphics[width=1.0\linewidth]{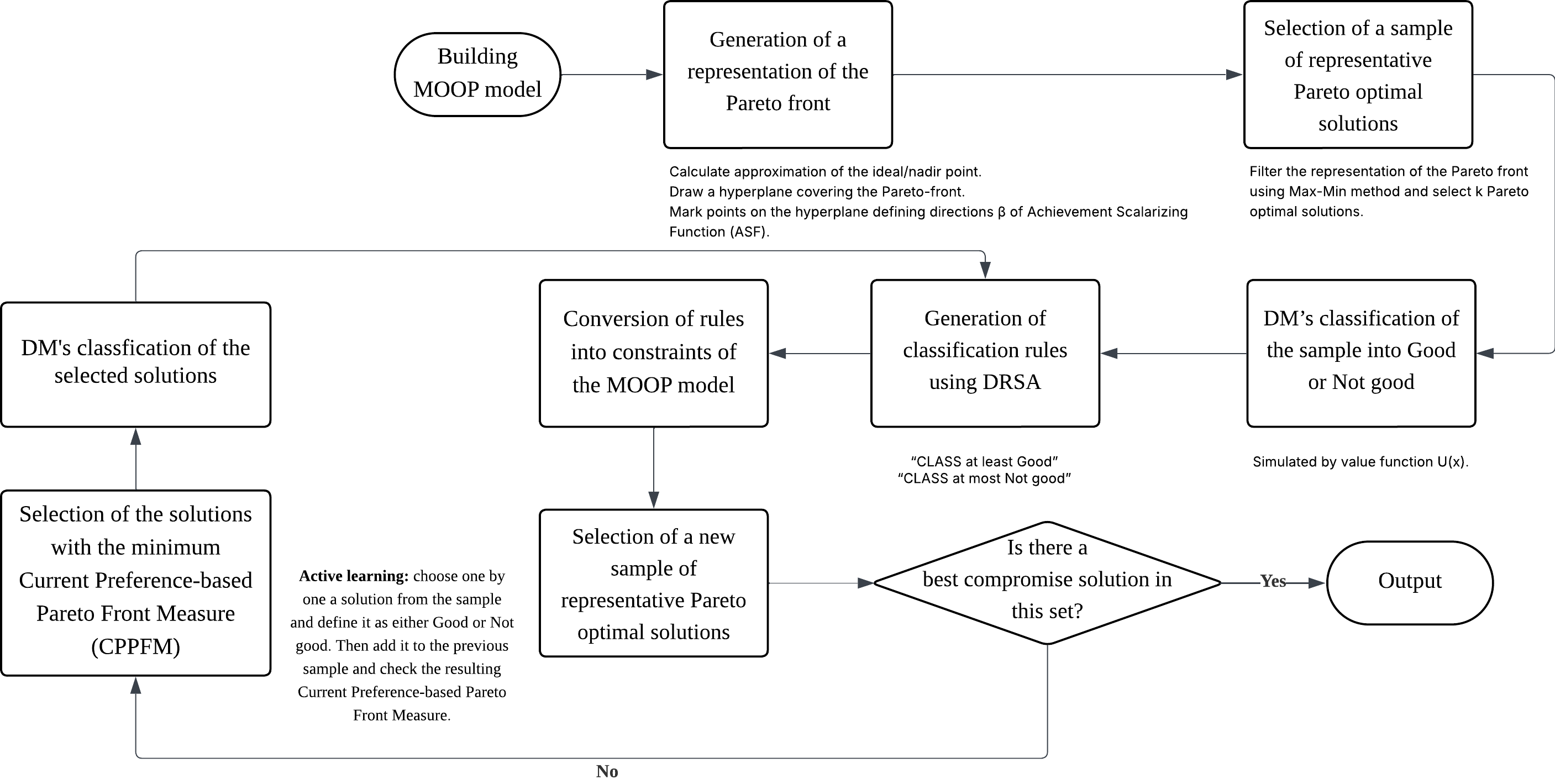}
\caption{\label{fig:Scheme} Flowchart of the interactive multi-objective optimization procedure.}
\end{figure}

In \autoref{fig:Scheme}, we present the flowchart of the proposed methodology, which will be first explained through a didactic example and then presented as commented pseudocode. 

\subsection{Multi-objective linear programming model of a production planning problem}
\label{sec:molp-model}

As a didactic example,  {we consider a multi-objective linear} programming (MOLP) model designed for production planning in a manufacturing context. The model features four decision variables, four conflicting objectives, and a set of eight linear constraints reflecting resource capacity, material availability, and strategic goals.

\subsubsection{Decision variables and objectives}

The vector of decision variables $\boldsymbol{x} = (x_1, x_2, x_3, x_4)$ represents the weekly production quantities of four distinct products ($P_1$ to $P_4$).

The production plan aims to simultaneously optimize the following four objectives:

\begin{enumerate}
    \item \textbf{Maximize total profit:} A financial measure representing the net margin.
    \[
    \text{Maximize } f_1(\boldsymbol{x}) = 15x_1 + 12x_2 + 18x_3 + 10x_4
    \]
    \item \textbf{Maximize total revenue:} Crucial for liquidity and short-term financial management.
    \[
    \text{Maximize } f_2(\boldsymbol{x}) = 25x_1 + 20x_2 + 30x_3 + 18x_4
    \]
    \item \textbf{Minimize total labor hours:} A cost-control measure, minimizing the use of a key variable resource.
    \[
    \text{Minimize } f_3(\boldsymbol{x}) = 2x_1 + 3x_2 + 1.5x_3 + 2.5x_4
    \]
    \item \textbf{Minimize environmental impact:} A sustainability goal, reducing overall negative ecological footprint.
    \[
    \text{Minimize } f_4(\boldsymbol{x}) = 0.8x_1 + 1.2x_2 + 0.5x_3 + 1.5x_4
    \]
\end{enumerate}

\subsubsection{The multi-objective optimization problem}

The complete MOLP formulation of the production planning problem is stated as follows:
$$
\text{Optimize } \boldsymbol{f}(\boldsymbol{x}) = \begin{pmatrix} \text{Max } f_1(\boldsymbol{x}) \\ \text{Max } f_2(\boldsymbol{x}) \\ \text{Min } f_3(\boldsymbol{x}) \\ \text{Min } f_4(\boldsymbol{x}) \end{pmatrix}
$$

subject to constraints:

\begin{enumerate}
    \item \textbf{Machinery capacity (3 constraints):} Production time limits for three key machines ($A, B, C$) in hours.
    \begin{align*}
        \text{Machine A: \ } & 0.5x_1 + 1.0x_2 + 0.8x_3 + 1.5x_4 \le 180 \\
        \text{Machine B: \ } & 1.2x_1 + 0.6x_2 + 1.0x_3 + 0.5x_4 \le 140 \\
        \text{Machine C: \ } & 0.3x_1 + 0.8x_2 + 0.5x_3 + 1.0x_4 \le 120
    \end{align*}
    
    \item \textbf{Raw material availability (3 constraints):} Consumption limits for three raw materials ($MP_1, MP_2, MP_3$) in kg.
    \begin{align*}
        \text{Material 1: \ } & 4.0x_1 + 2.0x_2 + 3.0x_3 + 1.0x_4 \le 800 \\
        \text{Material 2: \ } & 1.0x_1 + 1.5x_2 + 2.0x_3 + 0.5x_4 \le 450 \\
        \text{Material 3: \ } & 0.5x_1 + 0.4x_2 + 0.3x_3 + 0.2x_4 \le 150
    \end{align*}
    
    \item \textbf{Market and strategic constraints (3 constraints):}
    \begin{align*}
		\text{Minimum Demand: \ } & x_1 \ge 20 \\
        \text{Minimum Demand: \ } & x_3 \ge 100 \\
        \text{Production Balance: } & x_1 - x_4 \le 50
    \end{align*}
    
    \item \textbf{Non-negativity constraint:}
    \[
    x_1, x_2, x_3, x_4 \ge 0
    \]
\end{enumerate}

\subsection{Application of the proposed procedure on the example of production planning problem}
\label{sec:didactic}

According to the flowchart presented in \autoref{fig:Scheme}, we start by identifying a set of representative Pareto-optimal solutions to be presented to the DM in order to obtain preferential information expressed through the evaluation of the proposed solutions.  {The procedure used to generate the representative set is described below.} In this example, we consider evaluations in terms of classification into ``Good'' and ``Not good'' solutions. 

We will simulate the evaluations of an artificial DM assuming the use of a value function $U(\cdot)$ and a threshold $\rho$. A solution $\boldsymbol{x}$ is judged as ``Good'' if $U(\boldsymbol{x}) \ge \rho$, and as ``Not good'' otherwise. The determination of the value function $U(\cdot)$ and the threshold $\rho$ will be discussed later. Naturally, both the value function and the threshold $\rho$ are unknown to the optimization algorithm. The first set of representative Pareto-optimal solutions, along with the judgments obtained from the DM, are reported in Table~\ref{Solutions_1}.

Let $X$ be the set of feasible solutions to our problem. Let us also assume that the maximized objectives $f_1$ and $f_2$ are minimized with a negative sign. The Ideal point is defined by extreme Pareto-optimal solutions as $\boldsymbol{z}^{\ast}=(z^{*}_1,\dots,z^{*}_n)$ with $z^{*}_i=\min_{\boldsymbol{x} \in X} f_i(\boldsymbol{x})$ for $i=1,\dots,n$. The extreme Pareto-optimal solutions are $\boldsymbol{x}^i= \arg \min_{\boldsymbol{x} \in X} f_i(\boldsymbol{x})$ for $i=1,\dots,n$.  The pseudo-Nadir point is computed as 
$\tilde{\boldsymbol{z}}=(\tilde z_1,\dots,\tilde z_n)
$ with $\tilde z_j=\max_{i=1,\dots,n} f_j(\boldsymbol{x}^i)$ for $j=1,\dots,n$. The Ideal point of the problem is given by 
\begin{center}
$z^{*}_1=f_1(\boldsymbol{x^1})=2420$, $z^{*}_2=f_2(\boldsymbol{x^2})=4076$, $z^{*}_3=f_3(\boldsymbol{x^3})=190$, 
$z^{*}_4=f_4(\boldsymbol{x^4})=66$,
\end{center}

\noindent and the pseudo-Nadir point is given by
\begin{center}
$\tilde z_1 = 2100$, 
$\tilde z_2 = 3500$, 
$\tilde z_3 = 270$, 
$\tilde z_4 = 114$. 
\end{center}

Next, we define a hyperplane spanned over the Pareto front and passing through the extreme Pareto-optimal solutions that define the Ideal and pseudo-Nadir points.  On this hyperplane, we mark several regularly distributed points - each such point and the Ideal point define a direction in the objective space corresponding to the weight vector $\boldsymbol{\beta} \in \mathbb{R}^n_{\ge 0}$ of the following Achievement Scalarizing Function (ASF):

\begin{equation}
 {
ASF(\boldsymbol{x})=\max_{i=1,\ldots,n} \{\beta_i (f_i(\boldsymbol{x}) - z^*_i)\}
+ \varepsilon \sum_{i=1}^n \beta_i (f_i(\boldsymbol{x}) - z^*_i)
}
\end{equation}

where $\varepsilon$  is a small positive number and $\boldsymbol{\beta} = (\beta_1,\dots,\beta_n)$ and $\sum_{i=1}^{n}\beta_i = 1$. The weight vectors $\boldsymbol{\beta}$ are generated on a grid of the hyperplane with step size $\delta$, according to the procedure of \citep{das1998normal}.

In our example, we set $n=4$ and $\delta = 1/8$, so that we get 165 vectors $\boldsymbol{\beta}$. In result of minimizing the Achievement Scalarizing Function (ASF) on the set $X$ of feasible solutions, we get a set $\mathcal{S}$ composed of the same number of Pareto-optimal points (not all of them different, in general).

The set $\mathcal{S}$ is then normalized objective-wise and filtered using the max--min dispersion model, which will be explained in Subsection \ref{sec:Max--min}, to select a representative subset of Pareto-optimal solutions $S^{(0)}$ of fixed size $k$.  {When fixing the value of $k$, we took into account two conflicting requirements: on the one hand, the sample should be sufficiently rich to show the DM the possible tradeoffs within the considered Pareto region, and on the other hand, the number of solutions in the sample should not exceed the usual limits of human cognitive capacity. Following Miller’s well-known observation \citep{Miller1956} that humans are able to assess about $7\pm 2$ items, we decided to set $k=9$. Additional experiments, not reported in this paper, confirmed that this value provides a reasonable compromise between these two conflicting requirements.} The subset $S^{(0)}$ forms the initial set of solutions presented to the DM.

To simulate the DM’s judgments of solutions in the set $S^{(0)}$ as “Good” or “Not good,” we employ a value function $U(\cdot)$ defined using the Ideal point and the pseudo-Nadir identified in the first step. In the next iterations of our procedure, the general form of this function will remain unchanged. Value function $U(\cdot)$ assigns to each solution $\boldsymbol{x}$ the evaluation
\[
U(\boldsymbol{x})=
\]
\begin{equation}
\displaystyle{
\frac{\left(f_1(\boldsymbol{x})-\tilde z_1\right)}
{\left(z^*_1-\tilde z_1\right)}
\cdot
\frac{\left(f_2(\boldsymbol{x})-\tilde z_2\right)}
{\left(z^*_2-\tilde z_2\right)}
\cdot
\frac{\left(\tilde z_3-f_3(\boldsymbol{x})\right)}
{\left(\tilde z_3-z^*_3\right)}
\cdot
\frac{\left(\tilde z_4-f_4(\boldsymbol{x})\right)}
{\left(\tilde z_4-z^*_4\right)}
}
\end{equation}

that is,
\[
U(\boldsymbol{x})=
\]
\begin{equation}
\displaystyle{\frac{\left(f_1(\boldsymbol{{x}})-2100.00\right)}{\left(2420.00-2100.00\right)}\cdot\frac{\left(f_2(\boldsymbol{{x}})-3500.00\right)}{\left(4076.00-3500.00\right)}\cdot\frac{\left(270.00-f_3(\boldsymbol{{x}})\right)}{\left(270.00-190.00\right)}\cdot\frac{\left(114.00-f_4(\boldsymbol{{x}})\right)}{\left(114.00-66.00\right)}}.
\end{equation}

We assume that the DM considers a solution $\boldsymbol{x} \in S^{(0)}$ as ``Good'' if
\[
U(\boldsymbol{x}) \ge \rho = \underline{U} + \gamma (\overline{U} - \underline{U}),
\]
where $\underline{U} = \min\{U(\boldsymbol{y}) : \boldsymbol{y} \in S^{(0)}\}$, $\overline{U} = \max\{U(\boldsymbol{x}) : \boldsymbol{x} \in S^{(0)}\}$, and $\gamma = 1/4$. 
In subsequent iterations $t = 1, 2,\ldots$, when a representative subset of Pareto-optimal solutions $S^{(t)}$ is presented to the DM within the interactive procedure, we set $\gamma = 1/2$ for $t = 1$, $\gamma = 3/4$ for $t = 2$, $\gamma = 7/8$ for $t = 3$, and so on. In general, for $t \geq 1$, $\gamma = \frac{2^{t} - 1}{2^{t}}$. Otherwise, a solution $\boldsymbol{x} \in S^{(t)}$ is considered as ``Not good''. Note that both the value function $U(\cdot)$ and the threshold $\rho$ are unknown to the optimization algorithm.

\begin{table}[H]
\caption{Set $S^{(L)}$ of representative solutions with the DM's judgments.}
\label{Solutions_1}
\renewcommand{\arraystretch}{0.85}
\centering\footnotesize
\resizebox{0.55\textwidth}{!}{%
\begin{tabular}{|l|c|c|c|c|c|}
\hline
 & $f_1(\boldsymbol{x})$ & $f_2(\boldsymbol{x})$ & $f_3(\boldsymbol{x})$ & $f_4(\boldsymbol{x})$ & Class \\
\hline
$\boldsymbol{x}_1$ & 2100.00 & 3500.00 & 190.00 & 66.00  & Not good \\
$\boldsymbol{x}_2$ & 2365.85 & 3943.08 & 212.15 & 73.38  & Good \\
$\boldsymbol{x}_3$ & 2302.11 & 3836.84 & 206.84 & 71.61  & Good \\
$\boldsymbol{x}_4$ & 2400.00 & 4016.00 & 235.00 & 89.00  & Good \\
$\boldsymbol{x}_5$ & 2410.86 & 4048.57 & 254.00 & 102.57 & Not good \\
$\boldsymbol{x}_6$ & 2395.38 & 3992.31 & 226.92 & 79.54  & Good \\
$\boldsymbol{x}_7$ & 2420.00 & 4076.00 & 270.00 & 114.00 & Not good \\
$\boldsymbol{x}_8$ & 2410.86 & 4018.10 & 254.00 & 91.14  & Not good \\
$\boldsymbol{x}_9$ & 2420.00 & 4033.33 & 270.00 & 98.00  & Not good \\
\hline
\end{tabular}%
}
\end{table}

The set $S^{(0)}$ updated with DM's judgments $(\boldsymbol{x}, y)$, where $\boldsymbol{x}\in S^{(0)}$ and $y \in \{\text{Good}, \text{Not good}\}$, becomes the first labelled set $S^{(L)}$. It is shown in Table \ref{Solutions_1}.  {If, for some reason, a real DM were to refuse to label a solution or provide an ambiguous classification, we would exclude that solution from the preference information.} The following ``Good'' class decision rules have been induced from Table \ref{Solutions_1} using the Dominance-based Rough Set Approach:
\begin{itemize}
    \setlength{\itemsep}{2pt}
    \setlength{\parskip}{0pt}
	\item rule 1: if $f_1(\boldsymbol{x}) \ge 2365.85$ and $f_3(\boldsymbol{x}) \le 212.15$, then $\boldsymbol{x}$ is Good (supported by $\boldsymbol{x}_2$),
	\item rule 2: if $f_1(\boldsymbol{x}) \ge 2302.11$ and $f_3(\boldsymbol{x}) \le 206.84$, then $\boldsymbol{x}$ is Good (supported by $\boldsymbol{x}_3$),
	\item rule 3: if $f_1(\boldsymbol{x}) \ge 2400.00$ and $f_3(\boldsymbol{x}) \le 235.00$, then $\boldsymbol{x}$ is Good (supported by $\boldsymbol{x}_4$),
	\item rule 4: if $f_1(\boldsymbol{x}) \ge 2395.38$ and $f_3(\boldsymbol{x}) \le 226.92$, then $\boldsymbol{x}$ is Good (supported by $\boldsymbol{x}_6$),
	\item rule 5: if $f_1(\boldsymbol{x}) \ge 2365.85$ and $f_4(\boldsymbol{x}) \le 73.38$, then $\boldsymbol{x}$ is Good (supported by $\boldsymbol{x}_2$),
	\item rule 6: if $f_1(\boldsymbol{x}) \ge 2302.11$ and $f_4(\boldsymbol{x}) \le 71.61$, then $\boldsymbol{x}$ is Good (supported by $\boldsymbol{x}_3$),
	\item rule 7: if $f_1(\boldsymbol{x}) \ge 2400.00$ and $f_4(\boldsymbol{x}) \le 89.00$, then $\boldsymbol{x}$ is Good (supported by $\boldsymbol{x}_4$),
	\item rule 8: if $f_1(\boldsymbol{x}) \ge 2395.38$ and $f_4(\boldsymbol{x}) \le 79.54$, then $\boldsymbol{x}$ is Good (supported by $\boldsymbol{x}_6$),
	\item rule 9: if $f_2(\boldsymbol{x}) \ge 3943.08$ and $f_3(\boldsymbol{x}) \le 212.15$, then $\boldsymbol{x}$ is Good (supported by $\boldsymbol{x}_2$),
	\item rule 10: if $f_2(\boldsymbol{x}) \ge 3836.84$ and $f_3(\boldsymbol{x}) \le 206.84$, then $\boldsymbol{x}$ is Good (supported by $\boldsymbol{x}_3$),
	\item rule 11: if $f_2(\boldsymbol{x}) \ge 4016.00$ and $f_3(\boldsymbol{x}) \le 235.00$, then $\boldsymbol{x}$ is Good (supported by $\boldsymbol{x}_4$),
	\item rule 12: if $f_2(\boldsymbol{x}) \ge 3992.31$ and $f_3(\boldsymbol{x}) \le 226.92$, then $\boldsymbol{x}$ is Good (supported by $\boldsymbol{x}_6$),
	\item rule 13: if $f_2(\boldsymbol{x}) \ge 3943.08$ and $f_4(\boldsymbol{x}) \le 73.38$, then $\boldsymbol{x}$ is Good (supported by $\boldsymbol{x}_2$),
	\item rule 14: if $f_2(\boldsymbol{x}) \ge 3836.84$ and $f_4(\boldsymbol{x}) \le 71.61$, then $\boldsymbol{x}$ is Good (supported by $\boldsymbol{x}_3$),
	\item rule 15: if $f_2(\boldsymbol{x}) \ge 4016.00$ and $f_4(\boldsymbol{x}) \le 89.00$, then $\boldsymbol{x}$ is Good (supported by $\boldsymbol{x}_4$),
	\item rule 16: if $f_2(\boldsymbol{x}) \ge 3992.31$ and $f_4(\boldsymbol{x}) \le 79.54$, then $\boldsymbol{x}$ is Good (supported by $\boldsymbol{x}_6$).
\end{itemize}
Using the Dominance-based Rough Set Approach again, the following ``Not good'' class decision rules have been induced from Table \ref{Solutions_1} :
\begin{itemize}
    \setlength{\itemsep}{2pt}
    \setlength{\parskip}{0pt}
	\item rule 1: if $f_1(\boldsymbol{x}) \le 2100.00$, then $\boldsymbol{x}$ is Not good (supported by $\boldsymbol{x}_1$),
	\item rule 2: if $f_2(\boldsymbol{x}) \le 3500.00$, then $\boldsymbol{x}$ is Not good (supported by $\boldsymbol{x}_1$),
	\item rule 3: if $f_3(\boldsymbol{x}) \ge 254.00$ , then $\boldsymbol{x}$ is Not good (supported by $\boldsymbol{x}_5,\boldsymbol{x}_7,\boldsymbol{x}_8,\boldsymbol{x}_9$),
	\item rule 4: if $f_4(\boldsymbol{x}) \ge 91.14$ , then $\boldsymbol{x}$ is Not good (supported by $\boldsymbol{x}_5,\boldsymbol{x}_7,\boldsymbol{x}_8,\boldsymbol{x}_9$).
\end{itemize}

 {At this stage, the DM should decide whether all the rules or only a selected subset should be converted into constraints of the production-planning problem $\mathcal{M}$. The exclusion of some rules may be justified by their weak support. In the experiment involving an artificial DM, we convert all the above ``Good'' class and ``Not good'' class decision rules into constraints to focus the search on ``Good'' solutions and avoid ``Not good'' solutions in the next iteration.} Let's explain this conversion with the first ``Good'' class rule and the first ``Not good'' class rule. 

\vspace{0.2em}
\textbf{``Good'' class rule 1 (at least Good):}\\
if $f_1(\boldsymbol{x}) \ge 2365.85$ and $f_3(\boldsymbol{x}) \le 212.15$, then $\text{Class} \ge \text{Good}$.

\textbf{Converting ``Good'' class rule 1 into constraints:}\\
Introduce a binary variable $\delta_{G_1} \in \{0,1\}$ and a sufficiently large constant $M>0$.
Using the Big-$M$ formulation, solution $\boldsymbol{x}$ satisfies the rule whenever $\delta_{G}=1$:
\begin{equation}
f_1(\boldsymbol{x}) \ge 2365.85 - (1-\delta_{G_1})M,
\end{equation}
\begin{equation}
f_3(\boldsymbol{x}) \le 212.15 + (1-\delta_{G_1})M.
\end{equation}

To enforce that solution $\boldsymbol{x}$ satisfies at least one of the ``Good'' class rules $G_1, \dots, G_q$, we impose:
\begin{equation}
\sum_{i=1}^{q}\delta_{G_i} \ge 1.
\end{equation}

\textbf{``Not good'' class rule 1 (at most Not good):}\\
if $f_1(\boldsymbol{x}) \le 2100.00$, then $\text{Class} \le \text{Not good}$.

\textbf{Converting ``Not good'' class rule 1 into constraints:}\\
To avoid solutions that match the ``Not good'' class rule, we are using the Big-$M$ formulation, where $\varepsilon>0$ is a small constant, and $\delta_{N_1}\in\{0,1\}$. When $\delta_{N_1}=1$, the following constraint ensures that solution $\boldsymbol{x}$ does not satisfy the ``Not good'' class rule:
\begin{equation}
f_1(\boldsymbol{x}) \ge 2100.00 + \varepsilon - (1-\delta_{N_1})M,
\end{equation}
\begin{equation}
\delta_{N_1} = 1.
\end{equation}

\noindent In our example, we take $M=10^{6}$, and $\varepsilon=10^{-6}$.

The rationale for this conversion is that, in the new sample representing the Pareto front, we wish each Pareto-optimal solution to satisfy the constraints induced by at least one ``Good'' class rule, as well as the constraints ensuring that it matches none of the ``Not good'' class rules. In other words, for each solution in the Pareto front, there must be at least one reason or argument for it to be considered ``Good'' (this is obtained by satisfying at least one ``Good'' class rule), and no reason or argument for it to be considered ``Not good'' (this is ensured by not matching any ``Not good'' class rule).

After converting all decision rules into additional constraints of model $\mathcal{M}$, we update the approximation of the Pareto front by a new set of 165 Pareto-optimal solutions. Then, following the max--min filtering procedure presented in Subsection \ref{sec:Max--min}, we select from this set a representative sample of solutions $S^{(1)}$ of fixed size 9. $S^{(1)}$ constitutes the next set of Pareto-optimal solutions presented to the DM for a possible selection of the best-compromise solution. These solutions are shown in Table \ref{Solutions_2}.  Note that each of the nine solutions satisfies at least one Good rule, and none of them satisfies any Not good rule previously generated.  If the DM found the best-compromise solution in the representative sample $S^{(1)}$, then the procedure ends here. Otherwise, the \textbf{\textit{active learning}} stage begins. It aims to select, from set $S^{(1)}$, a solution that, on the basis of the DM’s judgment (``Good'' or ``Not good''), yields the greatest expected reduction of the Pareto front in the next iteration.  

\begin{table}[H]
\caption{Set $S^{(1)}$ of representative solutions at the end of the first iteration.}
\label{Solutions_2}
\renewcommand{\arraystretch}{0.85}
\centering\footnotesize
\resizebox{0.55\textwidth}{!}{%
\begin{tabular}{|l|c|c|c|c|c|}
\hline
 & $f_1(\boldsymbol{x})$ & $f_2(\boldsymbol{x})$ & $f_3(\boldsymbol{x})$ & $f_4(\boldsymbol{x})$ & Matching ``Good'' class rules\\
\hline
$\boldsymbol{x}_1'$ & 2392.10 & 3992.31 & 221.18 & 79.13 & \#12,16 \\
$\boldsymbol{x}_2'$ & 2395.38 & 4002.15 & 226.92 & 83.23 & \#4,12 \\
$\boldsymbol{x}_3'$ & 2394.05 & 3998.16 & 224.59 & 81.57 & \#12 \\
$\boldsymbol{x}_4'$ & 2400.00 & 4003.20 & 235.00 & 84.20 & \#3,7 \\ 
$\boldsymbol{x}_5'$ & 2400.00 & 4016.00 & 235.00 & 89.00 & \#3,7,11,15 \\
$\boldsymbol{x}_6'$ & 2395.39 & 3992.31 & 226.93 & 79.54 & \#8,16 \\
$\boldsymbol{x}_7'$ & 2403.77 & 4011.10 & 241.61 & 87.63 & \#7 \\
$\boldsymbol{x}_8'$ & 2407.50 & 4013.50 & 248.12 & 89.00 & \#7 \\
$\boldsymbol{x}_9'$ & 2403.16 & 4005.26 & 240.53 & 85.37 & \#7 \\

\hline
\end{tabular}%
}
\end{table}

At this stage, the solutions in $S^{(1)}$ are treated as \emph{candidates} to be incorporated into the current labelled set $S^{(L)}$ (Table~\ref{Solutions_1}). For each candidate solution $\boldsymbol{x}'\in S^{(1)}$, we consider two alternative classifications, namely that $\boldsymbol{x}'$ is labelled as ``Good'' or as ``Not good''. 
Accordingly, we construct two extended labelled sets by appending a candidate solution $\boldsymbol{x}$ to the labelled set $S^{(L)}$, each corresponding to a different classification of $\boldsymbol{x}'$.

For instance, let us take the third candidate solution $\boldsymbol{x}_3'$ in Table~\ref{Solutions_2} and assume that it is labelled as ``Good''. 
By appending this solution to the labelled set $S^{(L)}$ presented in Table~\ref{Solutions_1}, we obtain the updated labelled set $S^{(L)}_G$:
\[
S^{(L)}_{G} \leftarrow S^{(L)}\cup\{(\boldsymbol{x}_3',\text{Good})\}.
\]

\begin{table}[H]
\caption{Set $S^{(L)}_G$ of classified solutions, including $\boldsymbol{x}_{3}'$ classified as ``Good''.}
\label{Solutions_3}
\renewcommand{\arraystretch}{0.85}
\centering\footnotesize
\resizebox{0.5\textwidth}{!}{%
\begin{tabular}{|l|c|c|c|c|c|}
\hline
 & $f_1(\boldsymbol{x})$ & $f_2(\boldsymbol{x})$ & $f_3(\boldsymbol{x})$ & $f_4(\boldsymbol{x})$ & Class \\
\hline
$\boldsymbol{x}_1$ & 2100.00 & 3500.00 & 190.00 & 66.00  & Not good \\
$\boldsymbol{x}_2$ & 2365.85 & 3943.08 & 212.15 & 73.38  & Good \\
$\boldsymbol{x}_3$ & 2302.11 & 3836.84 & 206.84 & 71.61  & Good \\
$\boldsymbol{x}_4$ & 2400.00 & 4016.00 & 235.00 & 89.00  & Good \\
$\boldsymbol{x}_5$ & 2410.86 & 4048.57 & 254.00 & 102.57 & Not good \\
$\boldsymbol{x}_6$ & 2395.38 & 3992.31 & 226.92 & 79.54  & Good \\
$\boldsymbol{x}_7$ & 2420.00 & 4076.00 & 270.00 & 114.00 & Not good \\
$\boldsymbol{x}_8$ & 2410.86 & 4018.10 & 254.00 & 91.14  & Not good \\
$\boldsymbol{x}_9$ & 2420.00 & 4033.33 & 270.00 & 98.00  & Not good \\
$\boldsymbol{x}_{3}'$ & 2394.05 & 3998.16 & 224.59 & 81.57 & Good \\
\hline
\end{tabular}%
}
\end{table}

Then, the Dominance-based Rough Set Approach is used on the updated labelled set (Table~\ref{Solutions_3}) to induce a new set of decision rules. After converting these decision rules into additional constraints of the last model $\mathcal{M}$, we update the approximation of the Pareto front. Then, following the same max--min filtering procedure, we generate a new representative subset $S^{(2)}_G$ of Pareto-optimal solutions (Table \ref{Solutions_4}).

\begin{table}[H]
\caption{Set $S^{(2)}_G$ of representative solutions, assuming that $\boldsymbol{x}_{3}'$ is ``Good''.}
\label{Solutions_4}
\renewcommand{\arraystretch}{0.85}
\centering\footnotesize
\resizebox{0.4\textwidth}{!}{%
\begin{tabular}{|l|c|c|c|c|}
\hline
 & $f_1(\boldsymbol{x})$ & $f_2(\boldsymbol{x})$ & $f_3(\boldsymbol{x})$ & $f_4(\boldsymbol{x})$ \\
\hline
$\boldsymbol{x}_1''$ & 2392.10 & 3992.31 & 221.18 & 79.13  \\
$\boldsymbol{x}_2''$ & 2400.00 & 4016.00 & 235.00 & 89.00  \\
$\boldsymbol{x}_3''$ & 2400.00 & 4003.20 & 235.00 & 84.20  \\
$\boldsymbol{x}_4''$ & 2395.38 & 4002.15 & 226.92 & 83.23  \\
$\boldsymbol{x}_5''$ & 2395.38 & 3992.31 & 226.92 & 79.54  \\
$\boldsymbol{x}_6''$ & 2404.64 & 4007.73 & 243.12 & 86.48  \\
$\boldsymbol{x}_7''$ & 2398.09 & 3996.82 & 231.66 & 81.57  \\
$\boldsymbol{x}_8''$ & 2404.62 & 4014.46 & 243.08 & 89.00  \\
$\boldsymbol{x}_9''$ & 2408.00 & 4013.33 & 249.00 & 89.00  \\
\hline
\end{tabular}%
}
\end{table}

On the other hand, assuming that the third candidate solution $\boldsymbol{x}_3'$ from Table~\ref{Solutions_2} has been labelled as ``Not good'', we obtain another updated labelled set presented in Table~\ref{Solutions_5}. This set is now denoted by  $S^{(L)}_{NG}$, i.e.,
\[
S^{(L)}_{NG}\leftarrow S^{(L)}\cup\{(\boldsymbol{x}_3',\text{Not good})\}.
\]

\begin{table}[H]
\caption{Set $S^{(L)}_{NG}$ of classified solutions, including $\boldsymbol{x}_{3}'$ classified as ``Not good''.}
\label{Solutions_5}
\renewcommand{\arraystretch}{0.85}
\centering\footnotesize
\resizebox{0.5\textwidth}{!}{%
\begin{tabular}{|l|c|c|c|c|c|}
\hline
 & $f_1(\boldsymbol{x})$ & $f_2(\boldsymbol{x})$ & $f_3(\boldsymbol{x})$ & $f_4(\boldsymbol{x})$ & Class \\
\hline
$\boldsymbol{x}_1$ & 2100.00 & 3500.00 & 190.00 & 66.00  & Not good \\
$\boldsymbol{x}_2$ & 2365.85 & 3943.08 & 212.15 & 73.38  & Good \\
$\boldsymbol{x}_3$ & 2302.11 & 3836.84 & 206.84 & 71.61  & Good \\
$\boldsymbol{x}_4$ & 2400.00 & 4016.00 & 235.00 & 89.00  & Good \\
$\boldsymbol{x}_5$ & 2410.86 & 4048.57 & 254.00 & 102.57 & Not good \\
$\boldsymbol{x}_6$ & 2395.38 & 3992.31 & 226.92 & 79.54  & Good \\
$\boldsymbol{x}_7$ & 2420.00 & 4076.00 & 270.00 & 114.00 & Not good \\
$\boldsymbol{x}_8$ & 2410.86 & 4018.10 & 254.00 & 91.14  & Not good \\
$\boldsymbol{x}_9$ & 2420.00 & 4033.33 & 270.00 & 98.00  & Not good \\
$\boldsymbol{x}_{3}'$ & 2394.05 & 3998.16 & 224.59 & 81.57 & Not good \\
\hline
\end{tabular}%
}
\end{table}

Then, applying the same procedure as in the case of solution $\boldsymbol{x}_3'$ classified as ``Good'', we obtain a new representative subset $S^{(2)}_{NG}$ of Pareto-optimal solutions presented in Table \ref{Solutions_6}.

\begin{table}[H]
\caption{Set $S^{(2)}_{NG}$ of representative solutions, assuming that $\boldsymbol{x}_{3}'$ is ``Not good''.}
\label{Solutions_6}
\renewcommand{\arraystretch}{0.85}
\centering\footnotesize
\resizebox{0.4\textwidth}{!}{%
\begin{tabular}{|l|c|c|c|c|}
\hline
 & $f_1(\boldsymbol{x})$ & $f_2(\boldsymbol{x})$ & $f_3(\boldsymbol{x})$ & $f_4(\boldsymbol{x})$ \\
\hline
$\boldsymbol{x}_1''$ & 2392.10 & 3992.31 & 221.18 & 79.13  \\
$\boldsymbol{x}_2''$ & 2392.43 & 3993.30 & 221.76 & 79.54  \\
$\boldsymbol{x}_3''$ & 2392.43 & 3993.30 & 221.76 & 79.54  \\
$\boldsymbol{x}_4''$ & 2392.43 & 3993.30 & 221.76 & 79.54  \\
$\boldsymbol{x}_5''$ & 2392.43 & 3993.30 & 221.76 & 79.54  \\
$\boldsymbol{x}_6''$ & 2392.43 & 3993.30 & 221.76 & 79.54  \\
$\boldsymbol{x}_7''$ & 2392.43 & 3993.30 & 221.76 & 79.54  \\
$\boldsymbol{x}_8''$ & 2392.43 & 3993.30 & 221.76 & 79.54  \\
$\boldsymbol{x}_9''$ & 2392.43 & 3993.30 & 221.76 & 79.54  \\
\hline
\end{tabular}%
}
\end{table}


Continuing the active learning stage for candidate solution $\boldsymbol{x}_{3}'$, we estimate the Current Preference-based Pareto Front Measure (CPPFM) for the solutions in Tables \ref{Solutions_4} and \ref{Solutions_6}, under the two alternative classifications of $\boldsymbol{x}_{3}'$ as ``Good'' or ``Not good''.  

CPPFM is defined as the volume of the Minimal Hyperrectangle including the current Pareto Front and spanned by its Ideal and pseudo-Nadir points (MHPF), i.e., the hyperrectangle whose opposite vertices are the Ideal and pseudo-Nadir points of the reduced Pareto front determined by the decision rules representing the DM’s preferences at the current step of the procedure. 
Formally, we write
\[
\mathrm{CPPFM} = \mu(\mathrm{MHPF}).
\]
where \(\mu\) denotes the volume of the hyperrectangle.  
CPPFM provides an operational approximation of the effect of classifying the candidate solution \(\boldsymbol{x}_{3}'\) as ``Good'' or ``Not good'' on the current Pareto front.  {A detailed description of the procedure for estimating CPPFM and its use in guiding the active learning stage is provided in Subsection \ref{sec:AL}.}

From a decision-rule perspective, adding a ``Good'' class rule to the current set of rules can only enlarge or maintain the set of admissible Pareto-optimal solutions, as it qualifies additional solutions as ``Good'' when satisfied. Conversely, adding a ``Not good'' class rule can only reduce or maintain the set, excluding solutions that satisfy it. Symmetrically, removing a ``Good'' class rule reduces or maintains the set, while removing a ``Not good'' class rule enlarges or maintains it.  {The above property also explains why the proposed procedure should not be viewed as an automatic or irreversible pruning mechanism. The reduction of the preference-based Pareto front is driven only by the accepted ``Not good'' class rules, whereas the ``Good'' class rules provide additional positive arguments that may enlarge the admissible preference region. Furthermore, DM retains control over the pruning process by deciding which induced rules are accepted and translated into optimization constraints. Consequently, the evolution of the admissible region reflects the progressive incorporation of the DM's preference information rather than the unconditional elimination of Pareto-optimal solutions. Observe that the interaction proposed by our method is not based on specifying technical parameters, such as weights or trade-offs, but on easily understandable ``if--then'' decision rules expressed in natural language.}


Let us first consider the representative solutions presented in Table~\ref{Solutions_4}. 
Assuming that solution $\boldsymbol{x}_3'$ is labelled as ``Good'', we compute the Ideal point 
$\boldsymbol{z}^{\ast}$ and the pseudo-Nadir point $\tilde{\boldsymbol{z}}$ by taking the best and the worst objective values, respectively, over the representative set. Therefore, according to (\ref{size_PF}), the {CPPFM} in this case is
$$
\mu(\mathrm{MHPF})= \left(z^{\ast}_1-\tilde z_1\right)\cdot
\left(z^{\ast}_2-\tilde z_2\right)\cdot
\left(\tilde z_3-z^{\ast}_3\right)\cdot
\left(\tilde z_4-z^{\ast}_4\right)= 
$$
$$=(2408.00-2392.10)\cdot(4016.00-3992.00)\cdot(249.00-221.18)\cdot(89.00-79.13)
=103{,}427.60.
$$

On the other hand, considering the representative solutions from Table~\ref{Solutions_6} obtained under the assumption that solution $\boldsymbol{x}_3'$ has been classified as ``Not good'', we follow the same procedure and compute the CPPFM $\mu(\mathrm{MHPF}) = 0.08$.

For solution $\boldsymbol{x}_3'$, one can associate the expected size of the reduced Pareto front $\mu(\mathrm{MHPF})$, according to formula~(\ref{Emiu}), which combines the two CPPFMs  weighted by the probabilities of the DM’s judgments (“Good” or “Not good”) computed using the procedure detailed in Subsection \ref{sec:AL}:
\begin{equation}\label{eq:exp_mu_x3_num}
\mathbb{E}\!\left(\mu(\mathrm{MHPF}(\boldsymbol{x}_3'))\right)
=
p(\boldsymbol{x}_3'\rightarrow \text{Good})\cdot 103{,}427.60
+
p(\boldsymbol{x}_3'\rightarrow \text{Not good})\cdot 0.08 = 19341.0262,
\end{equation}
where $\mu(\mathrm{MHPF}(\boldsymbol{x_3^\prime}))$ denotes the Minimal Hyperectangle containing the Pareto Front after the solution $\boldsymbol{x_3^\prime}$ has been judged by the DM.  {The estimation of probabilities $p(\boldsymbol{x}_3'\rightarrow \text{Good})$ and $p(\boldsymbol{x}_3'\rightarrow \text{Not good})$ is explained in Subsection \ref{sec:AL}.} 
The above active learning procedure described for candidate solution $\boldsymbol{x}_3'$ is repeated for each solution $\boldsymbol{x}'\in S^{(1)}$, i.e., nine times. 
Then, we select a solution $\boldsymbol{x}^{(1)} \in S^{(1)}$ minimizing the expected CPPFM: 

\begin{equation}\label{eq:QuerySelection}
\boldsymbol{x}^{(1)}\in \arg\min_{\boldsymbol{x}'\in S^{(1)}}
\mathbb{E}\!\bigl(\mu(\mathrm{MHPF}(\boldsymbol{x}'))\bigr).
\end{equation}

Solution $\boldsymbol{x}^{(1)}$ is presented to the DM, who returns a label
$y^{(1)}\in\{\text{Good},\text{Not good}\}$ for this solution.
We then update the labelled set as
\[
S^{(L)}\gets S^{(L)}\cup\{(\boldsymbol{x}^{(1)},y^{(1)})\}.
\]

This ends the active learning step, and the procedure returns to the generation of decision rules for labelled solutions from the updated set $S^{(L)}$. 

In this example, solution $\boldsymbol{x}_3'$ from Table~\ref{Solutions_2} yields the smallest expected CPPFM, so it is appended to $S^{(L)}$. Using the assumed value function, the DM classifies this solution as ``Good''. As we have already considered both possible outcomes for the classification of solution $\boldsymbol{x}_3'$, the corresponding decision rules are known, as well as the new set of Pareto-optimal solutions satisfying the constraints induced by these rules. Since $S^{(2)}_{G}=S^{(2)}$, the nine representative solutions are those already shown in Table \ref{Solutions_4}. This concludes the first iteration.

If the DM can select a satisfactory compromise solution from the current representative set $S^{(2)}$, the procedure stops; otherwise, the algorithm proceeds to the second iteration.

 {It is worth noting that, as in many other interactive optimization
procedures, the present method allows the DM to backtrack and revise
previous judgments. For example, at this stage, the DM may realize that
the classification of a solution from sample $S^{(0)}$ should be changed.
The procedure should then be restarted using the corrected set $S^{(L)}$.
Since an artificial DM is used in the present experiment, we do not
illustrate such a backtracking scenario.}

We now continue the active learning step by considering candidate solutions from the set $S^{(2)}$ presented in Table~\ref{Solutions_4}. Similar to the first iteration, we take each candidate solution $\boldsymbol{x}''\in S^{(2)}$, and calculate the CPPFMs corresponding to their classifications as ``Good'' or ``Not good''. After that, we calculate the expected CPPFM for each such solution and choose the solution $\boldsymbol{x}^{(2)} \in S^{(2)}$ minimizing the expected CPPFM.

In this example, solution $\boldsymbol{x}_8''\in S^{(2)}$ is minimizing the expected CPPFM. Therefore, it is selected as $\boldsymbol{x}^{(2)}$, presented to the DM for evaluation, and added to the current set $S^{(L)}$. The DM classified this solution as ``Not good''.

Next, decision rules are generated from the current labelled set $S^{(L)}$ shown in Table \ref{Solutions_7}, and then converted to additional constraints of model $\mathcal{M}$. Table \ref{Solutions_8} shows nine representative solutions after the max-min filtering of the new set of Pareto-optimal solutions. This ends the second iteration.

\begin{table}[H]
\caption{Set $S^{(L)}$ of classified solutions, including $\boldsymbol{x}_{8}''$ classified as ``Not good''.}
\label{Solutions_7}
\renewcommand{\arraystretch}{0.65}
\centering\footnotesize
\resizebox{0.5\textwidth}{!}{%
\begin{tabular}{|l|c|c|c|c|c|}
\hline
 & $f_1(\boldsymbol{x})$ & $f_2(\boldsymbol{x})$ & $f_3(\boldsymbol{x})$ & $f_4(\boldsymbol{x})$ & Class \\
\hline
$\boldsymbol{x}_1$  & 2100.00 & 3500.00 & 190.00 & 66.00  & Not good \\
$\boldsymbol{x}_2$  & 2365.85 & 3943.08 & 212.15 & 73.38  & Good \\
$\boldsymbol{x}_3$  & 2302.11 & 3836.84 & 206.84 & 71.61  & Good \\
$\boldsymbol{x}_4$  & 2400.00 & 4016.00 & 235.00 & 89.00  & Good \\
$\boldsymbol{x}_5$  & 2410.86 & 4048.57 & 254.00 & 102.57 & Not good \\
$\boldsymbol{x}_6$  & 2395.38 & 3992.31 & 226.92 & 79.54  & Good \\
$\boldsymbol{x}_7$  & 2420.00 & 4076.00 & 270.00 & 114.00 & Not good \\
$\boldsymbol{x}_8$  & 2410.86 & 4018.10 & 254.00 & 91.14  & Not good \\
$\boldsymbol{x}_9$  & 2420.00 & 4033.33 & 270.00 & 98.00  & Not good \\
$\boldsymbol{x}_3'$ & 2394.05 & 3998.16 & 224.59 & 81.57  & Good \\
$\boldsymbol{x}_{8}''$ & 2404.62 & 4014.46 & 243.08 & 89  & Not good \\
\hline
\end{tabular}%
}
\end{table}

\begin{table}[H]
\caption{Set $S^{(3)}$ of representative solutions at the end of the second iteration}
\label{Solutions_8}
\renewcommand{\arraystretch}{0.85}
\centering\footnotesize
\resizebox{0.4\textwidth}{!}{%
\begin{tabular}{|l|c|c|c|c|}
\hline
 & $f_1(\boldsymbol{x})$ & $f_2(\boldsymbol{x})$ & $f_3(\boldsymbol{x})$ & $f_4(\boldsymbol{x})$ \\
\hline
$\boldsymbol{x}_1'''$ & 2394.05 & 3990.08 & 224.59 & 78.54 \\
$\boldsymbol{x}_2'''$ & \textbf{2392.88} & 
\textbf{3994.64} & 
\textbf{222.54} & 
\textbf{80.10} \\
$\boldsymbol{x}_3'''$ & 2395.38 & 
4002.15 & 
226.92 & 
83.23 \\
$\boldsymbol{x}_4'''$ & 2395.38 & 3992.31 & 226.92 & 79.54 \\
$\boldsymbol{x}_5'''$ & 2400.00 & 4011.76 & 235.00 & 87.41 \\
$\boldsymbol{x}_6'''$ & 2394.05 & 3998.16 & 224.59 & 81.57 \\
$\boldsymbol{x}_7'''$ & 2400.00 & 4000.00 & 235.00 & 83.00 \\
$\boldsymbol{x}_8'''$ & 2398.09 & 3996.82 & 231.66 & 81.57 \\
$\boldsymbol{x}_9'''$ & 2396.59 & 3994.31 & 229.02 & 80.44 \\
\hline
\end{tabular}%
}
\end{table}

The DM receives the current set $S^{(3)}$ of representative solutions to verify whether it contains a satisfactory compromise solution. As all steps of our procedure have been explained, we can now terminate our illustrative production planning problem and assume that, for example, solution $\boldsymbol{x}_2'''$ represents the best-compromise production plan. 
Note that the artificial DM, using the utility function $U(\boldsymbol{x})$, assigns the highest utility value to $\boldsymbol{x}_2'''$, i.e., $U(\boldsymbol{x}_2''') = 0.329280$, among solutions from $S^{(3)}$. Therefore, this solution is also regarded by the simulated DM as the most preferred one.

Moreover, this utility value is reasonably close to the optimal value of the DM's utility function obtained for  {model $\mathcal{M}$ with the current constraints,} which is $U(\boldsymbol{x}) = 0.390995$.  {This indicates that, given the assumed value function, the method is able to approach a theoretically optimal value of the utility function used to simulate the artificial DM. According to the quality indicator (\ref{eq:Q}) defined in Subsection \ref{sec:utility}, the selected best-compromise solution achieves approximately $84.22\%$ of the optimal utility value. This suggests that the proposed method is capable of identifying solutions that are relatively close to the optimum of the value function.} 

The rationale for the high quality of this solution is provided by the ``Good'' class rules it satisfies. For example, considering the ``Good'' class decision rules generated in the last iteration (see Table \ref{Solutions_7}), the following rules serve as arguments supporting the selection of this solution:
\begin{itemize}
    \setlength{\itemsep}{2pt}
    \setlength{\parskip}{0pt}
	\item  if $f_1(\boldsymbol{x}) \ge 2395.38$ and $f_3(\boldsymbol{x}) \le 226.92$, then $\boldsymbol{x}$ is Good,
	\item  if $f_2(\boldsymbol{x}) \ge 3992.31$ and $f_3(\boldsymbol{x}) \le 226.92$, then $\boldsymbol{x}$ is Good.
\end{itemize}

 {These rules provide clearly articulated arguments that justify the selected solution to both the DM and the other actors involved in the decision process. This constitutes a specific and original form of interaction offered by our method.}
To evaluate the effectiveness of the interactive procedure involving active learning, we measure the average reduction of the preference-based Pareto front per classification query posed to the DM, using the CPPFM indicator. 
Overall, the original CPPFM is $7.077888 \times 10^{8}$, the final CPPFM is reduced to $17060.0749$. Considering that the DM classified 9 solutions in the first iteration and 2 additional solutions in the subsequent iterations, the reduction of the preference-based Pareto front per classification query equals
\begin{equation}
\frac{\left(1-\frac{17060.0749}{7.077888 \times 10^{8}}\right)\times100\%}{9+2}
\approx 9.0907\%.
\end{equation}
In the last iteration, the CPPFM value from the previous iteration is $103427.6039$. Hence, the reduction of the preference-based Pareto region resulting from the single query in this iteration equals
\begin{equation}
\frac{\left(1-\frac{17060.0749}{103427.6039}\right)\times100\%}{1}
\approx 83.51\%.
\end{equation}


\section{Detailed Presentation of the Procedure}
\label{sec:procedure}

In this section, we provide a detailed description of our methodology, organized into three parts. Without loss of generality, we consider objective functions to be minimized. In Subsection~\ref{sec:Pseudocode}, we present the decision-rule-driven interactive multiobjective optimization procedure in the form of pseudo-code. Subsection~\ref{sec:Big-M} explains the conversion of decision rules into constraints of the optimization problem, while Subsection~\ref{sec:AL} details the active learning step.

\subsection{Pseudo-code of the procedure}
\label{sec:Pseudocode}

\makeatletter
\newenvironment{breakablealgorithm}
  { \begin{center}
    \refstepcounter{algorithm}
    \hrule height .8pt depth0pt \kern2pt
    \renewcommand{\caption}[2][\relax]{%
      {\raggedright\textbf{Algorithm \thealgorithm} ##2\par}%
      \ifx\relax##1\relax\else
        \addcontentsline{loa}{algorithm}{\protect\numberline{\thealgorithm}##1}%
      \fi
      \kern2pt\hrule\kern2pt
    }
  }
  { \kern2pt\hrule\end{center} }
\makeatother

\begin{breakablealgorithm}
\caption{Interactive ASF + DRSA-based Multiobjective Optimization}
\label{alg:asf-drsa}
\begin{algorithmic}[1]
\Require Base model $(\mathcal M, f_1,\dots,f_n)$ (Min), grid step $\delta$, small value $\varepsilon>0$, sample size $k$, utility parameter of the DM $\gamma\in(0,1)$.
\Ensure Sample of representative Pareto-optimal solutions $S$, including the best-compromise solution $\boldsymbol{x}^\ast$. 

\Statex
\State \textbf{Step 0: Ideal and pseudo-Nadir of the base model}
\For{$i = 1,\dots,n$}
    \State find solution $\boldsymbol{x}^i$ minimizing objective $f_i(\boldsymbol{x})$  subject to the constraints of $\mathcal M$
    \State store $\boldsymbol{z}(\boldsymbol{x}^i)$ and $z_i^{\ast} = f_i(\boldsymbol{x}^i)$, and $f_j(\boldsymbol{x}^i),\ j \neq i,\ j=1,\dots,n$
\EndFor
\State set Ideal point $\boldsymbol{z}^\ast \gets (z_1^{\ast},\dots,z_n^{\ast})$
\State compute approximation of the Nadir point $\boldsymbol{\tilde z} \gets (\tilde z_1, \dots, \tilde z_n)$, where  $\tilde z_j = \max_i f_j(\boldsymbol{x}^i)$, $j=1,\dots,n$


\Statex
\State \textbf{Step 1: Grid of vector weights on the hyperplane}
\State define hyperplane including points $\boldsymbol{z}(\boldsymbol{x}^1),\dots,\boldsymbol{z}(\boldsymbol{x}^n)$, spanned over the Pareto front 
\State generate vector weights ${\beta} \in \mathbb R^n_{\ge 0}$ of a grid on the hyperplane 
\Statex \hspace{\algorithmicindent} $\sum_{i=1}^n \beta_i = 1$ with step $\delta$; store these vector weights in set $B$

\Statex
\State \textbf{Initialization}
\State $\mathcal{S} \gets \emptyset,\; R_{\text{rules}} \gets \emptyset,\; t \gets 0,\; S^{(t)} \gets \emptyset$  \Comment{initial set of Pareto front representation, rule set, iteration counter, and filtered solution set}

\Statex
\Repeat
    \State \textbf{Step 2: Achievement scalarizing function minimization for all vector weights $\beta$}
    \State $\mathcal{S} \gets \emptyset$
    \For{each $\beta \in B$}
        \Statex \hspace{\algorithmicindent} $\min\ \theta + \varepsilon \sum_{i=1}^n \beta_i\,(f_i(\boldsymbol{x}) - z_i^\ast)$
        \State subject to $\beta_i\,(f_i(\boldsymbol{x}) - z_i^\ast) \le \theta,\quad i=1,\dots,n$ 
        \State and constraints of model $\mathcal M$
        \If{optimal solution $\boldsymbol{x}_\beta$ exists} add $\boldsymbol{x}_\beta$ to $\mathcal{S}$
        \EndIf
    \EndFor
    \State \textbf{Step 3: Max-Min filtering of set $\mathcal{S}$ and selection of $k$ representative solutions}
    \State normalize all objective vectors in $\mathcal{S}$ component-wise to $[0,1]$
    \State compute pairwise distances $d_{uv} = \lVert \boldsymbol{z}(\boldsymbol{x}^{u}) - \boldsymbol{z}(\boldsymbol{x}^{v}) \rVert_2$
    \State solve the max--min dispersion MILP on $\mathcal{S}$:
    \Statex \hspace{\algorithmicindent} $\max\; h$
    \Statex \hspace{\algorithmicindent} s.t. $\sum_u z_u = k$
    \Statex \hspace{\algorithmicindent} $h \le d_{uv} + M(2 - z_u - z_v) \quad$ for all pairs $u, v$ with $u < v$
    \Statex \hspace{\algorithmicindent} $z_u, z_v \in \{0,1\},\ h \ge 0$
    \State $S^{(t)} \gets \{\boldsymbol{x}^{u} \in \mathcal{S} : z_u = 1\}$

    \Statex
    \State \textbf{Step 4: Classification of selected solutions by the DM}
    
\State The DM is presented with set $S^{(t)}$ of $k$ solutions from $\mathcal{S}$, each to be classified as ``Good'' or ``Not good''.
     {A real DM would classify the solutions according to their subjective judgment. In the computational experiments presented in this paper, these classifications are generated by simulating an artificial DM as described below.}
    \State First, compute the local Ideal point and the pseudo-Nadir point on the current set $S^{(t)}$,
    \Statex \hspace{\algorithmicindent} where $z_i^{\ast} = \min_{\boldsymbol{x}\in S^{(t)}} f_i(\boldsymbol{x})$ and 
    $\tilde z_i = \max_{\boldsymbol{x}\in S^{(t)}} f_i(\boldsymbol{x})$, for $i=1,\dots,n$.
    \State Those two points are used to normalize the objective values.
    \For{each $\boldsymbol{x} \in S^{(t)}$}
        \State normalize each objective value $f_i(\boldsymbol{x})$ in order to make the objectives comparable:
        \Statex \hspace{\algorithmicindent}
        $v_i(\boldsymbol{x}) = \dfrac{\tilde z_i - f_i(\boldsymbol{x})}{\tilde z_i - z_i^{\ast}}$, and 
        \State compute the artificial DM's overall utility value $U(\boldsymbol{x})$ as the product of normalized values:
        \Statex \hspace{\algorithmicindent}
        $U(\boldsymbol{x}) = \prod_{i=1}^n v_i(\boldsymbol{x})$
    \EndFor
    \State Then, compute the minimum and maximum utility values over $S^{(t)}$:
    \Statex \hspace{\algorithmicindent}
    $\underline{U} = \min_{\boldsymbol{x}\in S^{(t)}} U(\boldsymbol{x})$, \quad
    $\overline{U} = \max_{\boldsymbol{x}\in S^{(t)}} U(\boldsymbol{x})$.
    \State Based on this range, set the classification threshold:
    \Statex \hspace{\algorithmicindent}
    $\rho = \underline{U} + \gamma\,(\overline{U} - \underline{U})$, where $\gamma \in (0,1)$ controls the selectivity of the classification.
    \For{each $\boldsymbol{x} \in S^{(t)}$}
        \State compare its utility value $U(\boldsymbol{x})$ with the threshold $\rho$ to determine the DM’s preference judgment
        \If{$U(\boldsymbol{x}) \ge \rho$}
            \State label $\boldsymbol{x}$ as ``Good'', indicating that it is satisfactory for the DM
        \Else
            \State label $\boldsymbol{x}$ as ``Not good'', indicating that it is unsatisfactory under the DM’s current preference model
        \EndIf
    \EndFor
    
    \State \textbf{Step 5: Learning DRSA rules and updating constraints of model $\mathcal{M}$}
    \State let $S^{(L)}$ be the set of labeled solutions, initialized as $S^{(L)} = S^{(0)}$ and updated at each iteration with pairs $(\boldsymbol{x}, y)$, where $y \in \{\text{Good}, \text{Not good}\}$ represents the DM's judgment of solution $\boldsymbol{x}$
    \State apply DRSA to the labelled set $S^{(L)}$ to induce the set of rules $R^{(t)}$ with conclusions 
    \Statex \hspace{\algorithmicindent} ``CLASS at least Good'', and ``CLASS at most Not good''
    \State update $R_{\text{rules}} \gets R^{(t)}$,
    \State convert each induced rule into linear constraints according to Subsection \ref{sec:Big-M} ($\mathcal{C}$) on $(f_1,\dots,f_n)$
    \State $t \gets t + 1$

    \Statex
    \State \textbf{Step 6: Calculate new set $\mathcal{S}$ of solutions representing the current Pareto front, and select its subset $S^{(t)}$ according to Steps 2 and 3}

    \Statex
    \State \textbf{Step 7: Stopping test}
    \State ask the DM whether in set $S^{(t)}$ there is a satisfactory solution $\boldsymbol{x}^{(t)}$ 
    \If{yes} $\boldsymbol{x}^{(t)}$ becomes the best-compromise solution $\boldsymbol{x}^\ast \gets \boldsymbol{x}^{(t)}$, and the procedure stops
    \Else
        \State go to Active Learning Step 8
    \EndIf
    \Statex
    \State \textbf{Step 8: Active Learning. Update the representative set taking into account the expected CPPFM of the Pareto front}

        \State let $S^{(t)}$ be the representative subset obtained in Step 6
    \State Estimate probabilities $p(\boldsymbol{x}\to \text{Good})$ and $p(\boldsymbol{x}\to \text{Not good})$ using support of matching rules
    \For{each $\boldsymbol{x} \in S^{(t)}$}
    \State determine the subset of matching ``at least'' rules $R(\boldsymbol{x})\subseteq R_{\text{rules}}$
    \State compute score $s(\boldsymbol{x})=\sum_{r\in R(\boldsymbol{x})} \mathrm{supp}(r)$ 
    \State $\hat{s}(\boldsymbol{x})\gets s(\boldsymbol{x})/s_{\max}$, with $s_{max}=\max\{s(\boldsymbol{x^\prime}): \boldsymbol{x^\prime} \in S^{(t)}\}$
    \State $p(\boldsymbol{x}\to \text{Good}) \gets \dfrac{1}{1+\exp\!\bigl(-(\alpha+\beta \hat{s}(\boldsymbol{x}))\bigr)}$
    \State $p(\boldsymbol{x}\to \text{Not good}) \gets 1 - p(\boldsymbol{x}\to \text{Good})$
\EndFor
    \Statex \hspace{\algorithmicindent} where $\alpha=\mathrm{logit}(0.05)=-2.944439$, \ $\beta=\mathrm{logit}(0.95)-\mathrm{logit}(0.05)=5.888878$

    \For{each $\boldsymbol{x} \in S^{(t)}$}
    \State assume $\boldsymbol{x}$ is classified as Good
    \State $S^{(L)}_{G} \gets S^{(L)} \cup \{(\boldsymbol{x},\text{Good})\}$ 
    \State apply DRSA to $S^{(L)}_{G}$ to induce rules $R_{G}$
    \State update $R_{\text{rules}} \gets R_{G}$
    \State convert each induced rule into constraints and update model $\mathcal{M}$
    \State Calculate new set $\mathcal{S}$ of solutions representing the current Pareto front, and select its subset $S^{(t)}$ according to Steps 2 and 3
    \State compute Ideal point $z^{*}$ and pseudo-Nadir point $\tilde z$ based on $S^{(t)}$
    \State compute CPPFM $\mu(\mathrm{MHPF} \mid \boldsymbol{x}\to \text{Good})=\prod_{i=1}^{n}\bigl(\tilde z_i-z^{*}_i\bigr)$

    \State assume $\boldsymbol{x}$ is classified as Not good, and repeat the previous loop calculations
    \State compute $\mu(\mathrm{MHPF} \mid \boldsymbol{x}\to \text{Not good})=\prod_{i=1}^{n}\bigl(\tilde z_i-z^{*}_i\bigr)$

    \State compute expected  CPPFM of the Pareto front:
    \Statex \hspace{\algorithmicindent}
    $\mathbb{E}\bigl(\mu(\mathrm{MHPF}F(\boldsymbol{x}))\bigr)
       = p(\boldsymbol{x} \to \text{Good}) \,\mu(\mathrm{MHPF} \mid \boldsymbol{x} \to \text{Good})
       + p(\boldsymbol{x} \to \text{Not good}) \,\mu(\mathrm{MHPF} \mid \boldsymbol{x} \to \text{Not good})$
\EndFor

\State choose $\boldsymbol{x}^{(t)} \in S^{(t)}$ that minimizes $\mathbb{E}\bigl(\mu(\mathrm{MHPF}(\boldsymbol{x}))\bigr)$
\State present $\boldsymbol{x}^{(t)}$ to the DM and obtain label $y^{(t)} \in \{\text{Good},\text{Not good}\}$
\State update the labelled set $S^{(L)} \gets S^{(L)} \cup \{(\boldsymbol{x}^{(t)},y^{(t)})\}$ 
\State go to Step 5

\Until{stopping test is met}
\end{algorithmic}
\end{breakablealgorithm}

\subsection{Max--min filtering and selection of representative solutions.}\label{sec:Max--min}

At each iteration, the set $\mathcal{S}$ of candidate solutions may contain a large number of nondominated alternatives, many of which are very close to each other in the objective space. Presenting all such solutions  {to be classified by} the DM would be cognitively demanding and potentially redundant. Therefore, a filtering and selection procedure is applied to identify a subset of well-distributed and representative solutions.

First, all objective vectors are normalized component-wise to the interval $[0,1]$ in order to ensure comparability across different objectives and to avoid scaling effects in distance computations.

Let $\boldsymbol{z}(\boldsymbol{x}^u)$ denote the normalized objective vector associated with solution $\boldsymbol{x}^u \in \mathcal{S}$. For each pair of solutions $(u,v)$, the Euclidean distance in the normalized objective space is computed as
\[
d_{uv} = \left\| \boldsymbol{z}(\boldsymbol{x}^u) - \boldsymbol{z}(\boldsymbol{x}^v) \right\|_2.
\]

To select a subset of $k$ representative solutions, we solve a max--min dispersion problem. The goal is to identify $k$ solutions that are as mutually distant as possible, thus ensuring a good coverage of the current approximation of the Pareto front. This is achieved by maximizing the minimum pairwise distance among the selected solutions.  {Although alternative selection methods, such as clustering-based or crowding-distance-based approaches, could also be employed, we chose the proposed max–min formulation because it directly meets our objective of maximizing the dispersion of the selected subset rather than precisely reconstructing the geometry of the Pareto front.} 

The problem is formulated as a mixed-integer linear program (MILP), where binary variables $z_u$ indicate whether solution $\boldsymbol{x}^u$ is selected (i.e., $z_u = 1$ if $\boldsymbol{x}^u$ is selected and $z_u = 0$ otherwise)  and a continuous variable $h$ represents the minimum pairwise distance among selected solutions. The model is defined as follows:
\[
\max \; h
\]
\[
\text{s.t. } \sum_u z_u = k,
\]
\[
h \le d_{uv} + M(2 - z_u - z_v), \ \ \mbox{ for all pairs }\ u, v\ \mbox{ with }\ u < v,
\]
\[
z_u \in \{0,1\}, \quad h \ge 0.
\]
Here, $M$ is a sufficiently large constant. The constraints ensure that $h$ is bounded above by the distance between any pair of selected solutions, thus forcing $h$ to represent the minimum distance among them.

The resulting subset
\[
S^{(t)} = \{ \boldsymbol{x}^u \in \mathcal{S} : z_u = 1 \}
\]
 {contains $k$ well-dispersed solutions that are presented to the DM for classification into ``Good'' or ``Not good''. This selection strategy promotes diversity among the displayed alternatives and provides the DM with a representative subset of solutions for classification. }

\vspace{12pt}

\subsection{Rule conversion into constraints of the multiobjective programming problem}
\label{sec:Big-M}

In each iteration $t$, DRSA is applied to the labelled representative set of solutions $S^{(t)}$, generating ``\textit{if\dots, then\dots}'' decision rules with two types of conclusions:
(i) \emph{``CLASS at least Good''} (so-called ``Good'' class rules) describing the user's preferred region of the Pareto front, and
(ii) \emph{``CLASS at most Not good''} (so-called ``Not good'' class rules) describing an undesired region.
The induced rules are converted into constraints and appended to model $\mathcal{M}$ in order to focus on ``Good'' solutions and avoid ``Not good'' solutions. Let's explain this conversion on simple examples.

\paragraph{``Good'' class rules.}
Assume that DRSA produces two ``Good'' class rules:
\begin{align}
\textbf{Rule 1:}\quad & \textbf{if}\ f_1(\boldsymbol{x})\le a \ \wedge\ f_3(\boldsymbol{x})\le b, \ \textbf{then}\ \text{Class}\ge \text{Good}, \label{eq:goodrule1}\\
\textbf{Rule 2:}\quad & \textbf{if}\ f_2(\boldsymbol{x})\ge c \ \wedge\ f_4(\boldsymbol{x})\le d, \ \textbf{then}\ \text{Class}\ge \text{Good}. \label{eq:goodrule2}
\end{align}
Introduce variables $\delta_1,\delta_2\in\{0,1\}$ and a sufficiently large constant $M>0$.
Using the Big-$M$ formulation, Rules~\eqref{eq:goodrule1}--\eqref{eq:goodrule2} are converted into four constraints:
\begin{align}
f_1(\boldsymbol{x}) &\le a + (1-\delta_1)M, &
f_3(\boldsymbol{x}) &\le b + (1-\delta_1)M, \label{eq:Cgood1}\\
f_2(\boldsymbol{x}) &\ge c - (1-\delta_2)M, &
f_4(\boldsymbol{x}) &\le d + (1-\delta_2)M. \label{eq:Cgood2}
\end{align}
To ensure that each solution satisfies at least one ``Good'' class rule, we impose:
\begin{equation}
\delta_1+\delta_2 \ge 1.
\label{eq:deltaG}
\end{equation}

\paragraph{``Not good'' class rules.}
For each ``Not good'' class rule:
\begin{equation}
\textbf{Rule 3:}\quad \textbf{if}\ f_1(\boldsymbol{x})\ge e \ \wedge\ f_3(\boldsymbol{x})\ge g, \ \textbf{then}\  \text{Class}\le \text{Not good},
\label{eq: Notgoodrule}
\end{equation}
Introduce variables $\delta_{31},\delta_{32}\in\{0,1\}$ and a small constant $\varepsilon>0$.
Rule~\eqref{eq: Notgoodrule} is converted into two constraints:
\begin{align}
f_1(\boldsymbol{x}) &\le e + (1-\delta_{31})M - \varepsilon, \label{eq:CNotgood1}\\
f_3(\boldsymbol{x}) &\le g + (1-\delta_{32})M - \varepsilon, \label{eq:CNotgood2}
\end{align}
 {To ensure that all solutions matching “Not good” class rules are avoided, we require that at least one elementary condition of each “Not good” class rule is not satisfied by newly generated solutions. This requirement is expressed as:}
\begin{equation}
\delta_{31}+\delta_{32} \ge 1. 
\label{eq:deltaN}
\end{equation}

In our experiments, $M$ is a large number (e.g.,  $M=10^6$) and $\varepsilon$ is a small positive number (e.g.,  $\varepsilon=10^{-6}$).

\subsection{Active learning via CPPFM estimation}
\label{sec:AL}

The active learning step of our procedure is based on estimating the size of the Pareto front resulting from the assumed ``Good'' or ``Not good'' classification of each particular solution from the current sample $S^{(t)}$.  The size of the Pareto front $\mu(\mathrm{MHPF})$ is expressed as a CPPFM of the hypercube having as extreme vertices the Ideal point and the pseudo-Nadir point on $S^{(t)}$, obtained under each of the two assumptions, that is: 

\begin{equation}\label{size_PF}
\mu(\mathrm{MHPF})=\prod_{i=1}^{n}\bigl(\tilde z_j - z^{\ast}_i\bigr),
\end{equation}
where $z_i^{\ast} = \min_{\boldsymbol{x}\in S^{(t)}} f_i(\boldsymbol{x})$, and $\ \tilde z_i = \max_{\boldsymbol{x}\in S^{(t)}} f_i(\boldsymbol{x})$, $\ i=1,\dots,n$.

The expected size of the Pareto front reduced as a result of any possible judgment of solution $\boldsymbol{x}'$ by the DM (``Good'' or ``Not good'') is expressed as follows:
$$\mathbb{E}(\mu(\mathrm{MHPF}(\boldsymbol{x}'))=$$
\begin{equation} \label{Emiu}
p(\boldsymbol{x}'\rightarrow \text{Good})\cdot \mu(\mathrm{MHPF}|\boldsymbol{x}'\rightarrow \text{Good})+p(\boldsymbol{x}'\rightarrow \text{Not good})\cdot \mu(\mathrm{MHPF}|\boldsymbol{x}'\rightarrow \text{Not good})
\end{equation}  
where
\begin{itemize}
	\item $p(\boldsymbol{x}'\rightarrow \text{Good})$ and $p(\boldsymbol{x}'\rightarrow \text{Not good})$ are the estimated probabilities of $\boldsymbol{x}'$ being judged ``Good'' and ``Not good'' by the DM, respectively (with, of course, $p(\boldsymbol{x}'\rightarrow \text{Good})+p(\boldsymbol{x}'\rightarrow \text{Not good})=1$),
\item $\mu(\mathrm{MHPF}|\boldsymbol{x}'\rightarrow \text{Good})$ and $\mu(\mathrm{MHPF}|\boldsymbol{x}'\rightarrow \text{Not good})$	are the size of the Pareto front after the set of decision rules is updated according to the judgment of the DM on $\boldsymbol{x}'$ and the Ideal and the pseudo-Nadir points are recomputed.
\end{itemize}

In iteration $t$, the probability $p(\boldsymbol{x}'\rightarrow \text{Good})$, and consequently
$p(\boldsymbol{x}'\rightarrow \text{Not good})=1-p(\boldsymbol{x}'\rightarrow \text{Good})$, is assessed as follows.
Each ``at least'' decision rule $r$ in the current set of rules $R_{\text{rules}}$ has a set
$S(r)\subseteq S^{(t)}$ of solutions supporting the rule.
The cardinality of $S(r)$ is called the support of $r$ and is denoted by $\mathrm{supp}(r)$, i.e.,
$\mathrm{supp}(r)=\mathrm{card}(S(r))$.
For each $\boldsymbol{x}'\in S^{(t)}$ there is a set $R(\boldsymbol{x}')\subseteq R_{\text{rules}}$ of decision rules satisfied by $\boldsymbol{x}'$.
Observe that $R(\boldsymbol{x}')$ contains only ``Good'' decision rules, since $\boldsymbol{x}'\in S^{(t)}$ and, by construction, no ``Not good'' decision rule holds for solutions in $S^{(t)}$.
For each $\boldsymbol{x}'\in S^{(t)}$ we define the score
\begin{equation}
s(\boldsymbol{x}')=\sum_{r\in R(\boldsymbol{x}')}\mathrm{supp}(r).
\end{equation}

Let $s_{\max}$ denote the maximum observed value of $s(\boldsymbol{x}')$ across all solutions $\boldsymbol{x}'\in S^{(t)}$.
The score is normalized to $[0,1]$ as follows:
\begin{equation}
\widehat{s}(\boldsymbol{x}')=\frac{s(\boldsymbol{x}')}{s_{\max}}.
\end{equation}

Then the normalized score $\widehat{s}(\boldsymbol{x}')$ is mapped to a probability that the solution is ``Good'', using the logistic function:
\[
p(\boldsymbol{x}\rightarrow \text{Good}) = \sigma(\alpha + \beta\, \widehat{s}(\boldsymbol{x})) = 
\frac{1}{1 + \exp\!\big(-(\alpha + \beta\, \widehat{s}(\boldsymbol{x}))\big)}.
\]

To determine the parameters $\alpha$ and $\beta$, two anchor points are fixed in a reasonable manner:
\[
p(\text{Good} \mid \widehat{s}(\boldsymbol{x}')=0) = 0.05, \qquad p(\text{Good} \mid \widehat{s}(\boldsymbol{x}')=1) = 0.95.
\]
By taking the logit transform, we obtain:
\[
\text{logit}(p) = \ln\!\left(\frac{p}{1-p}\right),
\]
so that
\[
\alpha = \text{logit}(0.05) = -2.944439, \qquad
\beta = \text{logit}(0.95) - \text{logit}(0.05) = 5.888878.
\]

Thus, the final probability model becomes:
\[
p(\boldsymbol{x}'\rightarrow \text{Good}) = 
\frac{1}{1 + \exp\!\big(-(-2.9444 + 5.8889\, \widehat{s}(\boldsymbol{x}))\big)}.
\]

This formulation ensures that a solution with no supporting rules ($\widehat{s}(\boldsymbol{x}')=0$) has a probability of approximately $0.05$ of being ``Good'', while a solution supported by the maximum total number of examples ($\widehat{s}(\boldsymbol{x}')=1$) has a probability of about $0.95$.  

To calculate the expected size of the Pareto front after the classification of the candidate solution $\boldsymbol{x}'$, we combine the two CPPFM values using the above estimated probabilities, according to~(\ref{Emiu}). 

After calculating the CPPFMs for all other solutions $\boldsymbol{x}' \in S^{(t)}$, we select a solution $\boldsymbol{x}^{(t)} \in S^{(t)}$ minimizing the expected CPPFM to be presented to the DM for the judgment: 

\begin{equation}\label{eq:QuerySelection}
\boldsymbol{x}^{(t)}\in \arg\min_{\boldsymbol{x}'\in S^{(t)}}
\mathbb{E}\!\bigl(\mu(\mathrm{MHPF}(\boldsymbol{x}'))\bigr).
\end{equation}

The DM returns a label
$y^{(t)}\in\{\text{Good},\text{Not good}\}$ for solution $\boldsymbol{x}^{(t)}$, and then the labelled set is updated:
\[
S^{(L)}\gets S^{(L)}\cup\{(\boldsymbol{x}^{(t)},y^{(t)})\}.
\]

\section{Computational Experiments}
\label{sec:experiments}
In this section, we apply our interactive method to three benchmark problems. We first introduce these benchmarks and then describe the experimental design, including the definition of a simulated DM, the interaction settings for two different scenarios, and the visualization of results. Mathematical formulations of the three benchmark problems can be found in  {Appendix A of the Supplementary Material}.

\subsection{The benchmark problems}
\label{sec:exp_benchmarks}

 {To evaluate the effectiveness of the proposed interactive algorithm in progressively guiding the search toward the DM’s preferred region of the Pareto front and identifying high-quality compromise solutions according to the assumed utility function,} we conducted computational experiments on three benchmark problems drawn from the multiobjective optimization literature.
  {The selected benchmark problems originate from different application domains and involve increasing numbers of objectives (3, 5, and 7), allowing us to demonstrate the proof of concept across different problem settings.} In our experiments, all objectives are to be minimized. Further details on our experiments are reported in Appendices A and B of the Supplementary Material. Specifically, Appendix A presents the formulations of the three benchmark problems, while Appendix B illustrates the distributions of Pareto-optimal solutions obtained at the final iteration for the 5-objective and 7-objective problems, together with the selected best-compromise solution.

\paragraph{(i) Crashworthiness (3 objectives).}
We are considering the crashworthiness design problem presented in \cite{crash}. It is formulated as a three-objective nonlinear optimization problem that models the crash safety performance of a vehicle under frontal impact scenarios. It involves five decision variables $x_1,\dots,x_5$, representing the thicknesses of reinforced structural members around the car front, each bounded between 1 and 3 mm. The minimized objective functions are the following: (1) the vehicle mass, (2) an integrated measure of collision acceleration in a full frontal crash, (3) the toe-board intrusion in a 40\% offset-frontal crash. 

\paragraph{(ii) Water resource planning (5 objectives).}
The water resource planning problem has also been presented in \cite{crash}. It is a constrained five-objective model arising from optimal planning of a storm drainage system in an urban area. It has three decision variables $x_1,x_2,x_3$, representing local detention storage capacity, maximum treatment rate, and maximum allowable overflow rate. The minimized objective functions are the following: (1) drainage network cost, (2) storage facility cost, (3) treatment facility cost, (4) expected flood damage cost, and (5) expected economic loss due to flooding.  

\paragraph{(iii) Water and oil repellent fabric development (7 objectives).}
The fabric development problem has been presented in \cite{Fabric}. It represents a seven-objective optimization task from textile manufacturing, characterized by multiple conflicting quality and functionality criteria and three decision variables $x_1,x_2,x_3$, representing concentrations of water-repellent agent, crosslinking agent, and curing temperature. The maximized objective functions include (1) water drop contact angle (WDCA), (2) oil drop contact angle (ODCA), (3) air permeability (AP), (4) wrinkle recovery angle (CRA), (5) tear strength (TRS), (6) tensile strength (TNS), and minimized objective functions is (7) fabric stiffness (SF). In our implementation, all objectives are expressed in a unified minimization form by negating those originally defined as maximization criteria.\ 

 {Overall, these three benchmark problems provide a proof of concept for the proposed methodology across different application contexts and numbers of objectives.} They will be used in our experiments to test the proposed interactive method on real-world non-linear optimization problems involving different types of feasibility constraints and various numbers of objective functions. Our experiment will be designed to compare two different settings of interaction with the DM: (i) fully labelled samples of representative Pareto-optimal solutions, and (ii) active learning selection of a representative Pareto-optimal solution to be labelled by the DM.

\subsection{Simulated decision maker}
\label{sec:utility}

To conduct controlled and repeatable experiments, we use a simulated  {DM} to provide preference feedback. The simulation follows the same utility-based classification mechanism as in the didactic example presented in Subsection \ref{sec:didactic}. The utility function of the artificial DM has also been characterized in Step 4 of Algorithm 1 presented in Subsection \ref{sec:Pseudocode}.


Based on this utility function, we introduce an index for evaluating the quality of the selected best-compromise solution. This index quantifies the utility of the selected solution relative to the theoretically optimal solution.
Let $\boldsymbol{x}^{\mathrm{sel}}$ denote the selected best-compromise solution, and $\boldsymbol{x}^{\mathrm{opt}}$ the optimal solution obtained by directly maximizing the utility function. The quality indicator is defined as
\begin{equation}
\label{eq:Q}
Q =
\frac{U(\boldsymbol{x}^{sel}) - U(\tilde{\boldsymbol{x}})}
     {U(\boldsymbol{x}^{opt}) - U(\tilde{\boldsymbol{x}})}.
\end{equation}
Here $U(\tilde{\boldsymbol{x}})$ denotes the utility value of the solution corresponding to the pseudo-Nadir point.
The quality value satisfies $0 \leq Q \leq 1$. 
Since the normalization defined in line 32 of Algorithm 1 ensures that each normalized objective value equals $1$ for the optimal solution of the original problem and $0$ for the Nadir point, it follows that
\[
U(\boldsymbol{x}^{*}) = 1, \qquad
U(\tilde{\boldsymbol{x}}) = 0.
\]
Therefore, the above quality indicator boils down to:
\begin{equation}
Q =
\frac{U(\boldsymbol{x}^{sel})}{U(\boldsymbol{x}^{opt})}.
\end{equation}
When $Q = 0$, the utility of the selected solution coincides with that of the worst reference point. When $Q = 1$, the selected solution reaches the same utility level as the optimal solution obtained by maximizing the DM's utility function. The values of $Q$ closer to $1$ indicate that the selected best-compromise solution is closer to the optimal solution in terms of the DM's preferences.

\subsection{Interaction settings}
\label{sec:interaction}

In this section, we describe two interaction settings used to evaluate the proposed procedure. The two settings share the same optimization backbone (ASF-based sampling, max--min filtering to obtain a representative set of solutions, and DRSA rule induction with rule-to-constraint conversion). The only difference between these two settings is the use of active learning to select the representative solution submitted to the DM for classification in the second setting.  {This comparison allows us to assess the effect of reducing the number of classification queries on the efficiency of preference-guided search.}

\paragraph{Setting A: Fully labelled samples of representative Pareto-optimal solutions.}
At iteration $t$, after generating the representative sample $S^{(t)}=\{\boldsymbol{x}_1^{(t)},\dots,\boldsymbol{x}_k^{(t)}\}$, we ask the DM to classify all solutions in $S^{(t)}$ into ``Good'' or ``Not good'' according to the utility-based rule defined in Step 4 of Algorithm 1 presented in Subsection \ref{sec:Pseudocode}. The obtained labelled set $S^{(L)}$ is then used to induce a new set of DRSA decision rules with conclusions ``CLASS at least Good'' and ``CLASS at most Not good''. These rules are converted into additional linear constraints (Big-$M$ formulations) and appended to the current optimization model $\mathcal{M}$. The next iteration is performed on the updated model, yielding a new representative sample $S^{(t+1)}$.
This setting provides richer preference information per iteration and, intuitively, is expected to shrink the preferred Pareto front more rapidly than the second setting, in which only one solution selected by active learning is labeled by the DM. Thus, faster convergence would be achieved in this setting at the cost of greater cognitive effort as the DM is required to label all solutions in the representative sample.

\paragraph{Setting B: Active learning selection of a representative Pareto-optimal solution labelled by the DM.}
At iteration $t$, the algorithm again generates a representative sample $S^{(t)}=\{\boldsymbol{x}_1^{(t)},\dots,\boldsymbol{x}_k^{(t)}\}$. Instead of requesting labels for all $k$ solutions, we apply an active learning strategy to select a single candidate $\boldsymbol{x}^{(t)}\in S^{(t)}$ to be queried. The candidate selection follows the active learning strategy presented in Subsection~\ref{sec:AL}: for each $\boldsymbol{x}^{(t)}\in S^{(t)}$, we estimate the probability that $\boldsymbol{x}$ will be judged as ``Good'' using the current DRSA rules and their supports, and evaluate the expected reduction of the CPPFM containing the preferred Pareto front under two hypothetical labels (``Good'' or ``Not good''). The chosen solution is the one minimizing the expected CPPFM:
\begin{equation}
\boldsymbol{x}^{(t)} \in \arg\min_{\boldsymbol{x}\in S^{(t)}} \ \mathbb{E}\big[\mu(\mathrm{MHPF}(\boldsymbol{x}))\big],
\end{equation}
After obtaining the DM's label for $\boldsymbol{x}^{(t)}$ according to the utility-based rule, we update the labelled set $S^{(L)}$, re-induce DRSA rules, convert them into constraints, and update the optimization model $\mathcal{M}$. This setting substantially reduces the cognitive effort of the DM during the interaction while preserving convergence. 

One of the aims of our experiments is to compare the convergence speeds of settings A and B. As an indicator of the effectiveness of the interactive procedure in each setting, we will use the average reduction in the CPPFM per classification query addressed to the DM.  

\subsection {Experimental results and comparison}
\label{sec:results}

 {We first consider the 3-objective benchmark.} For both settings, we generated tables and images that illustrate the evolution of representative samples over iterations. In the main text, we present tables of representative Pareto-optimal solutions and two sets of figures for both settings. The results for the 5-objective and 7-objective benchmarks are presented more briefly in the main text, while the full results and figures are provided in  {Appendix B of the Supplementary Material}.

Table~\ref{3-objective_S0} reports the first labelled set $S^{(L)}$ of Pareto-optimal solutions, i.e., set $S^{(0)}$ with the corresponding judgments provided by the DM.

\begin{table}[H]
\caption{Set $S^{(0)}$ of representative Pareto-optimal solutions and the DM's judgments.}
\label{3-objective_S0}
\renewcommand{\arraystretch}{0.85}
\centering\footnotesize
\resizebox{0.5\textwidth}{!}{%
\begin{tabular}{|l|c|c|c|c|}
\hline
 & $f_1(\boldsymbol{x})$ & $f_2(\boldsymbol{x})$ & $f_3(\boldsymbol{x})$ & Class \\
\hline
$\boldsymbol{x}_1$ & 1695.200203 & 10.745400 & 0.039400 & Not good \\
$\boldsymbol{x}_2$ & 1682.394727 & 6.726745  & 0.185386 & Not good \\
$\boldsymbol{x}_3$ & 1684.284714 & 6.342593  & 0.214219 & Not good \\
$\boldsymbol{x}_4$ & 1680.590528 & 6.241363  & 0.236526 & Not good \\
$\boldsymbol{x}_5$ & 1675.489583 & 6.142800  & 0.264000 & Not good \\
$\boldsymbol{x}_6$ & 1662.136643 & 8.312887  & 0.070030 & Good \\
$\boldsymbol{x}_7$ & 1670.784256 & 6.899169  & 0.175741 & Good \\
$\boldsymbol{x}_8$ & 1666.262570 & 6.970936  & 0.093998 & Good \\
$\boldsymbol{x}_9$ & 1663.780880 & 7.697593  & 0.104354 & Good \\
\hline
\end{tabular}%
}
\end{table}

Table~\ref{3-objective_rule0} reports the rules induced from Table \ref{3-objective_S0}.

\begin{table}[H]
\caption{Decision rules induced from the initial labelled set $S^{(0)}$ using DRSA.}
\label{3-objective_rule0}
\renewcommand{\arraystretch}{0.9}
\centering\footnotesize
\resizebox{0.9\textwidth}{!}{%
\begin{tabular}{|c|c|l|c|}
\hline
Type & Rule & Condition $\Rightarrow$ Decision & Support \\
\hline
\multirow{3}{*}{Not good}
 & 1 & $f_1(\boldsymbol{x}) \ge 1675.489583 \Rightarrow \text{CLASS at most Not good}$ & $5\ (100.00\%)$ \\
 & 2 & $f_2(\boldsymbol{x}) \ge 10.745400 \Rightarrow \text{CLASS at most Not good}$ & $1\ (20.00\%)$ \\
 & 3 & $f_3(\boldsymbol{x}) \ge 0.185386 \Rightarrow \text{CLASS at most Not good}$ & $4\ (80.00\%)$ \\
\hline
\multirow{4}{*}{Good}
 & 1 & $f_1(\boldsymbol{x}) \le 1670.784256 \Rightarrow \text{CLASS at least Good}$ & $4\ (100.00\%)$ \\
 & 2 & $f_2(\boldsymbol{x}) \le 8.312887 \ \wedge\ f_3(\boldsymbol{x}) \le 0.070030 \Rightarrow \text{CLASS at least Good}$ & $1\ (25.00\%)$ \\
 & 3 & $f_2(\boldsymbol{x}) \le 6.899169 \ \wedge\ f_3(\boldsymbol{x}) \le 0.175741 \Rightarrow \text{CLASS at least Good}$ & $1\ (25.00\%)$ \\
 & 4 & $f_2(\boldsymbol{x}) \le 7.697593 \ \wedge\ f_3(\boldsymbol{x}) \le 0.104354 \Rightarrow \text{CLASS at least Good}$ & $2\ (50.00\%)$ \\
\hline
\end{tabular}%
}
\end{table}

Table~\ref{3-objective_S1} presents the representative Pareto-optimal solutions obtained at iteration $t=1$, after converting the induced decision rules into additional constraints of the optimization model.  

Starting from iteration $t=2$, two different interaction settings are considered in order to investigate their impact on the convergence of the interactive process.
For each interaction setting, we report the representative solution sets $S^{(2)}$, $S^{(3)}$, and $S^{(4)}$, together with their corresponding visualizations, to illustrate the evolution of the Pareto front and the final selection of the best-compromise solution.

\begin{table}[H]
\caption{Set $S^{(1)}$ of representative Pareto-optimal solutions obtained at iteration $t=1$.}
\label{3-objective_S1}
\renewcommand{\arraystretch}{0.85}
\centering\footnotesize
\resizebox{0.55\textwidth}{!}{%
\begin{tabular}{|l|c|c|c|c|}
\hline
 & $f_1(\boldsymbol{x})$ & $f_2(\boldsymbol{x})$ & $f_3(\boldsymbol{x})$ & Matching ``Good'' class rules \\
\hline
$\boldsymbol{x}_1'$ & 1670.784256 & 8.502078 & 0.054583 & \#1 \\
$\boldsymbol{x}_2'$ & 1666.351830 & 6.944800 & 0.092600 & \#1,4 \\
$\boldsymbol{x}_3'$ & 1675.488583 & 6.897258 & 0.175741 & \#3 \\
$\boldsymbol{x}_4'$ & 1662.136644 & 8.312886 & 0.070030 & \#1,2 \\
$\boldsymbol{x}_5'$ & 1664.434588 & 7.506183 & 0.106968 & \#1 \\
$\boldsymbol{x}_6'$ & 1670.784256 & 6.899169 & 0.175741 & \#1,3 \\
$\boldsymbol{x}_7'$ & 1663.379997 & 7.814975 & 0.100862 & \#1 \\
$\boldsymbol{x}_8'$ & 1665.444588 & 7.210447 & 0.103495 & \#1,3 \\
$\boldsymbol{x}_9'$ & 1662.481882 & 8.077949 & 0.087823 & \#1 \\
\hline
\end{tabular}%
}
\end{table}

\paragraph{Setting A}
The set $S^{(1)}$ labelled by the DM is shown in Table \ref{3-objective_A_SA1}, and the rules generated from this table are shown in Table \ref{3-objective_ruleA1}.

\begin{table}[H]
\caption{Set $S^{(1)}$ of representative Pareto-optimal solutions and the DM's judgments.}
\label{3-objective_A_SA1}
\renewcommand{\arraystretch}{0.85}
\centering\footnotesize
\resizebox{0.48\textwidth}{!}{%
\begin{tabular}{|l|c|c|c|c|}
\hline
 & $f_1(\boldsymbol{x})$ & $f_2(\boldsymbol{x})$ & $f_3(\boldsymbol{x})$ & Class \\
\hline
$\boldsymbol{x}_1'$ & 1670.784256 & 8.502078 & 0.054583 & Good \\
$\boldsymbol{x}_2'$ & 1666.351830 & 6.944800 & 0.092600 & Good \\
$\boldsymbol{x}_3'$ & 1675.488583 & 6.897258 & 0.175741 & Not good \\
$\boldsymbol{x}_4'$ & 1662.136644 & 8.312886 & 0.070030 & Good \\
$\boldsymbol{x}_5'$ & 1664.434588 & 7.506183 & 0.106968 & Good \\
$\boldsymbol{x}_6'$ & 1670.784256 & 6.899169 & 0.175741 & Not good \\
$\boldsymbol{x}_7'$ & 1663.379997 & 7.814975 & 0.100862 & Good \\
$\boldsymbol{x}_8'$ & 1665.444588 & 7.210447 & 0.103495 & Good \\
$\boldsymbol{x}_9'$ & 1662.481882 & 8.077949 & 0.087823 & Good \\
\hline
\end{tabular}%
}
\end{table}

\begin{table}[H]
\caption{Decision rules induced from the updated labelled set $S^{(1)}$ using DRSA.}
\label{3-objective_ruleA1}
\renewcommand{\arraystretch}{0.9}
\centering\footnotesize
\resizebox{0.8\textwidth}{!}{%
\begin{tabular}{|c|c|l|c|}
\hline
Type & Rule & Condition $\Rightarrow$ Decision & Support \\
\hline
\multirow{2}{*}{Not good}
 & 1 & $f_1(\boldsymbol{x}) \ge 1675.488583 \Rightarrow \text{CLASS at most Not good}$ & $1\ (50.00\%)$ \\
 & 2 & $f_3(\boldsymbol{x}) \ge 0.175741 \Rightarrow \text{CLASS at most Not good}$ & $2\ (100.00\%)$ \\
\hline
\multirow{2}{*}{Good}
 & 1 & $f_1(\boldsymbol{x}) \le 1666.351830 \Rightarrow \text{CLASS at least Good}$ & $6\ (85.71\%)$ \\
 & 2 & $f_3(\boldsymbol{x}) \le 0.106968 \Rightarrow \text{CLASS at least Good}$ & $7\ (100.00\%)$ \\
\hline
\end{tabular}%
}
\end{table}


After conversion of the rules into constraints of the optimization model, the new set of representative Pareto-optimal solutions is calculated and presented in Table \ref{3-objective_A_S2}.
\begin{table}[H]
\caption{Set $S^{(2)}$ of representative Pareto-optimal solutions obtained at iteration $t=2$ under setting A.}
\label{3-objective_A_S2}
\renewcommand{\arraystretch}{0.85}
\centering\footnotesize
\resizebox{0.55\textwidth}{!}{%
\begin{tabular}{|l|c|c|c|c|}
\hline
 & $f_1(\boldsymbol{x})$ & $f_2(\boldsymbol{x})$ & $f_3(\boldsymbol{x})$ & Matching ``Good'' class rules \\
\hline
$\boldsymbol{x}_1''$ & 1670.808597 & 8.505316 & 0.054583 & \#2 \\
$\boldsymbol{x}_2''$ & 1675.487583 & 7.189250 & 0.075440 & \#2 \\
$\boldsymbol{x}_3''$ & 1670.295629 & 7.021004 & 0.085519 & \#2 \\
$\boldsymbol{x}_4''$ & 1666.782594 & 6.953123 & 0.091827 & \#2 \\
$\boldsymbol{x}_5''$ & 1662.347600 & 8.316963 & 0.069651 & \#1,2 \\
$\boldsymbol{x}_6''$ & 1665.477078 & 7.200934 & 0.103231 & \#1,2 \\
$\boldsymbol{x}_7''$ & 1664.089256 & 7.607299 & 0.106063 & \#1,2 \\
$\boldsymbol{x}_8''$ & 1663.014892 & 7.921880 & 0.096431 & \#1,2 \\
$\boldsymbol{x}_9''$ & 1662.261176 & 8.142574 & 0.083515 & \#1,2 \\
\hline
\end{tabular}%
}
\end{table}

\begin{figure}[H]
\centering
\includegraphics[width=1.0\textwidth]{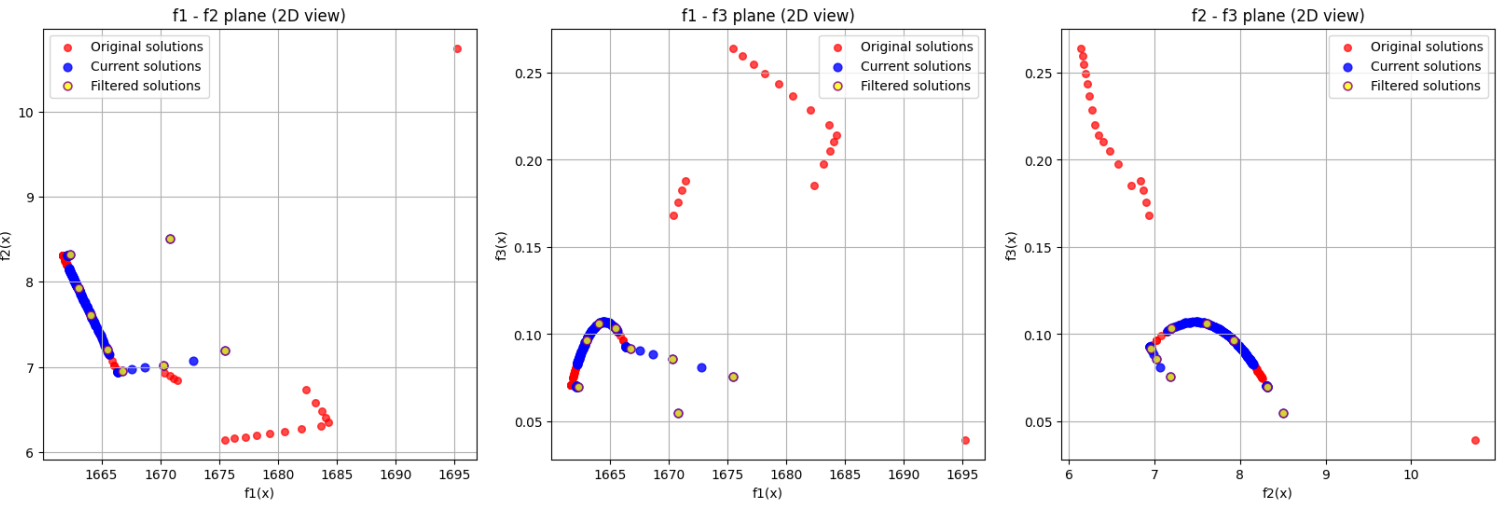}
\caption{Visualization of Pareto-optimal solutions obtained at iteration $t=2$ under setting A.}
\label{fig:A_S2}
\end{figure}

Figure \ref{fig:A_S2} visualizes, in 2-D projections,  three kinds of solutions: all solutions generated at the beginning (red), all solutions generated after converting the rules of the second iteration into constraints (blue), and max-min filtered solutions belonging to set $S^{(2)}$ (yellow with purple boundary around).

\begin{figure}[H]
\centering
\includegraphics[width=1.0\textwidth]{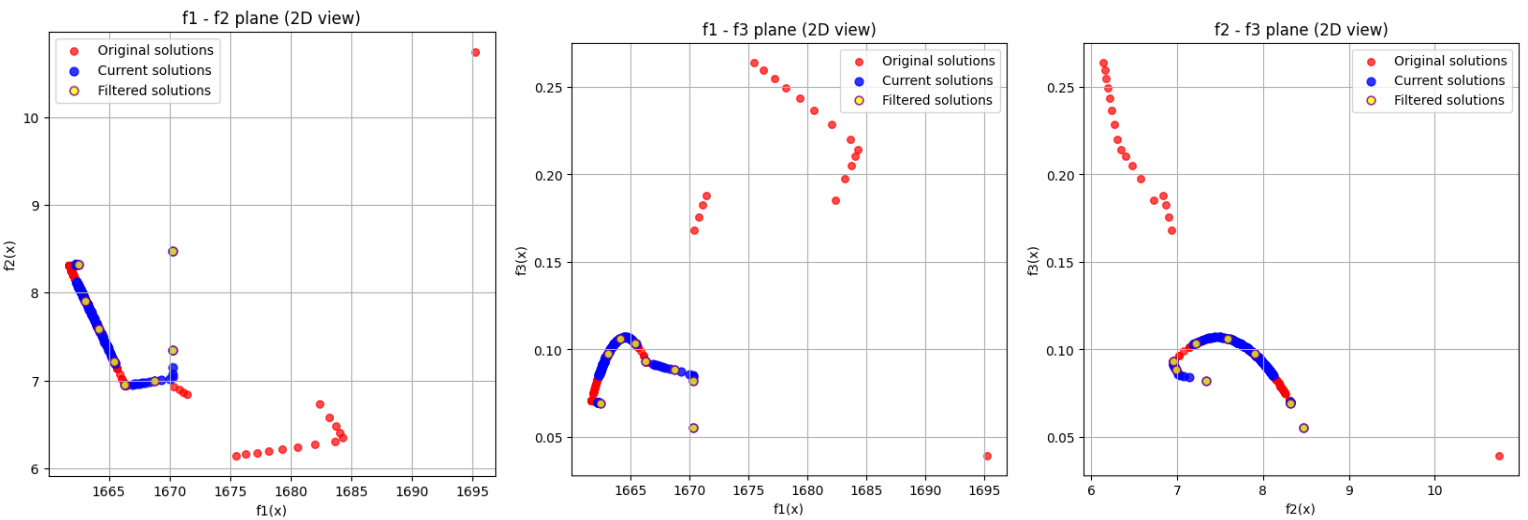}
\caption{Visualization of Pareto-optimal solutions obtained at iteration $t=3$ under setting A.}
\label{fig:A_S3}
\end{figure}

\begin{figure}[H]
\centering
\includegraphics[width=1.0\textwidth]{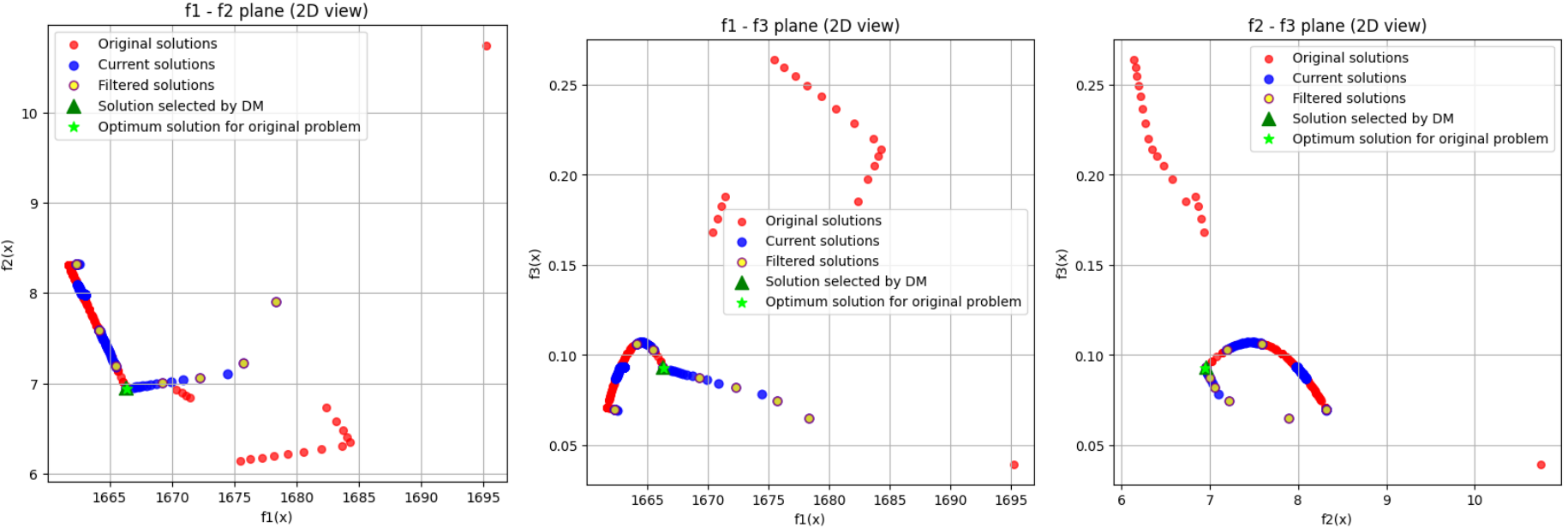}
\caption{Visualization of solutions obtained at iteration $t=4$ under setting A.}
\label{fig:A_S4}
\end{figure}

Tables \ref{3-objective_A_S3}, \ref{3-objective_A_S4}, and Figures \ref{fig:A_S3}, \ref{fig:A_S4}, present the results of iterations 3 and 4.

\begin{table}[H]
\caption{Set $S^{(3)}$ of representative Pareto-optimal solutions obtained at iteration $t=3$ under setting A.}
\label{3-objective_A_S3}
\renewcommand{\arraystretch}{0.85}
\centering\footnotesize
\resizebox{0.38\textwidth}{!}{%
\begin{tabular}{|l|c|c|c|}
\hline
 & $f_1(\boldsymbol{x})$ & $f_2(\boldsymbol{x})$ & $f_3(\boldsymbol{x})$ \\
\hline
$\boldsymbol{x}_1'''$ & 1670.295629 & 8.470538 & 0.055382 \\
$\boldsymbol{x}_2'''$ & 1670.295629 & 7.340752 & 0.082271 \\
$\boldsymbol{x}_3'''$ & 1668.773943 & 6.991601 & 0.088251 \\
$\boldsymbol{x}_4'''$ & 1666.323405 & 6.953123 & 0.093053 \\
$\boldsymbol{x}_5'''$ & 1662.469080 & 8.319309 & 0.069433 \\
$\boldsymbol{x}_6'''$ & 1664.160830 & 7.586341 & 0.106338 \\
$\boldsymbol{x}_7'''$ & 1665.423425 & 7.216644 & 0.103661 \\
$\boldsymbol{x}_8'''$ & 1663.089678 & 7.899982 & 0.097436 \\
$\boldsymbol{x}_9'''$ & 1662.344396 & 8.118206 & 0.085191 \\
\hline
\end{tabular}%
}
\end{table}

\begin{table}[H]
\caption{Set $S^{(4)}$ of representative Pareto-optimal solutions obtained at iteration $t=4$ under setting A.}
\label{3-objective_A_S4}
\renewcommand{\arraystretch}{0.85}
\centering\footnotesize
\resizebox{0.38\textwidth}{!}{%
\begin{tabular}{|l|c|c|c|}
\hline
 & $f_1(\boldsymbol{x})$ & $f_2(\boldsymbol{x})$ & $f_3(\boldsymbol{x})$ \\
\hline
$\boldsymbol{x}_1''''$ & 1678.316533 & 7.898982 & 0.064861 \\
$\boldsymbol{x}_2''''$ & 1675.694803 & 7.224076 & 0.074736 \\
$\boldsymbol{x}_3''''$ & 1672.282847 & 7.059402 & 0.081952 \\
$\boldsymbol{x}_4''''$ & 1669.265685 & 7.001103 & 0.087369 \\
$\boldsymbol{x}_5''''$ & \textbf{1666.323405} & \textbf{6.953123} & \textbf{0.093053} \\
$\boldsymbol{x}_6''''$ & 1665.495565 & 7.195521 & 0.103078 \\
$\boldsymbol{x}_7''''$ & 1664.160830 & 7.586341 & 0.106338 \\
$\boldsymbol{x}_8''''$ & 1662.349584 & 8.317000 & 0.069648 \\
$\boldsymbol{x}_9''''$ & 1662.439174 & 8.090455 & 0.087024 \\
\hline
\end{tabular}%
}
\end{table}

As the set $S^{(4)}$ of representative Pareto-optimal solutions is relatively small and focused, we can assume that one of these solutions, e.g., solution $\boldsymbol{x}_5''''$, is the best-compromise solution. It yields the highest utility value $U(\boldsymbol{x}_5'''') = 0.540694$ among all solutions in $S^{(4)}$. According to the quality indicator defined above, the result indicates that the quality value of the selected best-compromise solution achieves approximately  $99.62\%$ of the optimal utility value.
The arguments for the good quality of this solution are provided by the following matching ``Good'' class decision rules generated in the last iteration from Table \ref{3-objective_A_S3}.
\begin{itemize}
    \setlength{\itemsep}{2pt}
    \setlength{\parskip}{0pt}
	\item  if $f_2(\boldsymbol{x}) \le 7.586341$, then $\boldsymbol{x}$ is Good,
	\item  if $f_1(\boldsymbol{x}) \le 1666.323405$ and $f_3(\boldsymbol{x}) \le 0.093053$, then $\boldsymbol{x}$ is Good.
\end{itemize}

\paragraph{Setting B}

The candidate solution $\boldsymbol{x}'_3$ shown in Table \ref{3-objective_S1} has been selected by the active learning procedure. It has been evaluated by the DM as ``Not good'' and incorporated into the labelled set $S^{(L)}$ for the subsequent iteration.

The updated set $S^{(L)}$ with the labelled $\boldsymbol{x}'_3$ is shown in Table \ref{3-objective_A_S01}, and the rules generated from this table are shown in Table \ref{3-objective_rule1}.
After conversion of the rules into constraints of the optimization model, the new set of representative Pareto-optimal solutions is calculated and presented in Table \ref{3-objective_B_S2}.

\begin{table}[H]
\caption{Set $S^{(L)}$ of representative Pareto-optimal solutions and the DM's judgments.}
\label{3-objective_A_S01}
\renewcommand{\arraystretch}{0.85}
\centering\footnotesize
\resizebox{0.5\textwidth}{!}{%
\begin{tabular}{|l|c|c|c|c|}
\hline
 & $f_1(\boldsymbol{x})$ & $f_2(\boldsymbol{x})$ & $f_3(\boldsymbol{x})$ & Class \\
\hline
$\boldsymbol{x}_1$ & 1695.200203 & 10.745400 & 0.039400 & Not good \\
$\boldsymbol{x}_2$ & 1682.394727 & 6.726745  & 0.185386 & Not good \\
$\boldsymbol{x}_3$ & 1684.284714 & 6.342593  & 0.214219 & Not good \\
$\boldsymbol{x}_4$ & 1680.590528 & 6.241363  & 0.236526 & Not good \\
$\boldsymbol{x}_5$ & 1675.489583 & 6.142800  & 0.264000 & Not good \\
$\boldsymbol{x}_6$ & 1662.136643 & 8.312887  & 0.070030 & Good \\
$\boldsymbol{x}_7$ & 1670.784256 & 6.899169  & 0.175741 & Good \\
$\boldsymbol{x}_8$ & 1666.262570 & 6.970936  & 0.093998 & Good \\
$\boldsymbol{x}_9$ & 1663.780880 & 7.697593  & 0.104354 & Good \\
$\boldsymbol{x}_3'$ & 1675.488583 & 6.897258 & 
0.175741 & Not good\\
\hline
\end{tabular}%
}
\end{table}

\begin{table}[H]
\caption{Decision rules induced from the updated labelled set $S^{(1)}$ using DRSA.}
\label{3-objective_rule1}
\renewcommand{\arraystretch}{0.9}
\centering\footnotesize
\resizebox{0.9\textwidth}{!}{%
\begin{tabular}{|c|c|l|c|}
\hline
Type & Rule & Condition $\Rightarrow$ Decision & Support \\
\hline
\multirow{3}{*}{Not good}
 & 1 & $f_1(\boldsymbol{x}) \ge 1675.488583 \Rightarrow \text{CLASS at most Not good}$ & $6\ (100.00\%)$ \\
 & 2 & $f_2(\boldsymbol{x}) \ge 10.745400 \Rightarrow \text{CLASS at most Not good}$ & $1\ (16.67\%)$ \\
 & 3 & $f_3(\boldsymbol{x}) \ge 0.185386 \Rightarrow \text{CLASS at most Not good}$ & $4\ (66.67\%)$ \\
\hline
\multirow{3}{*}{Good}
 & 1 & $f_1(\boldsymbol{x}) \le 1670.784256 \Rightarrow \text{CLASS at least Good}$ & $4\ (100.00\%)$ \\
 & 2 & $f_2(\boldsymbol{x}) \le 8.312887 \ \wedge\ f_3(\boldsymbol{x}) \le 0.070030 \Rightarrow \text{CLASS at least Good}$ & $1\ (25.00\%)$ \\
 & 3 & $f_2(\boldsymbol{x}) \le 7.697593 \ \wedge\ f_3(\boldsymbol{x}) \le 0.104354 \Rightarrow \text{CLASS at least Good}$ & $2\ (50.00\%)$ \\
\hline
\end{tabular}%
}
\end{table}


\begin{table}[H]
\caption{Set $S^{(2)}$ of representative Pareto-optimal solutions obtained at iteration $t=2$ under setting B.}
\label{3-objective_B_S2}
\renewcommand{\arraystretch}{0.85}
\centering\footnotesize
\resizebox{0.55\textwidth}{!}{%
\begin{tabular}{|l|c|c|c|c|}
\hline
 & $f_1(\boldsymbol{x})$ & $f_2(\boldsymbol{x})$ & $f_3(\boldsymbol{x})$ & Matching ``Good'' class rules\\
\hline
$\boldsymbol{x}_1''$ & 1670.784256 & 8.502078 & 0.054583 & \#1 \\
$\boldsymbol{x}_2''$ & 1666.351830 & 6.944800 & 0.092600 & \#1,3 \\
$\boldsymbol{x}_3''$ & 1670.784256 & 6.899169 & 0.175741 & \#1 \\
$\boldsymbol{x}_4''$ & 1663.780880 & 7.697593 & 0.104354 & \#1,3 \\
$\boldsymbol{x}_5''$ & 1664.704583 & 7.427126 & 0.106932 & \#1 \\
$\boldsymbol{x}_6''$ & 1665.530399 & 7.185321 & 0.102779 & \#1,3 \\
$\boldsymbol{x}_7''$ & 1662.364344 & 8.112365 & 0.085583 & \#1 \\
$\boldsymbol{x}_8''$ & 1661.743635 & 8.305292 & 0.070736 & \#1 \\
$\boldsymbol{x}_9''$ & 1663.037228 & 7.915340 & 0.096737 & \#1 \\
\hline
\end{tabular}%
}
\end{table}

\begin{figure}[H]
\centering
\includegraphics[width=1.0\textwidth]{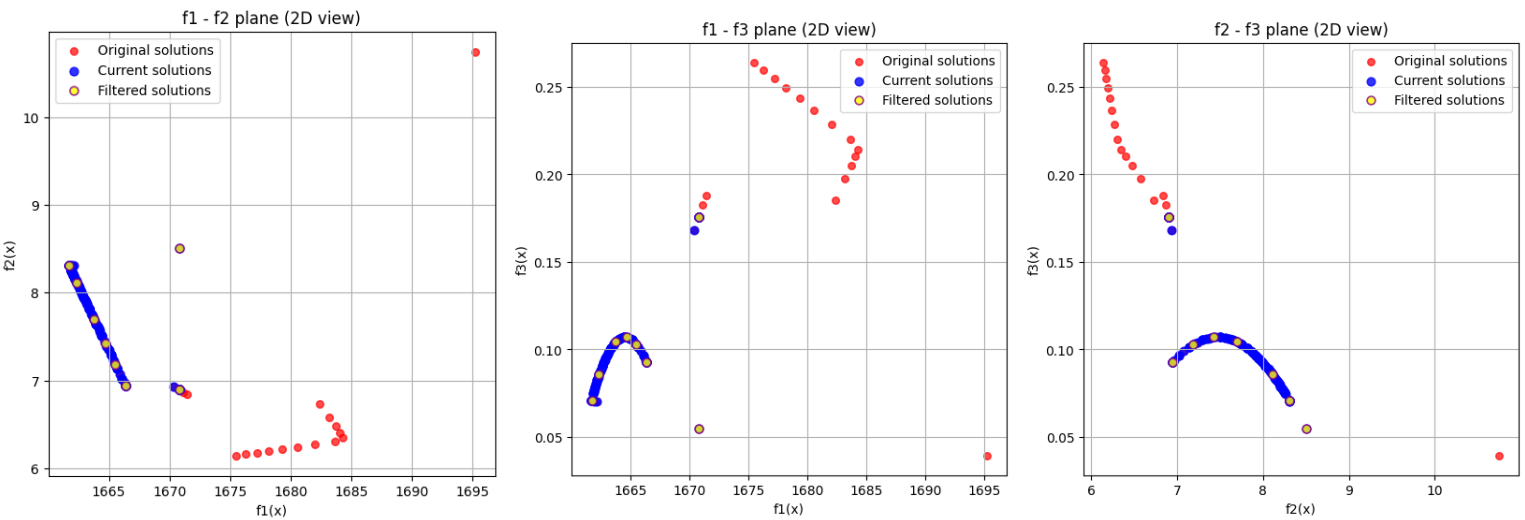}
\caption{Visualization of Pareto-optimal solutions obtained at iteration $t=2$ under setting B.}
\label{fig:B_S2}
\end{figure}

Figure~\ref{fig:B_S2} visualizes, in 2-D projections, three types of solutions, analogously to setting A.

\begin{figure}[H]
\centering
\includegraphics[width=1.0\textwidth]{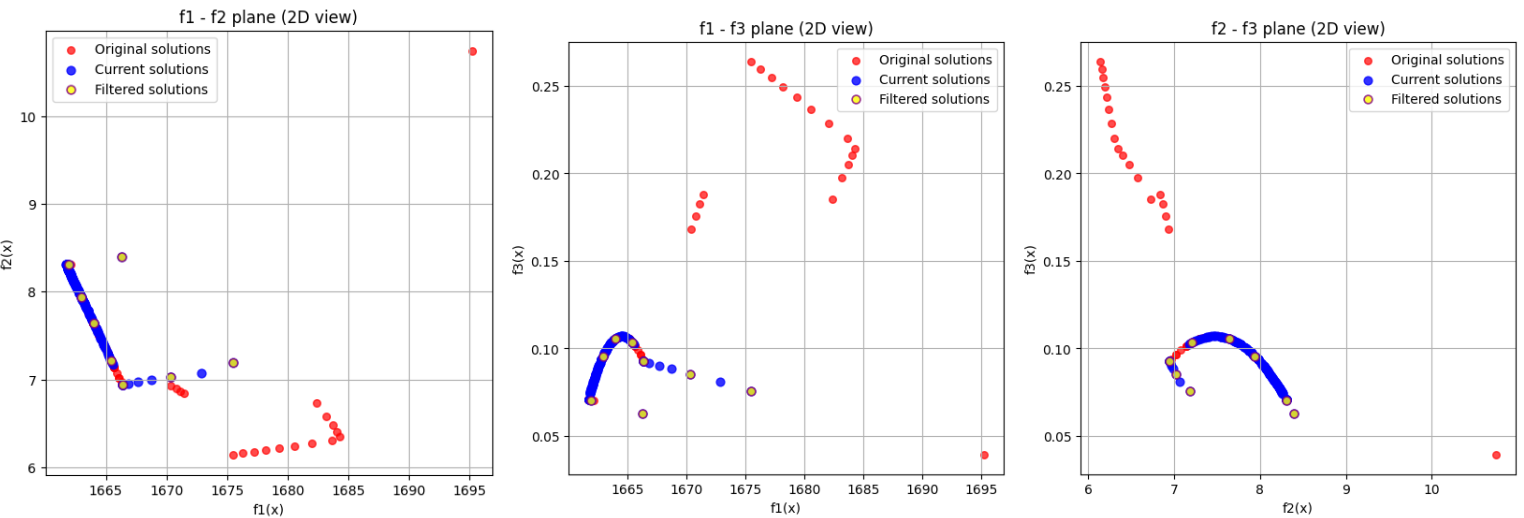}
\caption{Visualization of Paretro-optimal solutions obtained at iteration $t=3$ under setting B.}
\label{fig:B_S3}
\end{figure}

\begin{figure}[H]
\centering
\includegraphics[width=1.0\textwidth]{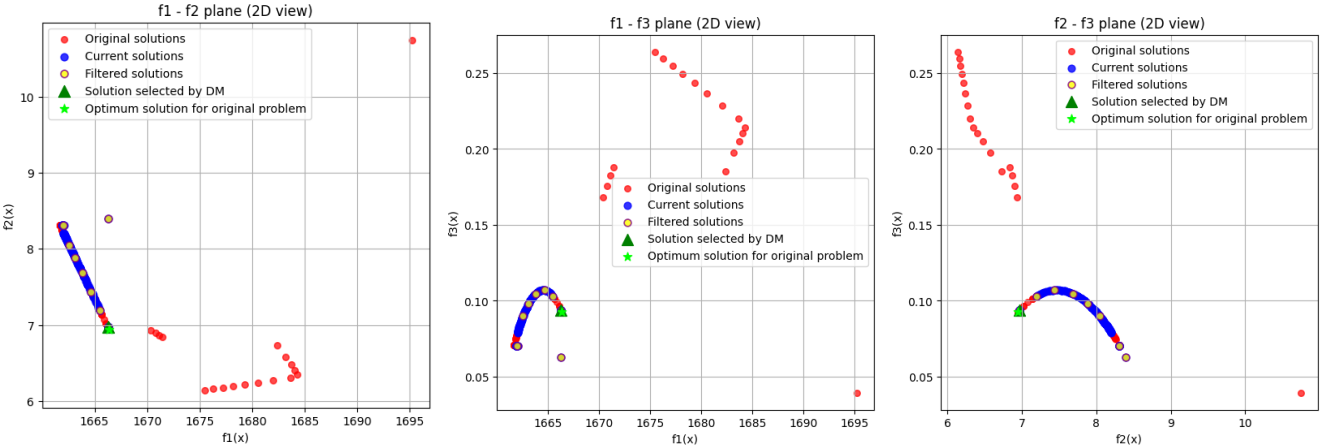}
\caption{Visualization of solutions obtained at iteration $t=4$ under setting B.}
\label{fig:B_S4}
\end{figure}

Tables \ref{3-objective_B_S3}, \ref{3-objective_B_S4}, and Figures \ref{fig:B_S3}, \ref{fig:B_S4}, present the results of iterations 3 and 4.

\begin{table}[H]
\caption{Set $S^{(3)}$ of representative Pareto-optimal solutions obtained at iteration $t=3$ under setting B.}
\label{3-objective_B_S3}
\renewcommand{\arraystretch}{0.85}
\centering\footnotesize
\resizebox{0.4\textwidth}{!}{%
\begin{tabular}{|l|c|c|c|}
\hline
 & $f_1(\boldsymbol{x})$ & $f_2(\boldsymbol{x})$ & $f_3(\boldsymbol{x})$ \\
\hline
$\boldsymbol{x}_1'''$ & 1666.262570 & 8.392609 & 0.062623 \\
$\boldsymbol{x}_2'''$ & 1675.487582 & 7.190908 & 0.075422 \\
$\boldsymbol{x}_3'''$ & 1670.367728 & 7.022397 & 0.085390 \\
$\boldsymbol{x}_4'''$ & 1666.351830 & 6.944800 & 0.092600 \\
$\boldsymbol{x}_5'''$ & 1661.964228 & 8.309554 & 0.070340 \\
$\boldsymbol{x}_6'''$ & 1665.452206 & 7.208217 & 0.103434 \\
$\boldsymbol{x}_7'''$ & 1663.971480 & 7.641784 & 0.105511 \\
$\boldsymbol{x}_8'''$ & 1662.956683 & 7.938924 & 0.095615 \\
$\boldsymbol{x}_9'''$ & 1662.243113 & 8.147863 & 0.083144 \\
\hline
\end{tabular}%
}
\end{table}

\begin{table}[H]
\caption{Set $S^{(4)}$ of representative Pareto-optimal solutions obtained at iteration $t=4$ under setting B.}
\label{3-objective_B_S4}
\renewcommand{\arraystretch}{0.85}
\centering\footnotesize
\resizebox{0.4\textwidth}{!}{%
\begin{tabular}{|l|c|c|c|}
\hline
 & $f_1(\boldsymbol{x})$ & $f_2(\boldsymbol{x})$ & $f_3(\boldsymbol{x})$ \\
\hline
$\boldsymbol{x}_1''''$ & 1666.262536 & 8.392640 & 0.062623 \\
$\boldsymbol{x}_2''''$ & \textbf{1666.262570} & \textbf{6.970936} & \textbf{0.093998} \\
$\boldsymbol{x}_3''''$ & 1665.491398 & 7.196741 & 0.103113 \\
$\boldsymbol{x}_4''''$ & 1662.013806 & 8.310513 & 0.070251 \\
$\boldsymbol{x}_5''''$ & 1664.671040 & 7.436948 & 0.106972 \\
$\boldsymbol{x}_6''''$ & 1663.139845 & 7.885293 & 0.098082 \\
$\boldsymbol{x}_7''''$ & 1663.818600 & 7.686549 & 0.104609 \\
$\boldsymbol{x}_8''''$ & 1662.593128 & 8.045376 & 0.089830 \\
$\boldsymbol{x}_9''''$ & 1662.119148 & 8.184161 & 0.080513 \\
\hline
\end{tabular}%
}
\end{table}

In iteration 4 of setting B, the set $S^{(4)}$ of representative Pareto-optimal solutions is even smaller and more focused than in case of setting A. 
As in our didactic example, to evaluate the effectiveness of the interactive procedure without (A) and with (B) active learning, we measure the average reduction of the Pareto front per classification query posed to the DM, using the CPPFM indicator.  
Overall, the original CPPFM is $34.17925545$, the final CPPFM in setting A is reduced to $0.903242742$. Taking into account that 36 classification queries were addressed to the DM in this setting, the average reduction of the original preference-based Pareto front is $2.70\%$ per classification query. The final CPPFM in setting B is reduced to $0.267889459$. Taking into account that 12 classification queries were addressed to the DM in this setting, the average reduction of the original preference-based Pareto front is $8.27\%$ per classification query. This means that active learning in setting B speeds up the convergence of the procedure by a factor of 3.06 compared to setting A.

Thus, we can assume that one of these solutions, e.g., solution $\boldsymbol{x}_2''''$, is the best-compromise solution. In fact, it yields the highest utility value $U(\boldsymbol{x}_2'''') = 0.536306$ among all solutions in $S^{(4)}$. Moreover, this utility value is reasonably close to the optimum of the initial model, $U(\boldsymbol{x}) = 0.542782$. According to the quality indicator defined above, the result indicates that the quality value of the selected best-compromise solution achieves approximately $98.81\%$ of the optimal utility value, which further confirms that the proposed approach is capable of identifying solutions that are very close to the optimal preference-based solution.

The argument supporting the good quality of this solution is provided by the following matching ``Good'' class rule generated in the last iteration from $S^{(L)}$, augmented with three solutions classified in iterations 2–4:
\begin{itemize}
	\item  if $f_3(\boldsymbol{x}) \le 1666.26257$, then $\boldsymbol{x}$ is Good.
\end{itemize}

\vspace{12pt} 
 {We next consider the \textbf{5-objective benchmark}.}

Table~\ref{5-objective_S0} reports the first labelled set $S^{(L)}$ of Pareto-optimal solutions, i.e., set $S^{(0)}$ with the corresponding judgments provided by the DM.

\begin{table}[H]
\caption{Set $S^{(0)}$ of representative Pareto-optimal solutions and the DM's judgments.}
\label{5-objective_S0}
\renewcommand{\arraystretch}{0.85}
\centering\footnotesize
\resizebox{0.8\textwidth}{!}{%
\begin{tabular}{|l|c|c|c|c|c|c|}
\hline
 & $f_1(\boldsymbol{x})$ & $f_2(\boldsymbol{x})$ & $f_3(\boldsymbol{x})$ & $f_4(\boldsymbol{x})$ & $f_5(\boldsymbol{x})$ & Class \\
\hline
$\boldsymbol{x}_1$ & 71893.27618 & 1230.067934 & 2437332.517 & 328088.3262 & 227.227157 & Good \\
$\boldsymbol{x}_2$ & 70863.35645 & 1296.847179 & 2162109.273 & 481390.5194 & 295.921454 & Good \\
$\boldsymbol{x}_3$ & 71706.58647 & 1076.846433 & 2387443.826 & 351700.1916 & 392.047725 & Good \\
$\boldsymbol{x}_4$ & 73450.51070 & 1123.354278 & 2853468.965 & 183752.1735 & 163.054774 & Not good \\
$\boldsymbol{x}_5$ & 69200.68893 & 1348.298817 & 1717798.192 & 893927.0360 & 519.447193 & Not good \\
$\boldsymbol{x}_6$ & 73429.92764 & 1350.000000 & 2847968.597 & 185164.5972 & 8.725919 & Not good \\
$\boldsymbol{x}_7$ & 70062.43475 & 1279.927516 & 1948080.683 & 648610.0313 & 428.081325 & Good \\
$\boldsymbol{x}_8$ & 70641.44022 & 1101.445880 & 2102807.074 & 522842.5574 & 519.447193 & Not good \\
$\boldsymbol{x}_9$ & 73332.11591 & 911.092181 & 2821830.579 & 192031.0920 & 392.047725 & Not good \\
\hline
\end{tabular}%
}
\end{table}

Table~\ref{5-objective_rule0} reports the rules induced from Table \ref{5-objective_S0}.

\begin{table}[H]
\caption{Decision rules induced from the initial labelled set $S^{(0)}$ using DRSA.}
\label{5-objective_rule0}
\renewcommand{\arraystretch}{0.9}
\centering\footnotesize
\resizebox{1.0\textwidth}{!}{%
\begin{tabular}{|c|c|l|c|}
\hline
Type & Rule & Condition $\Rightarrow$ Decision & Support \\
\hline
\multirow{7}{*}{Not good}
 & 1 & $f_1(\boldsymbol{x}) \ge 73332.115910 \Rightarrow \text{CLASS at most Not good}$ & $3\ (60.00\%)$ \\
 & 2 & $f_2(\boldsymbol{x}) \ge 1348.298817 \Rightarrow \text{CLASS at most Not good}$ & $2\ (40.00\%)$ \\
 & 3 & $f_3(\boldsymbol{x}) \ge 2821830.579000 \Rightarrow \text{CLASS at most Not good}$ & $3\ (60.00\%)$ \\
 & 4 & $f_4(\boldsymbol{x}) \ge 893927.036000 \Rightarrow \text{CLASS at most Not good}$ & $1\ (20.00\%)$ \\
 & 5 & $f_5(\boldsymbol{x}) \ge 519.447193 \Rightarrow \text{CLASS at most Not good}$ & $2\ (40.00\%)$ \\
 & 6 & $f_1(\boldsymbol{x}) \ge 70641.440220 \ \wedge\ f_4(\boldsymbol{x}) \ge 522842.557400 \Rightarrow \text{CLASS at most Not good}$ & $1\ (20.00\%)$ \\
 & 7 & $f_3(\boldsymbol{x}) \ge 2102807.074000 \ \wedge\ f_4(\boldsymbol{x}) \ge 522842.557400 \Rightarrow \text{CLASS at most Not good}$ & $1\ (20.00\%)$ \\
\hline
\multirow{18}{*}{Good}
 & 1 & $f_1(\boldsymbol{x}) \le 71706.586470 \ \wedge\ f_2(\boldsymbol{x}) \le 1076.846433 \Rightarrow \text{CLASS at least Good}$ & $1\ (25.00\%)$ \\
 & 2 & $f_1(\boldsymbol{x}) \le 70062.434750 \ \wedge\ f_2(\boldsymbol{x}) \le 1279.927516 \Rightarrow \text{CLASS at least Good}$ & $1\ (25.00\%)$ \\
 & 3 & $f_1(\boldsymbol{x}) \le 71893.276180 \ \wedge\ f_4(\boldsymbol{x}) \le 328088.326200 \Rightarrow \text{CLASS at least Good}$ & $1\ (25.00\%)$ \\
 & 4 & $f_1(\boldsymbol{x}) \le 70863.356450 \ \wedge\ f_4(\boldsymbol{x}) \le 481390.519400 \Rightarrow \text{CLASS at least Good}$ & $1\ (25.00\%)$ \\
 & 5 & $f_1(\boldsymbol{x}) \le 71706.586470 \ \wedge\ f_4(\boldsymbol{x}) \le 351700.191600 \Rightarrow \text{CLASS at least Good}$ & $1\ (25.00\%)$ \\
 & 6 & $f_1(\boldsymbol{x}) \le 70062.434750 \ \wedge\ f_4(\boldsymbol{x}) \le 648610.031300 \Rightarrow \text{CLASS at least Good}$ & $1\ (25.00\%)$ \\
 & 7 & $f_1(\boldsymbol{x}) \le 71893.276180 \ \wedge\ f_5(\boldsymbol{x}) \le 227.227157 \Rightarrow \text{CLASS at least Good}$ & $1\ (25.00\%)$ \\
 & 8 & $f_1(\boldsymbol{x}) \le 71706.586470 \ \wedge\ f_5(\boldsymbol{x}) \le 392.047725 \Rightarrow \text{CLASS at least Good}$ & $2\ (50.00\%)$ \\
 & 9 & $f_1(\boldsymbol{x}) \le 70062.434750 \ \wedge\ f_5(\boldsymbol{x}) \le 428.081325 \Rightarrow \text{CLASS at least Good}$ & $1\ (25.00\%)$ \\
 & 10 & $f_2(\boldsymbol{x}) \le 1076.846433 \ \wedge\ f_3(\boldsymbol{x}) \le 2387443.826000 \Rightarrow \text{CLASS at least Good}$ & $1\ (25.00\%)$ \\
 & 11 & $f_2(\boldsymbol{x}) \le 1279.927516 \ \wedge\ f_3(\boldsymbol{x}) \le 1948080.683000 \Rightarrow \text{CLASS at least Good}$ & $1\ (25.00\%)$ \\
 & 12 & $f_3(\boldsymbol{x}) \le 2437332.517000 \ \wedge\ f_4(\boldsymbol{x}) \le 328088.326200 \Rightarrow \text{CLASS at least Good}$ & $1\ (25.00\%)$ \\
 & 13 & $f_3(\boldsymbol{x}) \le 2162109.273000 \ \wedge\ f_4(\boldsymbol{x}) \le 481390.519400 \Rightarrow \text{CLASS at least Good}$ & $1\ (25.00\%)$ \\
 & 14 & $f_3(\boldsymbol{x}) \le 2387443.826000 \ \wedge\ f_4(\boldsymbol{x}) \le 351700.191600 \Rightarrow \text{CLASS at least Good}$ & $1\ (25.00\%)$ \\
 & 15 & $f_3(\boldsymbol{x}) \le 1948080.683000 \ \wedge\ f_4(\boldsymbol{x}) \le 648610.031300 \Rightarrow \text{CLASS at least Good}$ & $1\ (25.00\%)$ \\
 & 16 & $f_3(\boldsymbol{x}) \le 2437332.517000 \ \wedge\ f_5(\boldsymbol{x}) \le 227.227157 \Rightarrow \text{CLASS at least Good}$ & $1\ (25.00\%)$ \\
 & 17 & $f_3(\boldsymbol{x}) \le 2387443.826000 \ \wedge\ f_5(\boldsymbol{x}) \le 392.047725 \Rightarrow \text{CLASS at least Good}$ & $2\ (50.00\%)$ \\
 & 18 & $f_3(\boldsymbol{x}) \le 1948080.683000 \ \wedge\ f_5(\boldsymbol{x}) \le 428.081325 \Rightarrow \text{CLASS at least Good}$ & $1\ (25.00\%)$ \\
\hline
\end{tabular}%
}
\end{table}

Table~\ref{5-objective_S1} presents the set of representative Pareto-optimal solutions obtained at iteration $t=1$, after converting the induced decision rules into additional constraints of the optimization model.  

\begin{table}[H]
\caption{Set $S^{(1)}$ of representative Pareto-optimal solutions obtained at iteration $t=1$.}
\label{5-objective_S1}
\renewcommand{\arraystretch}{0.85}
\centering\footnotesize
\resizebox{0.85\textwidth}{!}{%
\begin{tabular}{|l|c|c|c|c|c|c|}
\hline
 & $f_1(\boldsymbol{x})$ & $f_2(\boldsymbol{x})$ & $f_3(\boldsymbol{x})$ & $f_4(\boldsymbol{x})$ & $f_5(\boldsymbol{x})$ & Matching ``Good'' class rules \\
\hline
$\boldsymbol{x}_1'$ & 70538.22589 & 1238.889762 & 2075225.331 & 543325.7510 & 392.047725 & \#8,17\\
$\boldsymbol{x}_2'$ & 71107.39046 & 1328.568328 & 2227321.961 & 439587.2771 & 240.245011 & \#8,17\\
$\boldsymbol{x}_3'$ & 71893.27618 & 1348.297817 & 2437332.517 & 328088.3256 & 140.239246 & \#3,7,12,16\\
$\boldsymbol{x}_4'$ & 69544.14391 & 1279.927516 & 1809578.932 & 786635.7176 & 519.446193 & \#2,11\\
$\boldsymbol{x}_5'$ & 71893.27618 & 1134.477087 & 2437332.518 & 328088.3255 & 310.817750 & \#3\\
$\boldsymbol{x}_6'$ & 70062.43475 & 1188.930055 & 1948080.683 & 648610.0313 & 519.446193 & \#2,6,11,15\\
$\boldsymbol{x}_7'$ & 71893.27618 & 959.257176  & 2437332.518 & 328088.3255 & 507.328858 & \#3\\
$\boldsymbol{x}_8'$ & 70821.21076 & 1076.846433 & 2150846.772 & 489002.5567 & 519.446193 & \#1,10\\
$\boldsymbol{x}_9'$ & 69949.17584 & 1348.297817 & 1917814.746 & 676539.2618 & 385.481797 & \#8,9,17,18\\
\hline
\end{tabular}%
}
\end{table}

Starting from iteration $t=2$, two different interaction settings are also considered in order to investigate their impact on the convergence of the interactive process.
We report only the final iteration $t=4$, presenting the representative solution sets $S^{(4)}$, the corresponding best-compromise solutions, and their associated visualizations.

\paragraph{Setting A}

In iteration $t=4$, after conversion of the rules into constraints of the optimization model, the final set of representative Pareto-optimal solutions is calculated and presented in Table \ref{5-objective_A_S4}.
\begin{table}[H]
\caption{Set $S^{(4)}$ of representative Pareto-optimal solutions obtained at iteration $t=4$ under setting A.}
\label{5-objective_A_S4}
\renewcommand{\arraystretch}{0.85}
\centering\footnotesize
\resizebox{0.75\textwidth}{!}{%
\begin{tabular}{|l|c|c|c|c|c|}
\hline
 & $f_1(\boldsymbol{x})$ & $f_2(\boldsymbol{x})$ & $f_3(\boldsymbol{x})$ & $f_4(\boldsymbol{x})$ & $f_5(\boldsymbol{x})$ \\
\hline
$\boldsymbol{x}_1''''$ & 71893.27618 & 1348.297817 & 2437332.518 & 328088.3255 & 140.239245 \\
$\boldsymbol{x}_2''''$ & 71138.09563 & 1150.053113 & 2235527.236 & 434591.6121 & 392.047725 \\
$\boldsymbol{x}_3''''$ & \textbf{71893.27618} & \textbf{1116.432823} & \textbf{2437332.517} & \textbf{328088.3261} & \textbf{328.231475} \\
$\boldsymbol{x}_4''''$ & 71893.27535 & 1022.436742 & 2437332.517 & 328088.3009 & 428.716290 \\
$\boldsymbol{x}_5''''$ & 71138.09563 & 1341.125091 & 2235527.236 & 434591.6121 & 227.227157 \\
$\boldsymbol{x}_6''''$ & 70639.36441 & 1333.784493 & 2102252.360 & 523247.1720 & 295.921454 \\
$\boldsymbol{x}_7''''$ & 70587.28202 & 1231.112858 & 2088334.495 & 533490.1001 & 392.047725 \\
$\boldsymbol{x}_8''''$ & 71837.52205 & 1237.585731 & 2422433.463 & 334969.1879 & 227.227157 \\
$\boldsymbol{x}_9''''$ & 69705.55850 & 1345.751181 & 1852713.408 & 740760.5577 & 428.081325 \\
\hline
\end{tabular}%
}
\end{table}

Thus, we can assume that one of these solutions, e.g., solution $\boldsymbol{x}_3''''$ yields the highest utility value $U(\boldsymbol{x}_3'''') = 0.017279$ among all considered solutions, so it has been selected by the DM as the best-compromise solution. According to the quality indicator defined above, the result indicates that the quality value of the selected best-compromise solution achieves approximately  $88.98\%$ of the optimal utility value.

The argument supporting the good quality of this solution is provided by the following matching ``Good'' class decision rule generated in the third iteration.
\begin{itemize}
	\item  if $f_3(\boldsymbol{x}) \le 2437332.5170$ and $f_4(\boldsymbol{x}) \le 328088.326200$, then $\boldsymbol{x}$ is Good.
\end{itemize}

Figure B.1, shown in Appendix B of the Supplementary Material, visualizes the Pareto-optimal solutions in 2D projections, following the same convention as the previous 3-objective benchmark.

\paragraph{Setting B}

In iteration $t=4$, after conversion of the rules into constraints of the optimization model, the final set of representative Pareto-optimal solutions is calculated and presented in Table \ref{5-objective_B_S4}.
\begin{table}[H]
\caption{Set $S^{(4)}$ of representative Pareto-optimal solutions obtained at iteration $t=4$ under setting A.}
\label{5-objective_B_S4}
\renewcommand{\arraystretch}{0.85}
\centering\footnotesize
\resizebox{0.75\textwidth}{!}{%
\begin{tabular}{|l|c|c|c|c|c|}
\hline
 & $f_1(\boldsymbol{x})$ & $f_2(\boldsymbol{x})$ & $f_3(\boldsymbol{x})$ & $f_4(\boldsymbol{x})$ & $f_5(\boldsymbol{x})$ \\
\hline
$\boldsymbol{x}_1''''$ & 70863.12887 & 1296.847179 & 2162048.458 & 481431.2160 & 295.921454 \\
$\boldsymbol{x}_2''''$ & 
\textbf{71893.27618} & 
\textbf{1164.918370} & 
\textbf{2437332.518} & \textbf{328088.3255} & \textbf{282.720873} \\
$\boldsymbol{x}_3''''$ & 70062.43570 & 1279.882171 & 1948080.937 & 648609.8014 & 428.081325 \\
$\boldsymbol{x}_4''''$ & 71893.27618 & 1092.942854 & 2437332.517 & 328088.3261 & 351.757581 \\
$\boldsymbol{x}_5''''$ & 71893.27618 & 1022.437441 & 2437332.518 & 328088.3255 & 428.716290 \\
$\boldsymbol{x}_6''''$ & 71884.36819 & 1333.783493 & 2434952.056 & 329177.7057 & 150.985617 \\
$\boldsymbol{x}_7''''$ & 70863.35645 & 1152.587579 & 2162109.273 & 481390.5194 & 428.716290 \\
$\boldsymbol{x}_8''''$ & 71183.92698 & 1333.783493 & 2247774.651 & 427238.2462 & 227.227157 \\
$\boldsymbol{x}_9''''$ & 71841.31812 & 1253.119231 & 2423447.876 & 334495.5797 & 214.542154 \\
\hline
\end{tabular}%
}
\end{table}

Under setting B, the final set $S^{(4)}$ of representative Pareto-optimal solutions is much smaller and more focused than in case of setting A. 
The effectiveness of the interactive procedure is evaluated using the CPPFM indicator, as described in the three-objective example. Overall, the original CPPFM is $7.68326 \times 10^{20}$, the final CPPFM in setting A is reduced to $4.9615 \times 10^{19}$. Taking into account that 36 classification queries were addressed to the DM in this setting, the average reduction of the original preference-based Pareto front is $2.60\%$ per classification query. The final CPPFM in setting B is reduced to $2.4826 \times 10^{19}$. Taking into account that 12 classification queries were addressed to the DM in this setting, the average reduction of the original preference-based Pareto front is $8.06\%$ per classification query. This means that active learning in setting B speeds up the convergence of the procedure by a factor of 3.10 compared to setting A.

Thus, we can assume that one of these solutions, e.g., solution $\boldsymbol{x}_2''''$, is the best-compromise solution. It yields the highest utility value $U(\boldsymbol{x}_2'''') = 0.016951$ among all solutions in $S^{(4)}$. Moreover, this utility value is reasonably close to the optimum of the initial model, $U(\boldsymbol{x}) = 0.019418$. According to the quality indicator defined above, the result indicates that the quality value of the selected best-compromise solution achieves approximately $87.30\%$ of the optimal utility value, which further confirms that the proposed approach is capable of identifying solutions that are close to the optimal preference-based solution.

The argument supporting the good quality of this solution is provided by the following matching ``Good'' class rules generated in the last iteration from $S^{(L)}$, augmented with three solutions classified in iterations 2-4:
\begin{itemize}
    \setlength{\itemsep}{2pt}
    \setlength{\parskip}{0pt}
	\item  if $f_1(\boldsymbol{x}) \le 71893.276180$ and $f_4(\boldsymbol{x}) \le 328088.325500$, then $\boldsymbol{x}$ is Good,
	\item  if $f_3(\boldsymbol{x}) \le 2437332.5180$ and $f_4(\boldsymbol{x}) \le 328088.325500$, then $\boldsymbol{x}$ is Good.
\end{itemize}

Figure B.2, shown in Appendix B of the Supplementary Material, visualizes the Pareto-optimal solutions in 2D projections, following the same convention as before. 

\vspace{12pt}
 {We finally consider the \textbf{7-objective benchmark}.}

Table~\ref{7-objective_S0} reports the first labelled set $S^{(L)}$ of Pareto-optimal solutions, i.e., set $S^{(0)}$ with the corresponding judgments provided by the DM.

\begin{table}[H]
\caption{Set $S^{(0)}$ of representative Pareto-optimal solutions and the DM's judgments.}
\label{7-objective_S0}
\renewcommand{\arraystretch}{0.85}
\centering\footnotesize
\resizebox{0.97\textwidth}{!}{%
\begin{tabular}{|l|c|c|c|c|c|c|c|c|}
\hline
 & $f_1(\boldsymbol{x})$ & $f_2(\boldsymbol{x})$ & $f_3(\boldsymbol{x})$ & $f_4(\boldsymbol{x})$ & $f_5(\boldsymbol{x})$ & $f_6(\boldsymbol{x})$ & $f_7(\boldsymbol{x})$ & Class \\
\hline
$\boldsymbol{x}_1$ & 143.395017 & 82.898534 & -2372.878904 & -5.690403 & 4.449258 & -6855.996686 & -12095.23068 & Not good \\
$\boldsymbol{x}_2$ & 174.030000 & 111.696667 & -2915.129997 & -1.626666 & 2.710000 & -7035.653334 & -14874.11442 & Not good \\
$\boldsymbol{x}_3$ & 174.955548 & 98.897432 & -2414.157721 & 41.050851 & 3.856050 & -7447.280122 & -10237.16308 & Good \\
$\boldsymbol{x}_4$ & 154.396652 & 98.236483 & -2426.063063 & 15.245613 & 3.262514 & -6943.726847 & -12002.94656 & Good \\
$\boldsymbol{x}_5$ & 154.723645 & 92.144676 & -2217.779492 & 24.385492 & 5.523429 & -7450.189391 & -8696.314722 & Not good \\
$\boldsymbol{x}_6$ & 183.025150 & 98.067652 & -2704.152853 & 19.362016 & 3.378700 & -7444.391557 & -12536.24037 & Not good \\
$\boldsymbol{x}_7$ & 162.926962 & 73.631171 & -2240.199465 & 41.398243 & 4.305784 & -7516.924330 & -8628.774288 & Not good \\
$\boldsymbol{x}_8$ & 177.426040 & 119.491180 & -2573.462313 & 20.718020 & 4.935559 & -7510.993154 & -11084.44190 & Not good \\
$\boldsymbol{x}_9$ & 161.966333 & 114.509970 & -2671.805585 & -1.640835 & 3.935043 & -6902.126521 & -13651.71462 & Not good \\
\hline
\end{tabular}%
}
\end{table}

Table~\ref{7-objective_rule0} reports the rules induced from Table \ref{7-objective_S0}.

Table~\ref{7-objective_S1} presents the representative Pareto-optimal solutions obtained at iteration $t=1$, after converting the induced decision rules into additional constraints of the optimization model.  

Similar to the 5-objective benchmark, we report only the final iteration $t=4$, presenting the representative solution sets $S^{(4)}$, the corresponding best-compromise solutions, and their associated visualizations.

\begin{table}[H]
\caption{Decision rules induced from the initial labelled set $S^{(0)}$ using DRSA.}
\label{7-objective_rule0}
\renewcommand{\arraystretch}{0.9}
\centering\footnotesize
\resizebox{1.0\textwidth}{!}{%
\begin{tabular}{|c|c|l|c|}
\hline
Type & Rule & Condition $\Rightarrow$ Decision & Support \\
\hline
\multirow{10}{*}{Not good}
 & 1 & $f_1(\boldsymbol{x}) \le 143.395017 \Rightarrow \text{CLASS at most Not good}$ & $1\ (14.29\%)$ \\
 & 2 & $f_2(\boldsymbol{x}) \le 98.067652 \Rightarrow \text{CLASS at most Not good}$ & $4\ (57.14\%)$ \\
 & 3 & $f_3(\boldsymbol{x}) \le -2573.462313 \Rightarrow \text{CLASS at most Not good}$ & $4\ (57.14\%)$ \\
 & 4 & $f_4(\boldsymbol{x}) \le -1.626666 \Rightarrow \text{CLASS at most Not good}$ & $3\ (42.86\%)$ \\
 & 5 & $f_5(\boldsymbol{x}) \ge 3.935043 \Rightarrow \text{CLASS at most Not good}$ & $5\ (71.43\%)$ \\
 & 6 & $f_6(\boldsymbol{x}) \le -7450.189391 \Rightarrow \text{CLASS at most Not good}$ & $3\ (42.86\%)$ \\
 & 7 & $f_7(\boldsymbol{x}) \le -12095.230680 \Rightarrow \text{CLASS at most Not good}$ & $4\ (57.14\%)$ \\
 & 8 & $f_1(\boldsymbol{x}) \le 174.030000 \ \wedge\ f_6(\boldsymbol{x}) \le -7035.653334 \Rightarrow \text{CLASS at most Not good}$ & $3\ (42.86\%)$ \\
 & 9 & $f_4(\boldsymbol{x}) \le 19.362016 \ \wedge\ f_5(\boldsymbol{x}) \ge 3.378700 \Rightarrow \text{CLASS at most Not good}$ & $3\ (42.86\%)$ \\
 & 10 & $f_4(\boldsymbol{x}) \le 19.362016 \ \wedge\ f_6(\boldsymbol{x}) \le -7444.391557 \Rightarrow \text{CLASS at most Not good}$ & $1\ (14.29\%)$ \\
\hline
\multirow{20}{*}{Good}
 & 1 & $f_1(\boldsymbol{x}) \ge 174.955548 \ \wedge\ f_3(\boldsymbol{x}) \ge -2414.157721 \Rightarrow \text{CLASS at least Good}$ & $1\ (50.00\%)$ \\
 & 2 & $f_1(\boldsymbol{x}) \ge 174.955548 \ \wedge\ f_4(\boldsymbol{x}) \ge 41.050851 \Rightarrow \text{CLASS at least Good}$ & $1\ (50.00\%)$ \\
 & 3 & $f_1(\boldsymbol{x}) \ge 174.955548 \ \wedge\ f_7(\boldsymbol{x}) \ge -10237.163080 \Rightarrow \text{CLASS at least Good}$ & $1\ (50.00\%)$ \\
 & 4 & $f_2(\boldsymbol{x}) \ge 98.236483 \ \wedge\ f_3(\boldsymbol{x}) \ge -2426.063063 \Rightarrow \text{CLASS at least Good}$ & $2\ (100.00\%)$ \\
 & 5 & $f_2(\boldsymbol{x}) \ge 98.897432 \ \wedge\ f_4(\boldsymbol{x}) \ge 41.050851 \Rightarrow \text{CLASS at least Good}$ & $1\ (50.00\%)$ \\
 & 6 & $f_2(\boldsymbol{x}) \ge 98.897432 \ \wedge\ f_7(\boldsymbol{x}) \ge -10237.163080 \Rightarrow \text{CLASS at least Good}$ & $1\ (50.00\%)$ \\
 & 7 & $f_3(\boldsymbol{x}) \ge -2414.157721 \ \wedge\ f_5(\boldsymbol{x}) \le 3.856050 \Rightarrow \text{CLASS at least Good}$ & $1\ (50.00\%)$ \\
 & 8 & $f_3(\boldsymbol{x}) \ge -2426.063063 \ \wedge\ f_5(\boldsymbol{x}) \le 3.262514 \Rightarrow \text{CLASS at least Good}$ & $1\ (50.00\%)$ \\
 & 9 & $f_4(\boldsymbol{x}) \ge 41.050851 \ \wedge\ f_5(\boldsymbol{x}) \le 3.856050 \Rightarrow \text{CLASS at least Good}$ & $1\ (50.00\%)$ \\
 & 10 & $f_4(\boldsymbol{x}) \ge 15.245613 \ \wedge\ f_5(\boldsymbol{x}) \le 3.262514 \Rightarrow \text{CLASS at least Good}$ & $1\ (50.00\%)$ \\
 & 11 & $f_4(\boldsymbol{x}) \ge 41.050851 \ \wedge\ f_6(\boldsymbol{x}) \ge -7447.280122 \Rightarrow \text{CLASS at least Good}$ & $1\ (50.00\%)$ \\
 & 12 & $f_4(\boldsymbol{x}) \ge 15.245613 \ \wedge\ f_6(\boldsymbol{x}) \ge -6943.726847 \Rightarrow \text{CLASS at least Good}$ & $1\ (50.00\%)$ \\
 & 13 & $f_5(\boldsymbol{x}) \le 3.262514 \ \wedge\ f_6(\boldsymbol{x}) \ge -6943.726847 \Rightarrow \text{CLASS at least Good}$ & $1\ (50.00\%)$ \\
 & 14 & $f_5(\boldsymbol{x}) \le 3.856050 \ \wedge\ f_7(\boldsymbol{x}) \ge -10237.163080 \Rightarrow \text{CLASS at least Good}$ & $1\ (50.00\%)$ \\
 & 15 & $f_5(\boldsymbol{x}) \le 3.262514 \ \wedge\ f_7(\boldsymbol{x}) \ge -12002.946560 \Rightarrow \text{CLASS at least Good}$ & $1\ (50.00\%)$ \\
 & 16 & $f_6(\boldsymbol{x}) \ge -7447.280122 \ \wedge\ f_7(\boldsymbol{x}) \ge -10237.163080 \Rightarrow \text{CLASS at least Good}$ & $1\ (50.00\%)$ \\
 & 17 & $f_6(\boldsymbol{x}) \ge -6943.726847 \ \wedge\ f_7(\boldsymbol{x}) \ge -12002.946560 \Rightarrow \text{CLASS at least Good}$ & $1\ (50.00\%)$ \\
 & 18 & $f_1(\boldsymbol{x}) \ge 174.955548 \ \wedge\ f_2(\boldsymbol{x}) \ge 98.897432 \ \wedge\ f_5(\boldsymbol{x}) \le 3.856050 \Rightarrow \text{CLASS at least Good}$ & $1\ (50.00\%)$ \\
 & 19 & $f_1(\boldsymbol{x}) \ge 174.955548 \ \wedge\ f_2(\boldsymbol{x}) \ge 98.897432 \ \wedge\ f_6(\boldsymbol{x}) \ge -7447.280122 \Rightarrow \text{CLASS at least Good}$ & $1\ (50.00\%)$ \\
 & 20 & $f_1(\boldsymbol{x}) \ge 154.396652 \ \wedge\ f_3(\boldsymbol{x}) \ge -2426.063063 \ \wedge\ f_6(\boldsymbol{x}) \ge -6943.726847 \Rightarrow \text{CLASS at least Good}$ & $1\ (50.00\%)$ \\
\hline
\end{tabular}%
}
\end{table}

\begin{table}[H]
\caption{Set $S^{(1)}$ of representative Pareto-optimal solutions obtained at iteration $t=1$.}
\label{7-objective_S1}
\renewcommand{\arraystretch}{0.85}
\centering\footnotesize
\resizebox{0.95\textwidth}{!}{%
\begin{tabular}{|l|c|c|c|c|c|c|c|c|}
\hline
 & $f_1(\boldsymbol{x})$ & $f_2(\boldsymbol{x})$ & $f_3(\boldsymbol{x})$ & $f_4(\boldsymbol{x})$ & $f_5(\boldsymbol{x})$ & $f_6(\boldsymbol{x})$ & $f_7(\boldsymbol{x})$ & Matching ``Good'' class rules\\
\hline
$\boldsymbol{x}_1'$ & 166.358011 & 108.738583 & -2517.336336 & 23.832389 & 3.138721 & -7035.652334 & -12095.22968 &\#10 \\
$\boldsymbol{x}_2'$ & 156.459441 & 98.236483  & -2415.366232 & 16.373323 & 3.377697 & -6956.122210 & -11740.01469 &\#4 \\
$\boldsymbol{x}_3'$ & 160.169458 & 98.068652  & -2379.520593 & 19.363016 & 3.778062 & -7035.626333 & -11011.09719 &\#7 \\
$\boldsymbol{x}_4'$ & 174.955548 & 115.739316 & -2573.461289 & 19.700715 & 3.934038 & -7199.159927 & -11832.84658 &\#19 \\
$\boldsymbol{x}_5'$ & 177.714412 & 103.462545 & -2463.277533 & 38.301101 & 3.855996 & -7450.128590 & -10621.70221 &\#18 \\
$\boldsymbol{x}_6'$ & 174.031000 & 98.154606  & -2396.642850 & 40.798984 & 3.934031 & -7447.280122 & -10090.40451 &\#16 \\
$\boldsymbol{x}_7'$ & 177.984598 & 109.252425 & -2503.455385 & 31.715175 & 3.934043 & -7383.403748 & -11019.67427 &\#19 \\
$\boldsymbol{x}_8'$ & 180.398945 & 104.239266 & -2536.357673 & 35.224452 & 3.653288 & -7450.188391 & -11217.18524 &\#18 \\
$\boldsymbol{x}_9'$ & 179.896176 & 111.756102 & -2573.461313 & 25.775199 & 3.934043 & -7374.732442 & -11538.27602 &\#19 \\
\hline
\end{tabular}%
}
\end{table}

\paragraph{Setting A}

In iteration $t=4$, after conversion of the rules into constraints of the optimization model, the new set of representative Pareto-optimal solutions is calculated and presented in Table \ref{7-objective_A_S4}.
\begin{table}[H]
\caption{Set $S^{(4)}$ of representative Pareto-optimal solutions obtained at iteration $t=4$ under setting A.}
\label{7-objective_A_S4}
\renewcommand{\arraystretch}{0.85}
\centering\footnotesize
\resizebox{0.92\textwidth}{!}{%
\begin{tabular}{|l|c|c|c|c|c|c|c|}
\hline
 & $f_1(\boldsymbol{x})$ & $f_2(\boldsymbol{x})$ & $f_3(\boldsymbol{x})$ & $f_4(\boldsymbol{x})$ & $f_5(\boldsymbol{x})$ & $f_6(\boldsymbol{x})$ & $f_7(\boldsymbol{x})$ \\
\hline
$\boldsymbol{x}_1''''$ & 153.584308 & 98.578524 & -2425.532051 & 12.195325 & 3.377694 & -6927.972959 & -12095.22836 \\
$\boldsymbol{x}_2''''$ & 160.188149 & 98.069732 & -2379.878781 & 19.425133 & 3.772296 & -7035.651334 & -11014.26674 \\
$\boldsymbol{x}_3''''$ & 174.957312 & 112.185526 & -2517.321955 & 26.156700 & 3.855940 & -7247.685811 & -11371.97938 \\
$\boldsymbol{x}_4''''$ & 175.199707 & 99.142619 & -2417.171354 & 41.041192 & 3.855727 & -7450.136694 & -10256.47087 \\
$\boldsymbol{x}_5''''$ & 175.902568 & 103.462539 & -2474.320429 & 37.021320 & 3.613183 & -7362.468608 & -10882.63137 \\
$\boldsymbol{x}_6''''$ & 177.838491 & 104.758898 & -2464.382118 & 37.173660 & 3.931019 & -7449.079792 & -10622.40595 \\
$\boldsymbol{x}_7''''$ & 162.874196 & 102.473351 & -2452.481106 & 24.483134 & 3.221185 & -7033.149667 & -11635.29716 \\
$\boldsymbol{x}_8''''$ & \textbf{165.904415} & \textbf{107.903431} & \textbf{-2505.354895} & \textbf{23.834840} & \textbf{3.174294} & \textbf{-7035.642217} & \textbf{-12002.78524} \\
$\boldsymbol{x}_9''''$ & 179.961941 & 106.546860 & -2517.306945 & 34.209428 & 3.854418 & -7450.139562 & -11037.88843 \\
\hline
\end{tabular}%
}
\end{table}

Thus, we can assume that one of these solutions, e.g., solution $\boldsymbol{x}_8''''$, is the best-compromise solution. It yields the highest utility value $U(\boldsymbol{x}_8'''') = 0.038352$ among all solutions in $S^{(4)}$. According to the quality indicator defined above, the result indicates that the quality value of the selected best-compromise solution achieves approximately $79.06\%$ of the optimal utility value.

The argument supporting the good quality of this solution is provided by the following matching ``Good'' class decision rule generated in the third iteration.
\begin{itemize}
	\item  if $f_5(\boldsymbol{x}) \le 3.262514$ and $f_7(\boldsymbol{x}) \ge -12002.946560$, then $\boldsymbol{x}$ is Good.
\end{itemize}

Figures B.3 and B.4, shown in Appendix B of the Supplementary Material, visualize the Pareto-optimal solutions in 2D projections, following the same convention as the previous benchmarks.

\paragraph{Setting B}

In iteration $t=4$, after conversion of the rules into constraints of the optimization model, the new set of representative Pareto-optimal solutions is calculated and presented in Table \ref{7-objective_B_S4}.
\begin{table}[H]
\caption{Set $S^{(4)}$ of representative Pareto-optimal solutions obtained at iteration $t=4$ under setting B.}
\label{7-objective_B_S4}
\renewcommand{\arraystretch}{0.85}
\centering\footnotesize
\resizebox{0.9\textwidth}{!}{%
\begin{tabular}{|l|c|c|c|c|c|c|c|}
\hline
 & $f_1(\boldsymbol{x})$ & $f_2(\boldsymbol{x})$ & $f_3(\boldsymbol{x})$ & $f_4(\boldsymbol{x})$ & $f_5(\boldsymbol{x})$ & $f_6(\boldsymbol{x})$ & $f_7(\boldsymbol{x})$ \\
\hline
$\boldsymbol{x}_1''''$ & 174.031000 & 98.068652 & -2396.633649 & 40.876867 & 3.930019 & -7447.753633 & -10089.76326 \\
$\boldsymbol{x}_2''''$ & 174.916724 & 98.862117 & -2413.719742 & 41.047981 & 3.855926 & -7446.737302 & -10234.59535 \\
$\boldsymbol{x}_3''''$ & 153.132846 & 98.068652 & -2422.600890 & 11.919459 & 3.377700 & -6926.843614 & -12095.22868 \\
$\boldsymbol{x}_4''''$ & 160.190964 & 98.068652 & -2379.940693 & 19.436884 & 3.771169 & -7035.650665 & -11014.85236 \\
$\boldsymbol{x}_5''''$ & 177.153774 & 104.310261 & -2463.245153 & 37.176037 & 3.855819 & -7424.016821 & -10662.94525 \\
$\boldsymbol{x}_6''''$ & 160.812625 & 103.628633 & -2464.381118 & 21.004324 & 3.190155 & -6989.796314 & -11939.05651 \\
$\boldsymbol{x}_7''''$ & 177.546105 & 102.190282 & -2463.264080 & 39.375617 & 3.774060 & -7449.078792 & -10633.11395 \\
$\boldsymbol{x}_8''''$ & \textbf{163.988996} & \textbf{104.321695} & \textbf{-2463.251579} & \textbf{23.843898} & \textbf{3.276030} & \textbf{-7035.635253} & \textbf{-11685.70503} \\
$\boldsymbol{x}_9''''$ & 162.906081 & 102.275148 & -2450.637077 & 24.660280 & 3.225289 & -7035.651334 & -11610.89974 \\
\hline
\end{tabular}%
}

\end{table}
In this benchmark, under setting B, the final set $S^{(4)}$ of representative Pareto-optimal solutions is again much smaller and more focused than in the case of setting A. 
The effectiveness of the interactive procedure is evaluated using the CPPFM indicator, as described in the previous example. Overall, the original CPPFM is $6.93063 \times 10^{14}$, the final CPPFM in setting A is reduced to $1.07255 \times 10^{12}$. Taking into account that 36 classification queries were addressed to the DM in this setting, the average reduction of the original preference-based Pareto front is $2.77\%$ per classification query. The final CPPFM in setting B is reduced to $2.90951 \times 10^{11}$. Taking into account that 12 classification queries were addressed to the DM in this setting, the average reduction of the original preference-based Pareto front is $8.33\%$ per classification query. This means that active learning in setting B speeds up the convergence of the procedure by a factor of 3.007 compared to setting A. 
 {This result indicates that the active learning strategy enables faster convergence while reducing the elicitation burden by requiring fewer classification queries from the DM.}

Thus, we can assume that one of these solutions, e.g., solution $\boldsymbol{x}_8''''$, is the best-compromise solution. It yields the highest utility value $U(\boldsymbol{x}_8'''') = 0.036866$ among all solutions in $S^{(4)}$. Moreover, this utility value is reasonably close to the optimum of the initial model, $U(\boldsymbol{x}) = 0.048513$. According to the quality indicator defined above, the result indicates that the quality value of the selected best-compromise solution achieves approximately $76.00\%$ of the optimal utility value.

The argument supporting the good quality of this solution is provided by the following matching ``Good'' class rules generated in the last iteration from $S^{(L)}$, augmented with three solutions classified in iterations 2-4:
\begin{itemize}
    \setlength{\itemsep}{2pt}
    \setlength{\parskip}{0pt}
	\item  if $f_2(\boldsymbol{x}) \ge 103.462545$ and $f_3(\boldsymbol{x}) \ge -2463.277533$, then $\boldsymbol{x}$ is Good,
	\item  if $f_3(\boldsymbol{x}) \ge -2463.277533$ and $f_5(\boldsymbol{x}) \le 3.855996$, then $\boldsymbol{x}$ is Good.
\end{itemize}

Figure B.5 and B.6, shown in Appendix B of the Supplementary Material, visualize the Pareto-optimal solutions in 2D projections, following the same convention as before. 

\section{Discussion of Results}
\label{sec:discussion}

 {The computational results obtained for the three benchmark problems exhibit a consistent and interpretable pattern, demonstrating the effectiveness of the proposed interactive preference-guided multiobjective optimization framework, as evidenced by its ability to progressively narrow the search to the preference-consistent region and guide it toward the solution preferred by the DM.} 

First, converting the DRSA rules into constraints narrows the feasible search region to the portion of the Pareto front that corresponds to the DM’s preferences. Introducing ``at least good'' rules into constraints of the optimization problem enforces the satisfaction of at least one preference pattern, while introducing ``at most not good'' rules excludes regions associated with  {locally} undesirable solutions. As the interaction progresses and more labelled information becomes available, the generated decision rules become more  {progressively refined}, causing the ASF-based sampling to focus on the DM's preferred region of the Pareto front.  {It is worth noting that our method allows the DM to backtrack and revise previous judgments. If the DM realizes that the classification of a solution from an earlier sample should be changed, the procedure can be restarted from that point using the corrected labelled set and the updated decision rules.} 

 {We wish to emphasize that the goal of the proposed interactive procedure is not merely to reduce the Pareto front as quickly as possible, but, more importantly, to progressively guide the search toward a satisfactory compromise solution. This guidance is achieved through a transparent feedback loop between the elicited preference information and the “if–then” decision rules representing the DM’s preferences. Subsequently, either all rules induced from the preference information or a subset selected by the DM are converted into constraints used to generate a new sample of solutions that is better aligned with the DM’s current preferences.}

 {With the above caveat, we also compared the two interaction settings in terms of their convergence speed.}
In setting A (fully labelled samples), the DM classifies all representative Pareto-optimal solutions in each iteration, providing richer preference information for DRSA rule induction. Therefore, the learned rules tend to be more stable during iterations, and thus the Pareto front is expected to shrink quickly. However, this acceleration comes at the cost of increased interaction burden, which often requires DM to take a longer time.

In contrast, setting B employs an active learning approach, querying the DM only one carefully selected solution per iteration. Despite a significantly reduced number of labelled solutions, this setting shows an even faster convergence than setting A. This can be attributed to the fact that the queried solution is selected based on the calculation of the smallest expected CPPFM, whatever the judgment of the DM. Therefore, each interaction provides rich information. However, due to the limited amount of labelled data available in the early iterations, the generated rules may initially be coarse, which can lead to slightly higher volatility in the evolution of the preferred region of the Pareto front.  This phenomenon is particularly pronounced in the early iterations, but the volatility gradually decreases as the labeled dataset grows, and then the rules become more refined, accelerating the shrinking of the interesting region of the Pareto.

Overall, when comparing the efficiency of settings A and B on the analysed benchmark problems, it appears that the active learning step in setting B enables faster convergence to the best-compromise solution while requiring a lower elicitation effort from the DM.  {A faster decrease in CPPFM indicates that the generated solution set is becoming increasingly concentrated in the region consistent with the DM’s expressed preferences. Therefore, the main conclusion is that Setting B focuses the solution set on the DM’s preference-consistent region more rapidly than Setting A and under less preference information.}

The experimental results demonstrate that both proposed frameworks,  {when applied with simulated DMs}, can effectively guide the search toward the best-compromise solution.
While full labelling can quickly shrink the Pareto front in early iterations, the active learning setting provides a more user-friendly alternative that significantly reduces the workload for DM without compromising the ability to identify Pareto-optimal solutions that are highly consistent with the expressed preferences.  {Remark that the CPPFM measure used in the experiments does not pretend to measure human satisfaction or psychological convergence. Rather, it quantifies the expected reduction in the region of interest resulting from the addition of a newly classified solution to the previously labelled set, regardless of the class assigned to that solution.}

\section{Conclusions and Directions of Further Research}
\label{sec:conclusions}
Beyond its algorithmic contribution, this work advances a conceptual perspective on interactive optimization. By formalizing the notion of Interpretable Interactive Multiobjective Optimization (IIMOO) within the broader paradigm of Artificial Intelligence for Decision Aiding (AIDA),  {we emphasize that convergence in interactive multiobjective optimization is not a purely mathematical concept, but should also account for the preference-elicitation effort required from the DM}. The symbolic rule-based preference model adopted in this study ensures that  {the reduction of the Pareto front is made transparent through the use of easily interpretable decision rules that are consistent with the DM’s judgments. We believe that integrating a decision-rule-based preference model with active learning in IIMOO opens new research directions toward more interpretable and user-friendly multiobjective optimization methodologies.}

We presented an interactive, decision-rule-driven multiobjective optimization procedure that integrates ASF-based generation of representative Pareto-optimal solutions, their max–min filtering, and DRSA decision rules induced from the DM’s judgments. The novelty of the proposed procedure lies in two key features: (i) the representation of the DM’s preferences in the form of ``if–then'' decision rules and their transformation into additional constraints of the multiobjective optimization problem, and (ii) an active learning strategy for selecting, from the current representative sample, the Pareto-optimal solution to be labelled by the DM - namely, the solution expected to yield the greatest reduction of the Pareto front in the subsequent iteration.

The first feature ensures a clear and interpretable representation of the DM’s preferences, facilitating transparent and meaningful feedback between the user and the model. Moreover, the induced ``if–then'' decision rules provide explicit and human-readable arguments that can explain and justify  {the judgment of selected solutions. In this way, the optimization process remains not only mathematically sound but also transparent to the DM. This ensures that the impact of the acquired preference information on the optimization process is always traceable. The second feature reduces the elicitation burden imposed on the DM throughout the interactive process. These features collectively guide the search towards the Pareto front region consistent with the DM's preferences, while reducing the number of required classification queries.} 

 { More generally, the distinguishing feature of the proposed methodology concerns the role played by the induced decision rules throughout the interaction process. Rather than being aggregated into a numerical preference score, the induced rules constitute the operational preference model itself and act as explicit arguments supporting or opposing the admissibility of candidate Pareto-optimal solutions. Consequently, the interaction between the DM and the optimization procedure takes place through understandable arguments instead of an aggregated numerical representation. The DM provides examples of acceptable and unacceptable solutions, the system induces candidate arguments from these examples, the DM selects the arguments that best reflect their preferences, and the accepted arguments are directly used to guide the search for new Pareto-optimal solutions. Each proposed solution can in turn be justified by the arguments supporting its admissibility together with the absence of accepted arguments against it. In this way, the same knowledge representation is consistently employed for preference elicitation, preference modelling, optimization, and explanation of the generated solutions. This provides a unified and fully interpretable framework in which the same decision rules support the entire decision-aiding process, from preference elicitation to the explanation of the final recommendation.}

 {In this work, we used an artificial DM to provide classification judgments at the decision stages. This DM relies on a stable utility function with a progressively changing threshold to classify the presented solutions. Such behavior is not typical of a human DM. However, it provides a useful approximation for laboratory experiments and has been used by many researchers in interactive MOO at the initial stages of their methodological proposals \citep{AMR2021,AfsarRuizMiettinen2023}. Introducing a human DM into the experiment would be meaningful only if the DM were a real expert in the domain of the problem being solved. Otherwise, for non-expert human DMs, the objective values of the presented solutions would be largely abstract, and thus their answers would not simulate those of a real DM for whom the problem is being solved. For this reason, in this study, we decided to use an artificial DM with a stable utility function to demonstrate the methodology and to obtain at least laboratory-level conclusions about the method’s convergence. Nevertheless, we believe that conducting experiments involving human participants, especially domain experts, while accounting for characteristic human behavioral traits, is an interesting direction for future research. Consequently, we plan to test the method with a human DM in a real-world case study involving a domain expert.}

Our future research directions will also include the following. First, the current binary classification scheme can be extended to multi-class preference models (e.g., ``good'', ``medium'', ``poor''), thereby representing the DM’s judgments more precisely and potentially enabling richer decision rules.  {We can also consider classifications incorporating graded confidence levels or other, more nuanced forms of preference information.} Second, we can investigate other filtering methods besides max-min, and combine them with ASF-based sampling to further improve the representativeness of candidate solutions. Third, the proposed rule-based preference ensemble can be embedded into the Evolutionary Multiobjective Optimization (EMO) framework, thereby achieving continuous preference guidance throughout the evolutionary search process.

\section*{Acknowledgments} 
\noindent This study was funded by the National Science Centre, Poland, under the MAESTRO programme (grant number 2023/50/A/HS4/00499).

\apptocmd{\thebibliography}
{%
  \fontsize{10pt}{11pt}\selectfont
  \setstretch{1.0}
  \setlength{\itemsep}{2pt}
  \setlength{\parskip}{0pt}
}
{}{}
\bibliographystyle{plainnat}
\bibliography{Full_bibliography}


\end{document}


\begin{center}
{\Large \textbf{Supplementary Material}}

\vspace{0.5cm}
This document provides supplementary material for the article:
\vspace{0.5cm}

{\large ``Decision-Rule-Driven Interpretable Interactive Multiobjective Optimization''}

\vspace{0.3cm}

Salvatore Greco, Jingyi Wang, Roman S{\l}owi\'{n}ski
\end{center}

\appendix
\section{Benchmark Problem Formulations}
\label{app:benchmarks}

\subsection{Vehicle Crashworthiness Design}
\label{app:Crashworthiness}
This benchmark considers five design variables representing the thickness (in mm) of reinforced members in a vehicle frontal structure.
Let $\boldsymbol{x} = (x_1, x_2 ,x_3, x_4, x_5)$ with box constraints
\begin{equation}
1 \le x_j \le 3,\quad j=1,\dots,5.
\end{equation}
The problem has three objectives to be minimized:
\begin{align}
\min\ f_1(\bm{x}) &= 1640.283 + 2.3573255x_1 + 2.3220035x_2 + 4.5688768x_3 + 7.7213633x_4 \nonumber\\
&\quad + 4.4559504x_5,\\[2mm]
\min\ f_2(\bm{x}) &= 6.5856 + 1.15x_1 - 1.0427x_2 + 0.9738x_3 + 0.8364x_4 - 0.3695x_1x_4 + 0.0861x_1x_5\nonumber\\
&\quad  + 0.3628x_2x_4 - 0.1106x_1^2 - 0.3437x_3^2 + 0.1764x_4^2,\\[2mm]
\min\ f_3(\bm{x}) &= -0.0551 + 0.0181x_1 + 0.1024x_2 + 0.0421x_3
- 0.0073x_1x_2 + 0.024x_2x_3\nonumber\\
&\quad  - 0.0118x_2x_4 - 0.0204x_3x_4 - 0.008x_4x_3 - 0.0241x_2^2 + 0.0109x_4^2.
\end{align}

\subsection{Water Resources Planning}
\label{app:Water}
This benchmark models the planning of a storm drainage system using three decision variables:
$\boldsymbol{x}=(x_1,x_2,x_3)$, where $x_1$ is the local detention storage capacity, $x_2$ is the maximum treatment rate,
and $x_3$ is the maximum allowable overflow rate. The bounds are:
\begin{equation}
0.01 \le x_1 \le 0.45,\qquad
0.01 \le x_2 \le 0.10,\qquad
0.01 \le x_3 \le 0.10.
\end{equation}
The five objectives are to be minimized:
\begin{align}
\min\ f_1(\bm{x}) &= 106780.37\,(x_2+x_3)+61704.67,\\
\min\ f_2(\bm{x}) &= 3000\,x_1,\\
\min\ f_3(\bm{x}) &= \frac{305700 \cdot 2289 \, x_2}{\left(0.06 \cdot 2289\right)^{0.65}},\\
\min\ f_4(\bm{x}) &= 250.00 \cdot 2289.00 \cdot
\exp\!\big(-39.75x_2 + 9.90x_3 + 2.74\big),\\
\min\ f_5(\bm{x}) &= 25\left(\frac{1.39}{x_1x_2}\right) + 4940\,x_3 - 80.
\end{align}
The problem is subject to seven inequality constraints:
\begin{align}
g_1(\bm{x}) &= \frac{0.00139}{x_1x_2} + 4.94x_3 - 0.08 \le 1.0,\\
g_2(\bm{x}) &= \frac{0.000306}{x_1x_2} + 1.082x_3 - 0.0986 \le 1.0,\\
g_3(\bm{x}) &= \frac{12.307}{x_1x_2} + 49408.24x_3 + 4051.02 \le 5000,\\
g_4(\bm{x}) &= \frac{2.098}{x_1x_2} + 8046.33x_3 - 696.71 \le 16000,\\
g_5(\bm{x}) &= \frac{2.138}{x_1x_2} + 7883.39x_3 - 705.04 \le 10000,\\
g_6(\bm{x}) &= \frac{0.417}{x_1x_2} + 1721.26x_3 - 136.54 \le 2000,\\
g_7(\bm{x}) &= \frac{0.164}{x_1x_2} + 631.13x_3 - 54.48 \le 550.
\end{align}

\subsection{Water and Oil Repellent Fabric Development}
\label{app:Fabric}
This benchmark models the development of water and oil-repellent fabrics with three decision variables:
$\boldsymbol{x}=(x_1,x_2,x_3)$, where $x_1$ is the concentration of the water-repellent agent (O-CPC), $x_2$ is the concentration of the crosslinking agent (K-FEL),
and $x_3$ is the curing temperature (C-Temp). The bounds are:
\begin{equation}
10 \le x_1 \le 50,\qquad
10 \le x_2 \le 50,\qquad
150 \le x_3 \le 170.
\end{equation}
The seven objectives are defined based on the following responses: water drop contact angle (WDCA), oil drop contact angle (ODCA),
air permeability (AP), wrinkle recovery angle (CRA), fabric stiffness (SF), tear strength (TRS), and tensile strength (TNS).
Following the same convention as in the previous benchmarks, six objectives need to be maximized and one needs to be minimized.
\begin{align}
\max\ f_1(x) &= -1331.04 + 1.99x_1 + 0.33x_2 + 17.12x_3 - 0.02x_1^{2} - 0.05x_3^{2} - 15.33,\\
\max\ f_2(x) &= -4231.14 + 4.27x_1 + 1.50x_2 + 52.30x_3 - 0.04x_1x_2 - 0.04x_1^{2} - 0.16x_3^{2} - 29.33,\\
\max\ f_3(x) &= 1766.80 - 32.32x_1 - 24.56x_2 - 10.48x_3 + 0.24x_1x_3 + 0.19x_2x_3 - 0.06x_1^{2}\nonumber\\
&\quad  - 0.10x_3^{2} - 413.33,\\
\max\ f_4(\bm{x}) &= -2342.13 - 1.556x_1 + 0.77x_2 + 31.14x_3 + 0.03x_1^{2} - 0.10x_3^{2} - 73.33,\\
\min\ f_5(\bm{x}) &= 9.34 + 0.02x_1 - 0.03x_2 - 0.03x_3 - 0.001x_1^{2} + 0.0009x_2^{2} + 0.22,\\
\max\ f_6(\bm{x}) &= 1954.71 + 14.246x_1 + 5.00x_2 - 4.30x_3 - 0.22x_1^{2} - 0.33x_2^{2} - 8413.33,\\
\max\ f_7(\bm{x}) &= 828.16 + 3.55x_1 + 73.65x_2 + 10.80x_3 - 0.56x_3^{2} + 0.20x_2^{2} - 2814.83.
\end{align}

\section{Additional Data and Figures}
\label{app:addition}

\begin{figure}[p]
\centering
\includegraphics[width=0.95\textwidth]{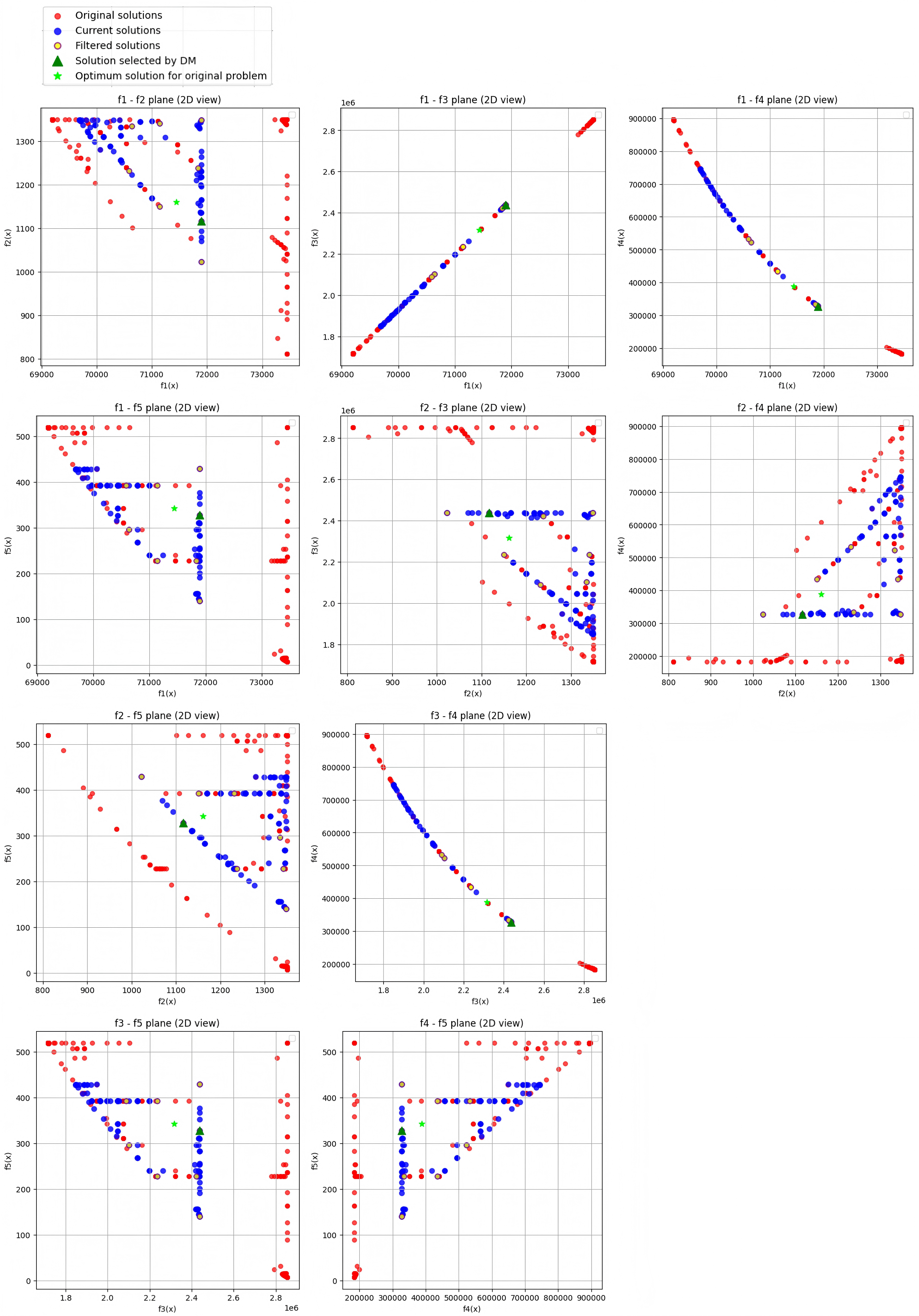}
\caption{Visualization of Pareto-optimal solutions for the 5-objective problem obtained at iteration $t=4$ under setting A.}
\label{fig:5A_S4}
\end{figure}

\begin{figure}[p]
\centering
\includegraphics[width=1.0\textwidth]{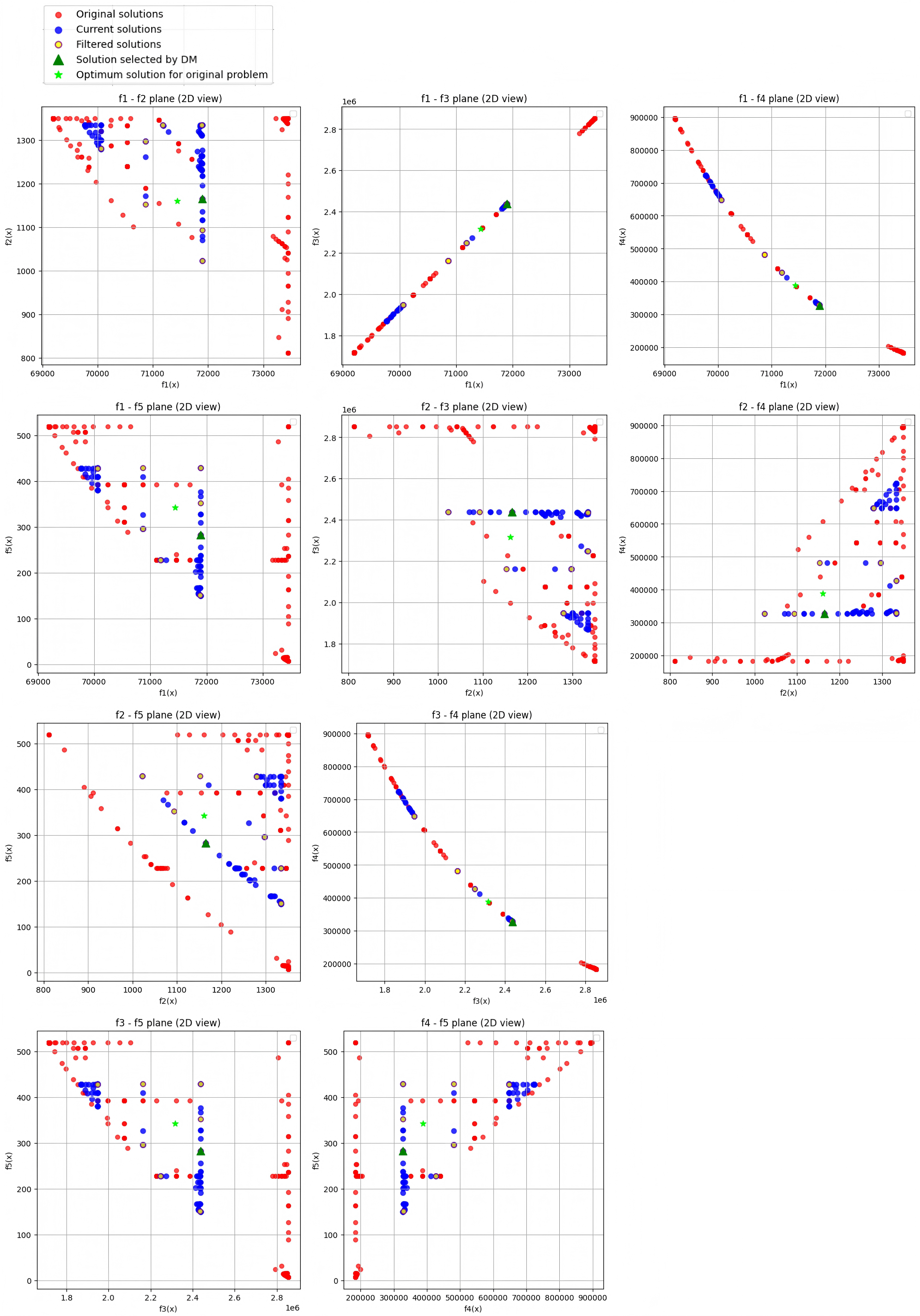}
\caption{Visualization of Pareto-optimal solutions for the 5-objective problem obtained at iteration $t=4$ under setting B.}
\label{fig:5B_S4}
\end{figure}

\begin{figure}[p]
\centering
\includegraphics[width=1.0\textwidth]{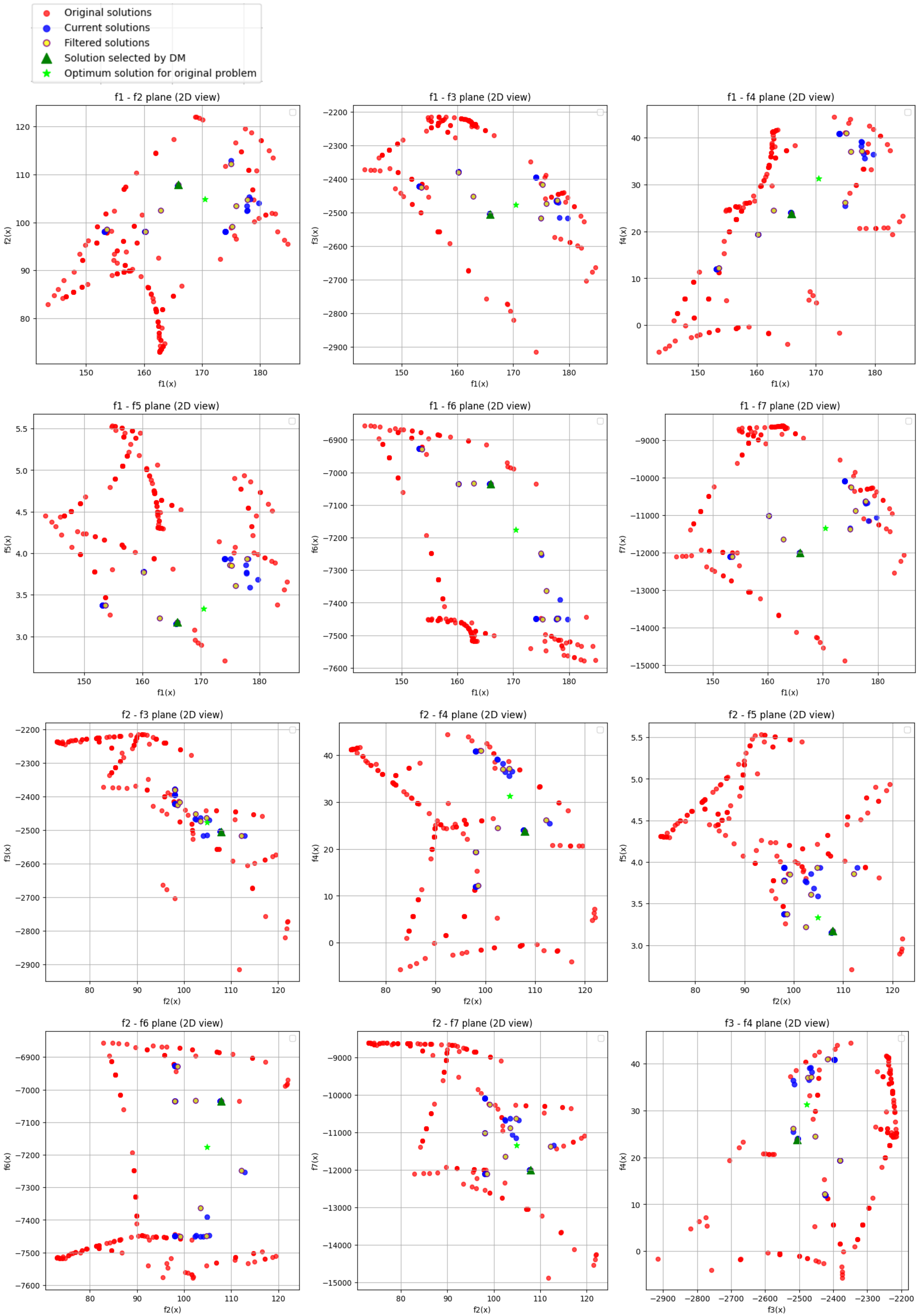}
\caption{Visualization of Pareto-optimal solutions for the 7-objective problem obtained at iteration $t=4$ under setting A.}
\label{fig:7A_S4}
\end{figure}

\begin{figure}[p]\ContinuedFloat
\centering
\includegraphics[width=1.0\textwidth]{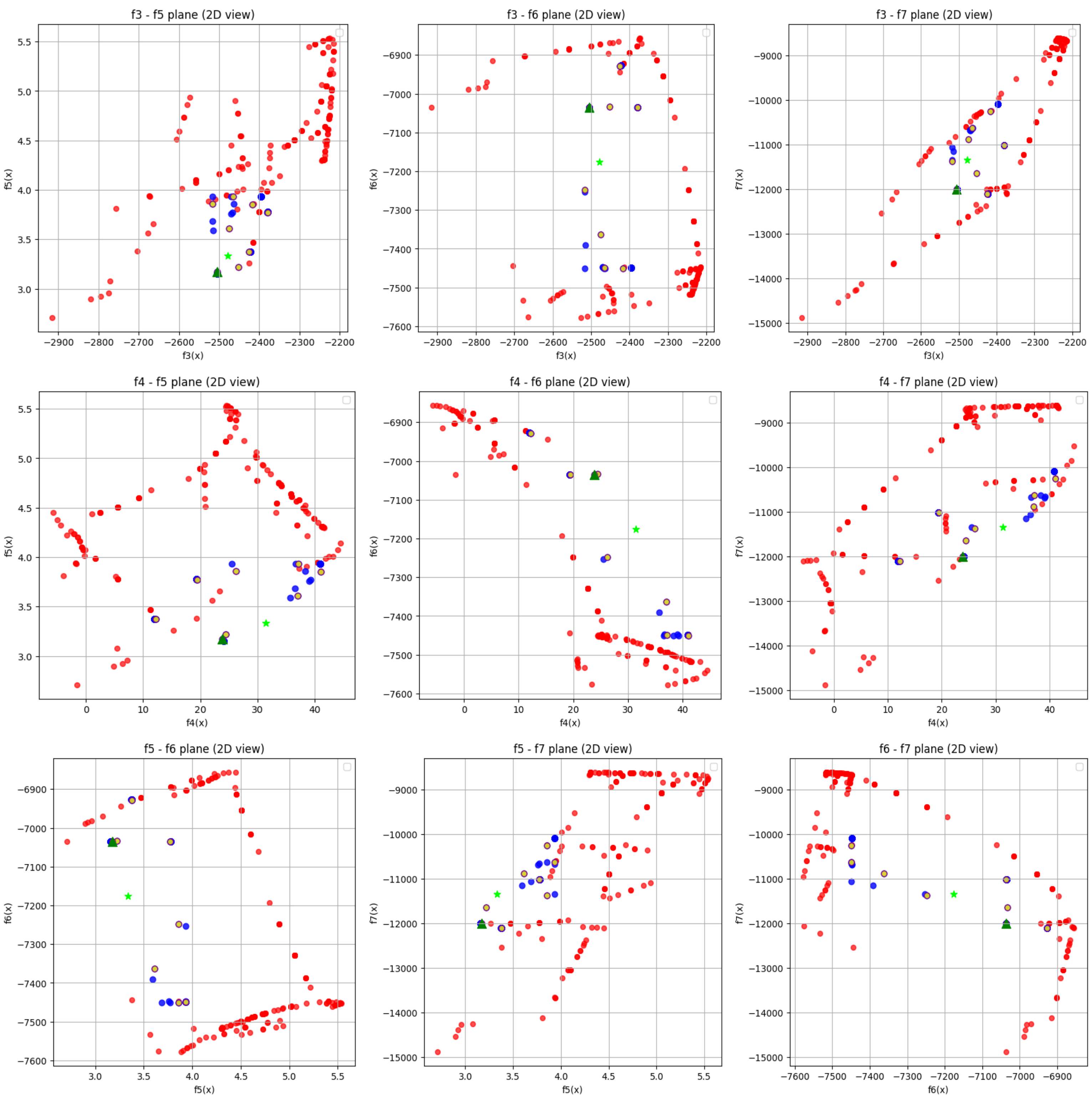}
\caption{Visualization of Pareto-optimal solutions for the 7-objective problem obtained at iteration $t=4$ under setting A. (continued)}
\label{fig:7A_S4}
\end{figure}

\begin{figure}[p]
\centering
\includegraphics[width=1.0\textwidth]{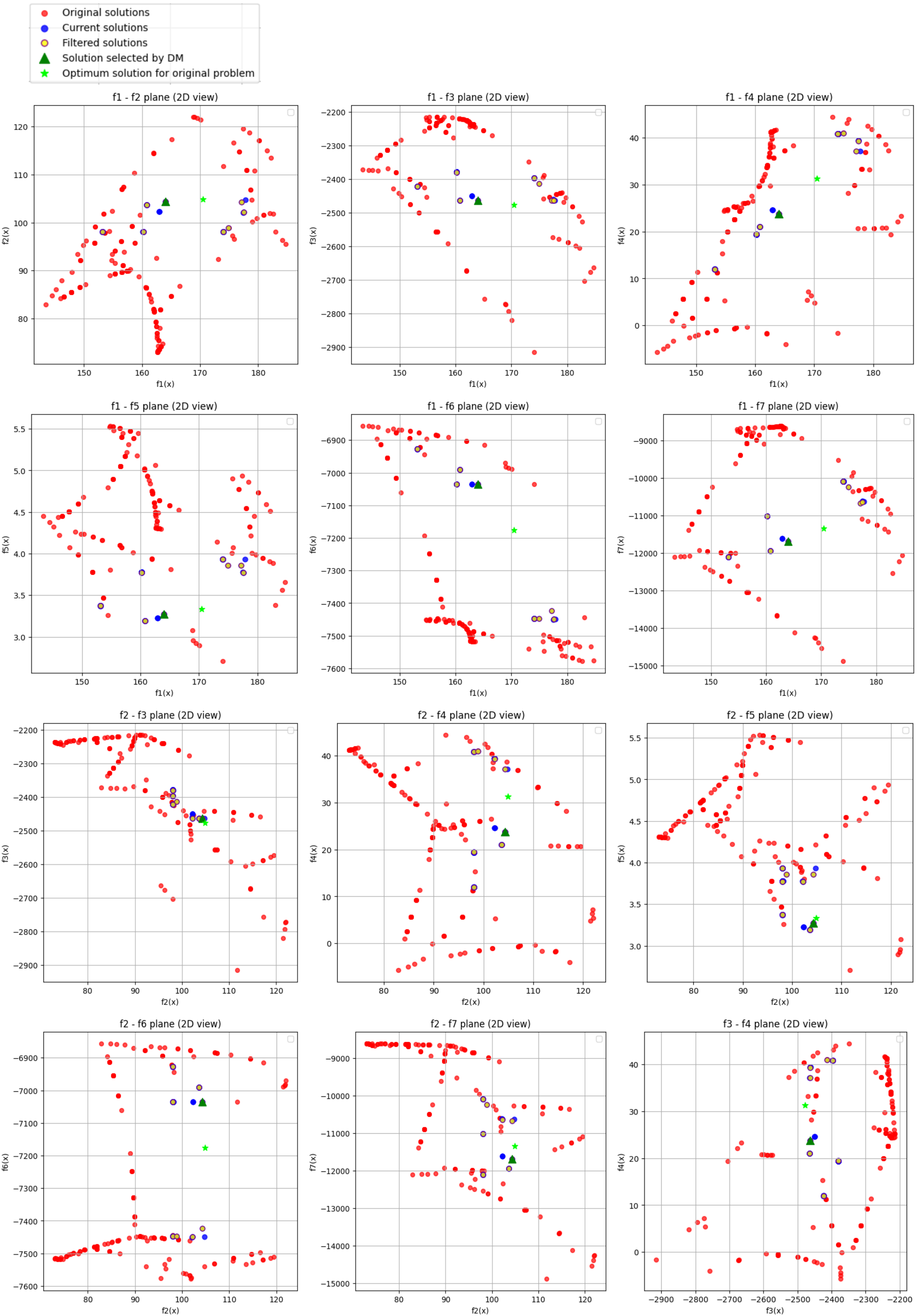}
\caption{Visualization of Pareto-optimal solutions for the 7-objective problem obtained at iteration $t=4$ under setting B.}
\label{fig:7B_S4}
\end{figure}

\begin{figure}[p]\ContinuedFloat
\centering
\includegraphics[width=1.0\textwidth]{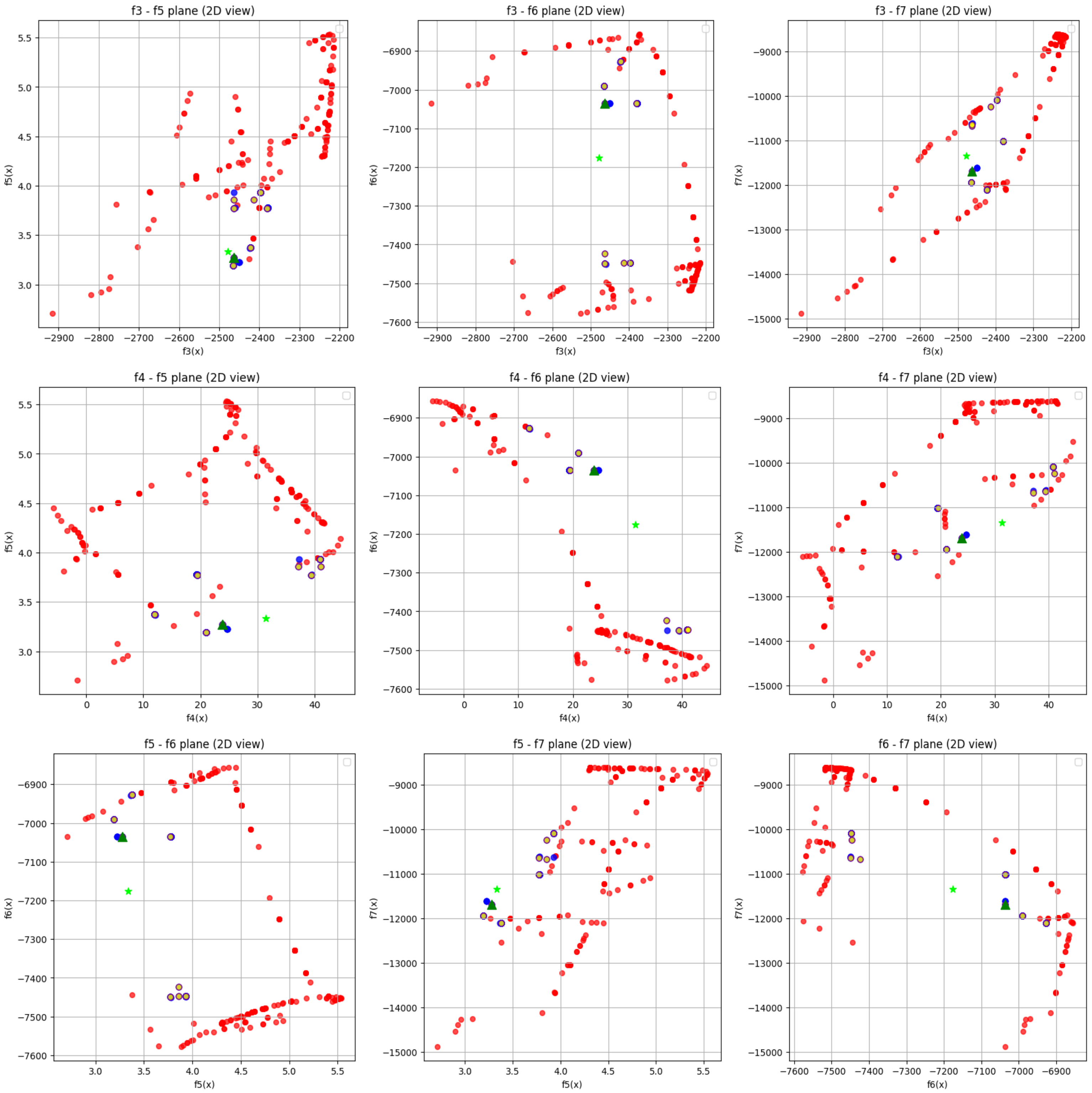}
\caption{Visualization of Pareto-optimal solutions for the 7-objective problem obtained at iteration $t=4$ under setting B. (continued)}
\label{fig:7B_S4}
\end{figure}